\documentclass[12pt]{article}
\usepackage[letterpaper,margin=1in]{geometry}
\usepackage{amsmath,amsthm,amsfonts,amssymb}
\usepackage{float,xcolor}
\usepackage{pgfplots,pgfplotstable}
\usepackage{caption}
\usepackage[numbers, square]{natbib}
\usepackage[colorlinks=true,linkcolor=blue,citecolor=blue,urlcolor=blue]{hyperref}
\pgfplotsset{compat=1.17}
\usepgfplotslibrary{fillbetween}

\theoremstyle{plain}
\newtheorem{theorem}{Theorem}[section]
\newtheorem{lemma}[theorem]{Lemma}
\newtheorem{proposition}[theorem]{Proposition}

\theoremstyle{definition}
\newtheorem{definition}[theorem]{Definition}
\newtheorem{remark}[theorem]{Remark}

\DeclareMathOperator*{\argmin}{arg\,min}
\newcommand{\R}{\mathbb{R}}
\newcommand{\PP}{\mathbb{P}}
\newcommand{\E}{\mathbb{E}}
\newcommand{\1}{\mathbf{1}}
\newcommand{\eps}{\varepsilon}
\newcommand{\wL}{w_{\ell}}
\newcommand{\wR}{w_{r}}

\definecolor{tsblue}{RGB}{42,91,148}
\definecolor{tsred}{RGB}{180,43,43}
\pgfplotstableread[col sep=space]{
t B
-0.500000000 -0.364974810
-0.495833333 -0.335412807
-0.491666667 -0.406092909
-0.487500000 -0.388986471
-0.483333333 -0.409246449
-0.479166667 -0.421263966
-0.475000000 -0.433276677
-0.470833333 -0.375162149
-0.466666667 -0.330658828
-0.462500000 -0.392979794
-0.458333333 -0.378323335
-0.454166667 -0.349716457
-0.450000000 -0.350061370
-0.445833333 -0.337493279
-0.441666667 -0.360252536
-0.437500000 -0.386436047
-0.433333333 -0.321034366
-0.429166667 -0.217654034
-0.425000000 -0.294569232
-0.420833333 -0.173422472
-0.416666667 -0.232591174
-0.412500000 -0.163152155
-0.408333333 -0.108112480
-0.404166667 -0.041394014
-0.400000000 -0.074228573
-0.395833333 -0.128622207
-0.391666667 -0.189792833
-0.387500000 -0.238006595
-0.383333333 -0.179515632
-0.379166667 -0.231121178
-0.375000000 -0.187646238
-0.370833333 -0.246886012
-0.366666667 -0.263552967
-0.362500000 -0.271715850
-0.358333333 -0.330535135
-0.354166667 -0.310971190
-0.350000000 -0.421858251
-0.345833333 -0.436726162
-0.341666667 -0.390296382
-0.337500000 -0.272477578
-0.333333333 -0.218616153
-0.329166667 -0.224245603
-0.325000000 -0.160852803
-0.320833333 -0.243401948
-0.316666667 -0.324648383
-0.312500000 -0.270909557
-0.308333333 -0.207105255
-0.304166667 -0.220177001
-0.300000000 -0.133911311
-0.295833333 -0.120969679
-0.291666667 -0.125159428
-0.287500000 -0.081978934
-0.283333333 -0.068193383
-0.279166667 -0.151592734
-0.275000000 -0.094763359
-0.270833333 -0.090865366
-0.266666667 -0.041033205
-0.262500000 -0.066104021
-0.258333333 -0.083123552
-0.254166667 0.033046439
-0.250000000 0.023138329
-0.245833333 0.004371365
-0.241666667 0.043526218
-0.237500000 0.046452585
-0.233333333 0.057376766
-0.229166667 0.014402128
-0.225000000 0.006072978
-0.220833333 0.032791822
-0.216666667 0.130045463
-0.212500000 0.037174682
-0.208333333 -0.007094377
-0.204166667 -0.204310558
-0.200000000 -0.320592102
-0.195833333 -0.332001180
-0.191666667 -0.214277030
-0.187500000 -0.355467215
-0.183333333 -0.305534148
-0.179166667 -0.223649490
-0.175000000 -0.148902299
-0.170833333 -0.213061399
-0.166666667 -0.263894507
-0.162500000 -0.341603480
-0.158333333 -0.225634571
-0.154166667 -0.346627596
-0.150000000 -0.224447436
-0.145833333 -0.186708527
-0.141666667 -0.232244648
-0.137500000 -0.242087025
-0.133333333 -0.173458182
-0.129166667 -0.229207887
-0.125000000 -0.314125466
-0.120833333 -0.352617209
-0.116666667 -0.276979508
-0.112500000 -0.288472439
-0.108333333 -0.287380797
-0.104166667 -0.356367244
-0.100000000 -0.369286042
-0.095833333 -0.430120075
-0.091666667 -0.405351724
-0.087500000 -0.349781526
-0.083333333 -0.426525439
-0.079166667 -0.510942746
-0.075000000 -0.526236276
-0.070833333 -0.432043692
-0.066666667 -0.375844571
-0.062500000 -0.373742758
-0.058333333 -0.330904452
-0.054166667 -0.354508516
-0.050000000 -0.434193176
-0.045833333 -0.287046033
-0.041666667 -0.206999860
-0.037500000 -0.205309440
-0.033333333 -0.162661055
-0.029166667 -0.254627740
-0.025000000 -0.183784453
-0.020833333 -0.155735654
-0.016666667 -0.124000929
-0.012500000 -0.055274753
-0.008333333 -0.012640143
-0.004166667 0.040829452
0.000000000 0.000000000
0.004166667 0.055427999
0.008333333 0.098568365
0.012500000 0.129248239
0.016666667 0.170896633
0.020833333 0.134939547
0.025000000 0.231199363
0.029166667 0.177471645
0.033333333 0.209313217
0.037500000 0.251153763
0.041666667 0.185322139
0.045833333 0.270520639
0.050000000 0.321045783
0.054166667 0.366823197
0.058333333 0.485283093
0.062500000 0.430273763
0.066666667 0.406559372
0.070833333 0.604056273
0.075000000 0.580099533
0.079166667 0.612278949
0.083333333 0.616612641
0.087500000 0.634784237
0.091666667 0.640496780
0.095833333 0.542579414
0.100000000 0.550657700
0.104166667 0.511766947
0.108333333 0.375341814
0.112500000 0.379654316
0.116666667 0.460759766
0.120833333 0.450506005
0.125000000 0.538023122
0.129166667 0.553191541
0.133333333 0.603298875
0.137500000 0.613589694
0.141666667 0.582235428
0.145833333 0.492158260
0.150000000 0.415588449
0.154166667 0.390738537
0.158333333 0.463483805
0.162500000 0.494789044
0.166666667 0.467799484
0.170833333 0.575530103
0.175000000 0.697980646
0.179166667 0.749987679
0.183333333 0.780510630
0.187500000 0.797954787
0.191666667 0.829064972
0.195833333 0.919803792
0.200000000 0.977694154
0.204166667 1.080166651
0.208333333 1.115112951
0.212500000 1.202712365
0.216666667 1.178060679
0.220833333 1.185337668
0.225000000 1.286847463
0.229166667 1.249800595
0.233333333 1.272797966
0.237500000 1.244479908
0.241666667 1.270944944
0.245833333 1.121343682
0.250000000 1.057844654
0.254166667 1.096446990
0.258333333 1.130304971
0.262500000 1.107910364
0.266666667 1.076255242
0.270833333 1.128428804
0.275000000 1.269260787
0.279166667 1.213748401
0.283333333 1.133125706
0.287500000 1.161188859
0.291666667 1.237475801
0.295833333 1.178796534
0.300000000 1.074749069
0.304166667 1.064946942
0.308333333 1.166372160
0.312500000 1.150791674
0.316666667 1.231866711
0.320833333 1.166847310
0.325000000 1.203994819
0.329166667 1.146487768
0.333333333 1.148869598
0.337500000 1.209589155
0.341666667 1.217805311
0.345833333 1.298150781
0.350000000 1.305164347
0.354166667 1.334878246
0.358333333 1.288904523
0.362500000 1.192349377
0.366666667 1.209391898
0.370833333 1.180672926
0.375000000 1.089634445
0.379166667 1.066332907
0.383333333 0.900666611
0.387500000 0.918977821
0.391666667 0.900282346
0.395833333 0.921236658
0.400000000 0.962649690
0.404166667 0.952579772
0.408333333 0.867923812
0.412500000 0.865163287
0.416666667 0.845185199
0.420833333 0.991938142
0.425000000 0.979412222
0.429166667 1.030163597
0.433333333 1.010206194
0.437500000 1.043017777
0.441666667 0.972020147
0.445833333 1.086446189
0.450000000 1.158040959
0.454166667 1.178613720
0.458333333 1.248992529
0.462500000 1.283669126
0.466666667 1.199423009
0.470833333 1.118942184
0.475000000 1.132181521
0.479166667 1.086044568
0.483333333 1.099105224
0.487500000 1.081010576
0.491666667 1.032822580
0.495833333 1.087650823
0.500000000 1.082502262
}\tsBrownianData

\title{Limit Distribution Theory for Univariate Total Variation Denoising}
\author{\normalsize\textsc{By Deep Ghoshal}\textsuperscript{\textcolor{blue}{1,a}},
  \textsc{Subhajit Goswami}\textsuperscript{\textcolor{blue}{2,c}}
  \textsc{and Sabyasachi Chatterjee}\textsuperscript{\textcolor{blue}{1,b}}\\[0.7em]
  {\fontsize{9}{11}\selectfont\itshape
  \textsuperscript{1}Department of Statistics, University of Illinois Urbana-Champaign,
  \textsuperscript{\textcolor{blue}{a}}\href{mailto:deepg2@illinois.edu}{deepg2@illinois.edu},
  \textsuperscript{\textcolor{blue}{b}}\href{mailto:sc1706@illinois.edu}{sc1706@illinois.edu}}\\[0.3em]
  \footnotesize\textsc{and}\\[0.3em]
  {\fontsize{9}{11}\selectfont\itshape
  \textsuperscript{2}The School of Mathematics, Tata Institute of Fundamental Research,
  \textsuperscript{\textcolor{blue}{c}}\href{mailto:goswami@math.tifr.res.in}{goswami@math.tifr.res.in}}}
\date{}

\begin{document}
\maketitle

\begin{abstract}
Total variation denoising (TVD) is a widely used technique in signal denoising. It is a standard method for estimating piecewise constant signals which constitute an 
important class of functions in nonparametric regression. Favorable risk properties of 
TVD are well-understood for such signals. However, the limiting distribution behavior of 
the suitably scaled estimation error is unknown in this setting, despite its importance for understanding the local asymptotic behavior of the estimator and 
constructing asymptotically valid confidence intervals. We address this
question in one dimension. We show that for i.i.d. centered errors and a tuning parameter
$\lambda=c n^{1/2}$ with $c>0$ fixed, the estimation error at 
any fixed point in the interior of a flat region of the signal 
weakly converges to a {\em non-Gaussian} limit at the parametric 
$n^{-1/2}$ rate. In the spirit of the exact min-max and max-min finite-sample representations of TVD recently established in~\cite{Chat}, we characterize the pointwise limit as a min-max/max-min functional of a two-sided Brownian motion indexed
by pairs of nested intervals. In contrast to the existing results on TVD, as a first of its kind, we develop our asymptotic only under the assumption that the errors have $2+\delta$ finite moments for some $\delta>0$. The limiting distribution depends 
on the underlying signal only through the distances from the point of interest
to the two endpoints of the flat region containing it and the directions
of the jumps at these endpoints.
This reveals a precise sense in which TVD adapts to the local
structure of the signal. Finally, we discover a new connection between TVD and the least squares isotonic regression. Although the pointwise limits of the two estimators are shown to be different, the limit of TVD weakly converges to that of isotonic regression as $c\to \infty$, provided the flat region of interest forms a monotone stretch in the underlying signal.

\end{abstract}


\section{Introduction}\label{sec:intro}
In this article, we study the asymptotic properties of the univariate total variation denoising (TVD) estimator, a widely used method in nonparametric regression and signal denoising. The univariate
TVD estimator, also known as the {\em fused LASSO}, corresponding to the observed sample $Y \in \R^n$ is defined as
\begin{equation}\label{eqn:tvd_defn}
\begin{aligned}
\hat\theta^{(\lambda)} = \hat\theta^{(\lambda)}(Y) :=
{}&\argmin_{\theta\in\R^n}\Big\{\tfrac12\sum_{i=1}^n (Y_i-\theta_i)^2+\lambda\,\mathrm{TV}(\theta)\Big\},
\end{aligned}
\end{equation}
where $\lambda\ge0$ is a tuning parameter and
$\mathrm{TV}(\theta)=\sum_{i=1}^{n-1}|\theta_{i+1}-\theta_i|$ is the total
variation of the vector $\theta$. The objective is strictly convex, so the
minimizer is unique. 

\smallskip

Total variation regularization was introduced in \cite{ROF} for image denoising. In the context of nonparametric regression, the estimator \eqref{eqn:tvd_defn} appeared in \cite{MvdG} as the first member of the family of {\em locally adaptive regression splines} (LARS in short). In order to 
understand this estimator, assume that the data comes from the following sequence model
\begin{equation}\label{eq:model}
Y_i=\theta^*_i+\eps_i,\qquad i=1,\dots,n,
\end{equation}
where $\{\eps_i\}_{i=1}^n$ are mean zero errors, $\{\theta^*_i\}_{i=1}^n$ are the evaluations of an unknown regression function $f_0:[0,1]\mapsto \mathbb R$ at some design points $0\leq x_1<x_2<\cdots<x_n\leq 1$. Then for $k\ge 1$, the LARS estimator is the penalized least squares estimator
of $f_0$ where the penalty term is the total variation of the $(k-1)$-th discrete gradient of $\theta$. When $k=1$, the minimizer is the TVD estimator defined in \eqref{eqn:tvd_defn}. The same estimator was studied under the name fused LASSO in \cite{TSRZK} and as the {\em taut string method} in \cite{DK}; its higher order analogues are known as {\em trend filtering}, see
\cite{Steidl,KKBG,Tibs14}. Note that the total variation penalty favors sparsity in the first-order differences of the fitted function, thus the resulting estimate is a piecewise constant function. Indeed, TVD is particularly effective in denoising piecewise constant signals with an unknown number of jumps. Moreover, the estimator can be computed in linear time, see \cite{DK, Johnson, Condat}. Thus, although several methods are available for denoising piecewise constant signals (see \cite{piotrhaar, boysenpotts, axelmunkmultiscale, MR4289366, chengunified, MR4605085}) TVD remains one of the most widely used and computationally fast approaches. 

\smallskip

The risk properties of TVD have been studied extensively in 
the statistical literature, yielding several favorable 
guarantees for the estimator. It was shown in \cite{MvdG} that if $f_0$ has bounded variation 
and $\lambda$ scales as $n^{1/3}$, the mean squared error of 
TVD is of order $n^{-2/3}$ which is also the 
minimax rate over the class of functions with bounded 
variation. It is also known that this rate cannot be attained 
by any linear smoother, see \cite{DJ98}. The bounded variation function class being a spatially heterogeneous class, these 
results highlight that the TVD estimator is adaptive to the 
local smoothness level of the underlying signal. Moreover, when $f_0$ is piecewise constant, near parametric rates of convergence up to some logarithmic factors have been established, which is nearly the rate one would obtain if the jump locations were known, see \cite{DHL,LSRT,GLCS,OvdG21}. The change point detection properties of TVD are also well studied in the literature, see the works in \cite{Rinaldo,HLL,LSRT}.

\smallskip

Despite this large body of work, very little is known about the
\emph{pointwise} distributional behavior of TVD. The existing theory is
mostly concerned with bounds on global loss functions such as the mean squared
error. The only pointwise limit theorem we are aware of is due to \cite{MvdG}. In that work, the authors show that if the true regression function $f_0$ is locally increasing in a neighborhood of a point $x_0 \in (0,1)$, then for an appropriately scaled $\lambda$, the TVD estimator converges at the nonparametric $n^{-1/3}$ rate, with the well-known {\em Chernoff distribution} as its limit (see Section~\ref{sec:isotonic} for more details). However, this result and its corresponding theory do not cover the case of piecewise constant signals where TVD is most useful. Indeed, it is not known at all whether a limiting distribution should 
exist for such signals even after appropriate tuning and scaling. Given the ubiquitous role TVD plays as a denoiser as well as nonparametric regression method for piecewise constant signals, understanding the pointwise limiting behavior in this setting seems to be an important step towards statistical inference using TVD. The primary 
objective of this work is to develop a rigorous limit distribution theory for the pointwise estimation errors of TVD when the underlying signal is piecewise constant and the observations are possibly {\em heavy-tailed}. 

\smallskip

In this direction, it is instructive to first understand the exact pointwise rate of convergence of TVD. To the best of our knowledge, the only works on the pointwise behavior of TVD are \cite{ZhangChatterjee,Chat}. For piecewise constant signals under sub-Gaussian errors, both establish upper bounds of order $n^{-1/2}$, up to (iterated) logarithmic factors, when $\lambda$ scales as $n^{1/2}$ (again up to logarithmic factors). Although nearly optimal, these bounds are not sharp, because the extra factors stem from a finite-sample law of the 
iterated logarithm or union bounds based on sub-Gaussian tail 
inequalities. The first important step, therefore, is to 
sharpen such analysis and obtain parametric rate of 
convergence. This is already non-trivial especially when the 
error distribution is heavy-tailed. However, even after pinning down the exact 
scalings for the estimation error and the tuning parameter, it 
is not at all clear how to establish a non-degenerate limiting 
distribution directly from a global variational formulation such as~\eqref{eqn:tvd_defn}. Despite being a classical 
estimator, it is this lack of any explicit expression for a 
single coordinate of the TVD that has kept the literature of 
pointwise asymptotic theory sparse so far.

\smallskip

This changed with the recent work in \cite{Chat}, where 
the following max-min/min-max representation for the pointwise 
estimates of TVD was derived. Let $\mathcal I$ denote the collection of 
all (discrete) intervals $[i_1:i_2]:=\{i_1,i_1+1,\cdots,i_2\}$ 
of $[n]:=\{1,2,\cdots,n\}$. Then, for every $y\in\R^n$, $\lambda \ge 0$ and $i\in[n]$, we have
\begin{equation}\label{eq:chat}
\begin{split}
\hat\theta^{(\lambda)}_i =\max_{J\in\mathcal I:\,i\in J}\ \min_{I\in\mathcal I:\,I\subseteq J,\ i\in I}
\Big[\bar y_I+C_{I,J}\frac{2\lambda}{|I|}\Big] =\min_{J\in\mathcal I:\,i\in J}\ \max_{I\in\mathcal I:\,I\subseteq J,\ i\in I}
\Big[\bar y_I-C_{I,J}\frac{2\lambda}{|I|}\Big].
\end{split}
\end{equation}
Here, for $I=[i_1:i_2]\subseteq J=[j_1:j_2]$, the penalty coefficient $C_{I,J}$ is defined as
\begin{equation}\label{eq:Cunified}
C_{I,J}= 1 - w_{\ell, J}\,\1\{i_1=j_1\} - w_{r, J}\,\1\{i_2=j_2\},
\end{equation}
with weights 
\begin{equation}\label{eq:chat_weights}
   w_{\ell, J} = 1-\tfrac12\1\{j_1=1\}\text{ and } w_{r, J} = 1-\tfrac12\1\{j_2=n\}.
\end{equation}
See~\cite[Theorem~1.1]{Chat} for more details on these 
formulae. In words, \eqref{eq:chat} says that the TVD fit at $i$ is a max-min (also a min-max) of penalized local averages over pairs of nested intervals around $i$ with the tuning parameter entering in
an explicit way. \eqref{eq:Cunified}-\eqref{eq:chat_weights} state that based on different endpoint configurations of the outer and inner intervals, different amounts of penalization are applied to the local averages through the penalty coefficients $C_{I,J}$. As the primary contribution of this work, we show that a {\em continuum analogue} of \eqref{eq:chat} describes the limiting distribution 
of the pointwise error for TVD under suitable scaling and tuning. More precisely, we establish that for a piecewise constant signal, when the tuning parameter scales like $n^{1/2}$, the estimation error of TVD at a point in the interior of a constancy piece converges weakly at a parametric rate to a {\em non-Gaussian} distribution, which can be characterized as a min-max/max-min functional of a standard Brownian motion. Let us now formally present the main results 
of this paper.

\subsection{Main results}\label{subsec:main}
 Throughout the rest of the paper, we assume that the observations come from the sequence model in \eqref{eq:model} and the design is fixed and uniform, i.e., 
 \begin{equation}\label{eq:fixed_design}
     x_i=\frac{i}{n},\quad i=1,2,\cdots,n.
 \end{equation}
 The errors $\{\eps_1,\cdots,\eps_n\}$ in \eqref{eq:model} are 
 i.i.d. with
\begin{equation}\label{eq:errors}
\E[\eps_i]=0,\quad {\rm Var}(\eps_i)=\sigma^2\in(0,\infty) \, \mbox{ and } \,
\E|\eps_i|^{2 + \delta} <\infty\ \text{ for some } \delta > 0.
\end{equation}
 We would like to {\em emphasize} that this is in contrast to 
 all previous studies of the TVD estimator, most of which assumed 
 subgaussian/subexponential error distributions; to the best of our knowledge, the weakest moment assumption used in the literature of TVD appears in \cite{MadridPadilla2024}, which assumed finite fourth moments and an additional tail condition on the errors. We refer the reader the first point of discussion in Section~\ref{subsec:main_imp_aspects} for more details on our weak moment assumption.

The underlying signal $f_0:[0,1]\to\R$ is assumed to be 
piecewise constant with finitely many jumps. We fix an 
arbitrary $x_0\in(0,1)$ lying in the interior of a constancy 
interval $[\tau_{\ell},\tau_r)$ of $f_0$ and set \(i_0 =\lceil nx_0\rceil\). For suitable tuning parameters $(\lambda_n)_{n \ge 1}$, we want to establish and identify the limiting distribution of the sequence
 $$\Delta_n = n^{1/2} (\hat\theta^{(\lambda_n)} - \theta_{i_0}).$$

In order to describe the candidate distribution, we need a few 
notations. Let us start with 
\begin{equation}\label{eqn:jump_sign_defn}
\begin{aligned}
D_{\ell}&:=f_0(\tau_{\ell}-)-f_0(x_0),\quad\varsigma_{\ell} :=\operatorname{sign}(-D_{\ell})
\:\:\text{ if }\tau_{\ell}>0,\\
D_{r}&:=f_0(\tau_r)-f_0(x_0),\quad\:\:\:\,\varsigma_{r}:=\operatorname{sign}(D_{r})
\:\:\:\:\:\,\text{ if }\tau_r<1.
\end{aligned}
\end{equation}
Thus $\varsigma_{\ell}=1$ if $f_0$ jumps upward at $\tau_{\ell}$ and $\varsigma_{\ell}=-1$ if it
jumps downward, and likewise $\varsigma_{r}=\pm1$ according to the direction of the jump at $\tau_r$. At any of the sample boundaries, i.e. $\{1,n\}$, the corresponding magnitude and sign are set to zero for notational consistency. We write $\varsigma=(\varsigma_{\ell},\varsigma_{r})$. Note that 
$\varsigma=(1,-1)$ or $(-1,1)$ means the flat region 
$[\tau_{\ell},\tau_r)$ forms a local maximum or minimum for 
$f_0$ whereas $\varsigma=(1,1)\text{ or }(-1,-1)$ means the flat region forms a monotone stretch.

Next we define a continuum counterpart of the finite sample 
penalty coefficients $C_{I,J}$ from \eqref{eq:Cunified}. For 
any $(a,b)\in [0, x_0-\tau_{\ell}] \times[0, \tau_r-x_0]$, $0\le u\le a$ and $0\le v\le b$, let
\begin{equation}\label{eq:oracle_C_limit}
C(a,b;u,v)=C^\varsigma(a,b;u,v) := 1-\wL^\varsigma(a)\1\{u=a\}-\wR^\varsigma(b)\1\{v=b\},
\end{equation}
where
$$\wL^\varsigma(a) = 1-\frac{1-\varsigma_{\ell}}{2}\1\{a = x_0-\tau_{\ell}\} \quad \mbox{ and }\quad
\wR^\varsigma(b) = 1-\frac{1+\varsigma_{r}}{2}\1\{b = \tau_r-x_0\}.$$

\smallskip

These coefficients enter the definition of the limiting random 
variable through certain {\em penalized slopes} of a standard 
one-dimensional Brownian motion $W$ on $[0,1]$. To make this 
notion precise, let $c > 0$ and $u, v, a, b$ be as above with $u + v > 0$, and define
\begin{align}
Z^{\varsigma}_c(a,b;u,v)&:=
\frac{\sigma\big(W(x_0+v)-W(x_0-u)\big)+2c\,C^\varsigma(a,b;u,v)}{u+v}, 
\label{eq:oracle_Z_limit}\\
\tilde Z^{\varsigma}_c(a,b;u,v)&=:
\frac{\sigma\big(W(x_0+v)-W(x_0-u)\big)-2c\,C^{-\varsigma}(a,b;u,v)}{u+v}.
\label{eq:oracle_Zprime_limit}
\end{align}
We are now ready to state our main result.
\begin{theorem}[Pointwise limit of TVD]\label{thm:main}
Assume the model \eqref{eq:model} with errors satisfying \eqref{eq:errors} and let $\lambda_n = cn^{1/2}$ with $c>0$ 
fixed. Then, for any $x_0$ lying in the interior of an interval of constancy of $f_0$ and 
$\varsigma=(\varsigma_{\ell},\varsigma_{r})$ defined as in 
\eqref{eqn:jump_sign_defn}, we have
$$\Delta_n \overset{d}{\to} L\overset{a.s.}{=}U$$
as $n\to \infty$, where 
\begin{equation}\label{def:LU}
\begin{gathered}
L=L^{\varsigma}_c:=\sup_{\substack{0\le a\le x_0 - \tau_{\ell},\ 0\le b\le \tau_r - x_0\\a+b>0}}\ \
\inf_{\substack{0\le u\le a,\ 0\le v\le b\\u+v>0}}Z^{\varsigma}_c(a,b;u,v),\, \mbox{ and }\\
U=U^{\varsigma}_c:=\inf_{\substack{0\le a\le x_0 - \tau_{\ell},\ 0\le b\le \tau_r - x_0\\a+b>0}}\ \
\sup_{\substack{0\le u\le a,\ 0\le v\le b\\u+v>0}}\tilde Z^{\varsigma}_c(a,b;u,v).
\end{gathered}
\end{equation}
\end{theorem}
For notational simplicity, we will henceforth suppress $\varsigma$ and/or $c$ in all our notations, {\em unless} we want to draw 
the reader's attention to their explicit roles in the 
corresponding analysis.

\subsection{Properties of the pointwise limit}
Let us now describe a few important features of the limiting distribution, including the distinction between the finite-sample constants $C_{I,J}$ and $C^{\varsigma}$ and the effect of the jump signs on the behavior of the limit. \\
\\
\emph{1. Domains of sup--inf/inf--sup.} Let us point out the primary distinction between the sup--inf/inf--sup functional defining the limit and its finite sample counterpart in \eqref{eq:chat}. While both the outer and inner maximum or minimum in the finite sample representation given in \eqref{eq:chat} are taken over all possible nested pairs of discrete intervals containing the target location, the domain of the outer supremum/infimum in the definition of the pointwise limit consists \emph{only} of the intervals containing $x_0$ that are inside the flat region $[\tau_{\ell},\tau_r)$. The same thus holds for the inner intervals. One should note here that unlike the finite sample penalty coefficients $C_{I,J}$ (see \eqref{eq:Cunified}), the constants $C$ (see \eqref{eq:oracle_C_limit}) depend on the jump sign vector $\varsigma$. Indeed, the rest of the signal outside the constant piece enters the limit only through these jump signs $\varsigma$, but not through the jump magnitudes $D_{\ell}$ or $D_{r}$. As we will discuss subsequently, this provides us with a transparent explanation of the local adaptivity properties of TVD that was not known so far in the literature. \\
\\
\emph{2. Bias term in the limit.} The definition of the limiting random variable reveals an interesting connection between the local structure of the signal and the asymptotic bias of the rescaled estimator. Observe that $C(a,b;u,v)$ is
nonincreasing in each weight $\wL$ and $\wR$ for each $a,b,u,v$, therefore the sup-inf functional is nonincreasing in $\varsigma_{\ell}$ and nondecreasing in $\varsigma_{r}$ for any given realization of 
$W$. In particular, for the same sample path of $W$,
$$
L^{(1,-1)}\ \le\ L^{(0,0)}\ \le\ L^{(-1,1)}
$$
where $L^{(0,0)}$ denotes the limit when the signal is constant in $[0,1]$. This means, a constant piece which is a local maximum of the signal is underestimated by TVD while a local minimum is overestimated, and the bias is possibly non-negligible at the $n^{-1/2}$ scale. This particular phenomenon 
related to TVD has already been observed and studied in finite 
samples, see \cite[Proposition~8]{MvdG}. Our pointwise limit 
result sheds light on the corresponding picture in the 
asymptotic setting. We will validate in 
Theorem~\ref{thm:large_c}-(iii) that the scaling limit of TVD 
error contains an explicit bias term around a centered normal 
random variable in the $c \to \infty$ limit unless the flat 
region forms a monotone stretch or the signal is constant. \\
\\
\emph{3. Density, tail behavior and non-Gaussianity.} The following proposition states that in all cases, the law governing $L$ is supported on the entire real line, possesses an infinitely differentiable density 
and its tails are precisely exponential. Hence, $L$ has finite 
moments of all orders and is {\em non-Gaussian}.
\begin{proposition}[Density and exponential tails of the limit]\label{lem:limit_laws}
Assume the setting of Theorem~\ref{thm:main}. For any $x_0$ in 
the interior of an interval of constancy of $f_0$ and any feasible 
value of the jump signs $\varsigma$, the following hold for 
the corresponding limiting random variable $L$:
\begin{enumerate}
    \item [(i)] $L$ has a density $f \in C^{\infty}(\R)$ with respect to the Lebesgue measure on $\mathbb R$ satisfying 
    $f(x)>0$ for all $x\in \R$.
    \item [(ii)] We have,
    $$-\frac{1}{x}\log\,\PP\left(|L|\geq x\right)\asymp 1$$
     where $f(x)\asymp g(x)$ means that $0 < \liminf_{x \to \infty} \frac{f(x)}{g(x)} \le \limsup_{x \to \infty} \frac{f(x)}{g(x)} < \infty$. Consequently, $L$ has finite moments of all orders and is non-Gaussian.
\end{enumerate}
\end{proposition}
The proof of Proposition~\ref{lem:limit_laws} can be found in Appendix~\ref{app:limit_laws}. We now illustrate Theorem~\ref{thm:main} by
simulation. In each experiment, we compare the sampling distribution of $\Delta_n$ for
$n=15000$ with the limit law. The distribution of $\Delta_n$ is estimated from $10^5$ independent data sets in which the errors are taken as centered exponential, i.e., $\eps_i=E_i-1$ with $E_i$ distributed as exponential variable with mean 1. 
Thus $\sigma=1$ and the error distribution is not sub-Gaussian 
(recall that our results hold for heavy-tailed errors). The estimator is computed by the direct algorithm proposed in \cite{Condat}. The density of the limit distribution is 
estimated from $2\times10^5$ independent copies of the limiting random variable. In order to simulate the
limit in each replication, we first simulate
a Gaussian random walk on a uniform grid of $6\times10^4$ points in $[0,1]$. Then, we run TVD with the original tuning parameter on the random walk constrained inside the flat region of interest, with its two endpoints possibly being
perturbed by $\pm \lambda$ and the direction of the perturbation depends on the corresponding jump sign; see \eqref{eq:oracle_data}. This gives us a linear time algorithm 
(in grid size) to simulate the limit. Indeed, our proofs reveal that the pointwise limit $L$ has the same law as TVD fitted on an endpoint-corrected Brownian path on $[\tau_{\ell},\tau_r]$, cf.~Proposition~\ref{prop:oracle_est_asymp_equiv}.
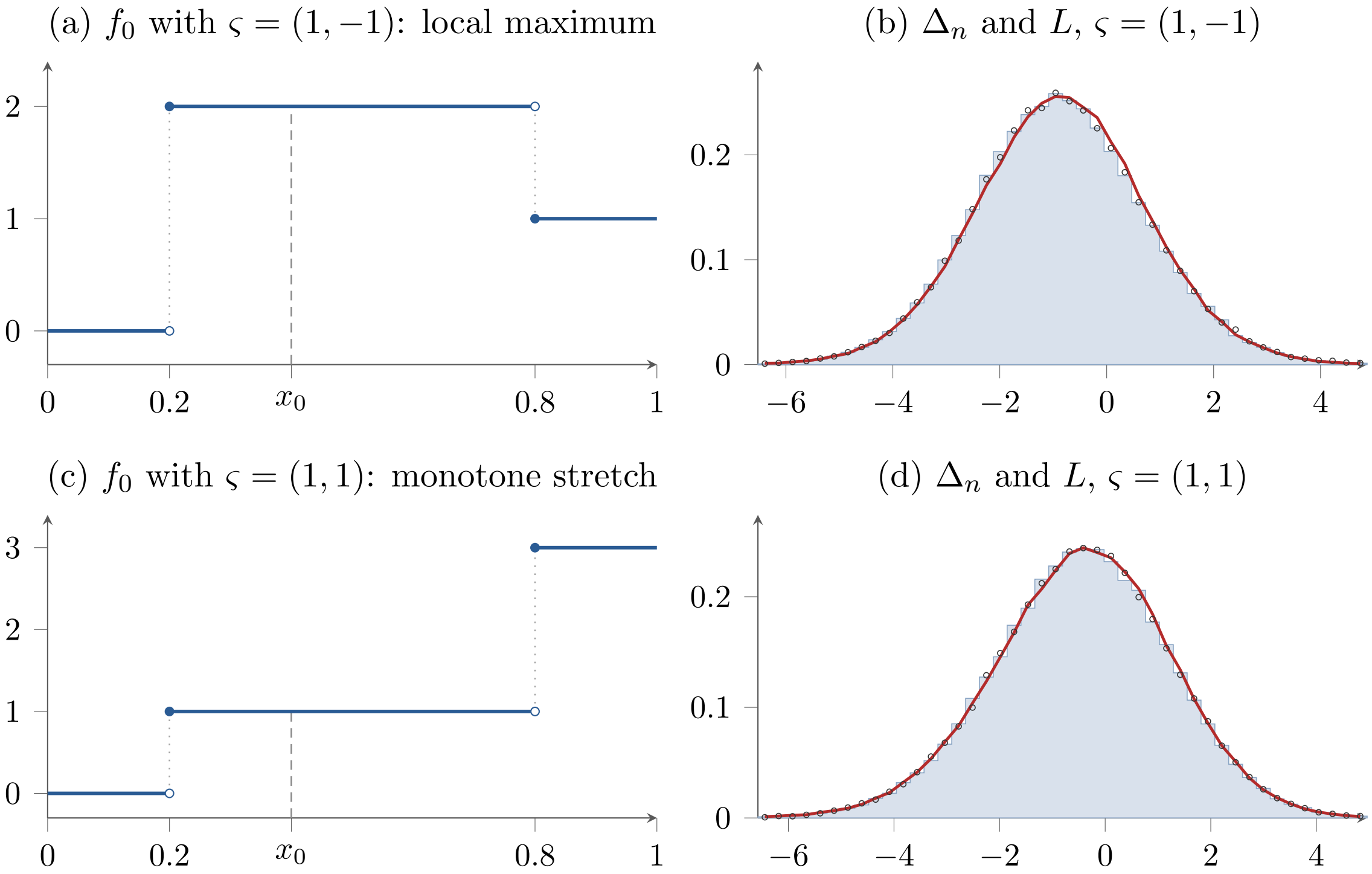
\begin{figure}[!htbp]
\centering
\pgfplotstableread[col sep=space]{
x f
-6.5240 0.0007
-6.2650 0.0016
-6.0060 0.0024
-5.7470 0.0033
-5.4880 0.0050
-5.2290 0.0081
-4.9700 0.0117
-4.7110 0.0165
-4.4521 0.0237
-4.1931 0.0314
-3.9341 0.0441
-3.6751 0.0588
-3.4161 0.0767
-3.1571 0.0998
-2.8981 0.1231
-2.6391 0.1477
-2.3801 0.1805
-2.1211 0.2031
-1.8622 0.2224
-1.6032 0.2384
-1.3442 0.2461
-1.0852 0.2584
-0.8262 0.2517
-0.5672 0.2439
-0.3082 0.2256
-0.0492 0.2033
0.2098 0.1801
0.4688 0.1544
0.7277 0.1329
0.9867 0.1082
1.2457 0.0879
1.5047 0.0679
1.7637 0.0556
2.0227 0.0427
2.2817 0.0275
2.5407 0.0212
2.7997 0.0166
3.0587 0.0114
3.3176 0.0077
3.5766 0.0052
3.8356 0.0037
4.0946 0.0027
4.3536 0.0019
4.6126 0.0013
4.8716 0.0013
}\simpieceabars
\pgfplotstableread[col sep=space]{
x l g
-6.3945 0.0013 0.0009
-6.1355 0.0014 0.0016
-5.8765 0.0026 0.0025
-5.6175 0.0035 0.0034
-5.3585 0.0053 0.0058
-5.0995 0.0081 0.0078
-4.8405 0.0106 0.0118
-4.5815 0.0164 0.0168
-4.3226 0.0219 0.0227
-4.0636 0.0313 0.0302
-3.8046 0.0428 0.0439
-3.5456 0.0572 0.0594
-3.2866 0.0746 0.0738
-3.0276 0.0935 0.0990
-2.7686 0.1194 0.1183
-2.5096 0.1442 0.1482
-2.2506 0.1709 0.1767
-1.9916 0.1914 0.1977
-1.7327 0.2169 0.2233
-1.4737 0.2363 0.2425
-1.2147 0.2492 0.2447
-0.9557 0.2558 0.2592
-0.6967 0.2546 0.2512
-0.4377 0.2453 0.2424
-0.1787 0.2356 0.2254
0.0803 0.2123 0.2065
0.3393 0.1916 0.1834
0.5983 0.1612 0.1548
0.8572 0.1371 0.1335
1.1162 0.1121 0.1090
1.3752 0.0902 0.0894
1.6342 0.0721 0.0700
1.8932 0.0518 0.0531
2.1522 0.0410 0.0402
2.4112 0.0285 0.0334
2.6702 0.0217 0.0222
2.9292 0.0161 0.0164
3.1882 0.0111 0.0120
3.4471 0.0075 0.0072
3.7061 0.0052 0.0057
3.9651 0.0031 0.0041
4.2241 0.0023 0.0036
4.4831 0.0014 0.0019
4.7421 0.0010 0.0015
}\simpieceacurve
\pgfplotstableread[col sep=space]{
x f
-6.5773 0.0010
-6.3151 0.0014
-6.0528 0.0016
-5.7906 0.0032
-5.5283 0.0043
-5.2661 0.0064
-5.0038 0.0088
-4.7416 0.0118
-4.4793 0.0177
-4.2170 0.0223
-3.9548 0.0319
-3.6925 0.0408
-3.4303 0.0518
-3.1680 0.0667
-2.9058 0.0851
-2.6435 0.1081
-2.3813 0.1274
-2.1190 0.1457
-1.8568 0.1742
-1.5945 0.1897
-1.3323 0.2159
-1.0700 0.2278
-0.8077 0.2404
-0.5455 0.2436
-0.2832 0.2426
-0.0210 0.2317
0.2413 0.2148
0.5035 0.2058
0.7658 0.1771
1.0280 0.1567
1.2903 0.1312
1.5525 0.1065
1.8148 0.0850
2.0771 0.0657
2.3393 0.0485
2.6016 0.0366
2.8638 0.0267
3.1261 0.0173
3.3883 0.0124
3.6506 0.0093
3.9128 0.0051
4.1751 0.0036
4.4373 0.0024
4.6996 0.0016
4.9618 0.0016
}\simpiececbars
\pgfplotstableread[col sep=space]{
x l g
-6.4462 0.0012 0.0006
-6.1840 0.0017 0.0017
-5.9217 0.0024 0.0015
-5.6594 0.0029 0.0028
-5.3972 0.0050 0.0042
-5.1349 0.0066 0.0066
-4.8727 0.0088 0.0094
-4.6104 0.0123 0.0132
-4.3482 0.0178 0.0166
-4.0859 0.0229 0.0237
-3.8237 0.0322 0.0305
-3.5614 0.0414 0.0414
-3.2992 0.0536 0.0555
-3.0369 0.0687 0.0680
-2.7746 0.0834 0.0828
-2.5124 0.1038 0.0998
-2.2501 0.1235 0.1290
-1.9879 0.1454 0.1490
-1.7256 0.1676 0.1683
-1.4634 0.1926 0.1929
-1.2011 0.2071 0.2122
-0.9389 0.2239 0.2250
-0.6766 0.2391 0.2409
-0.4144 0.2443 0.2440
-0.1521 0.2400 0.2424
0.1101 0.2352 0.2369
0.3724 0.2225 0.2216
0.6347 0.2073 0.1996
0.8969 0.1843 0.1798
1.1592 0.1557 0.1534
1.4214 0.1340 0.1295
1.6837 0.1076 0.1080
1.9459 0.0857 0.0874
2.2082 0.0654 0.0653
2.4704 0.0510 0.0503
2.7327 0.0361 0.0369
2.9949 0.0255 0.0259
3.2572 0.0182 0.0179
3.5195 0.0126 0.0127
3.7817 0.0082 0.0088
4.0440 0.0053 0.0051
4.3062 0.0035 0.0037
4.5685 0.0021 0.0022
4.8307 0.0013 0.0017
}\simpiececcurve
\begin{tikzpicture}
\begin{axis}[
 name=simpA,
 width=0.5\linewidth, height=4.9cm,
 axis lines=left, tick align=outside,
 axis line style={black!65}, tick style={black!65},
 label style={font=\footnotesize}, tick label style={font=\footnotesize},
 title style={font=\small,yshift=-4pt}, clip=false,
 xmin=0, xmax=1, ymin=-0.3, ymax=2.4,
 xtick={0,0.2,0.4,0.8,1}, xticklabels={$0$,$0.2$,$x_0$,$0.8$,$1$},
 ytick={0,1,2},
 xlabel={}, title={(a) $f_0$ with $\varsigma=(1,-1)$: local maximum}]
\addplot[black!45,densely dashed,line width=0.5pt,forget plot] coordinates {(0.4,-0.3) (0.4,2)};
\addplot[tsblue,line width=1.1pt,forget plot] coordinates {(0,0) (0.2,0)};
\addplot[tsblue,line width=1.1pt,forget plot] coordinates {(0.2,2) (0.8,2)};
\addplot[tsblue,line width=1.1pt,forget plot] coordinates {(0.8,1) (1,1)};
\addplot[black!35,dotted,line width=0.5pt,forget plot] coordinates {(0.2,0) (0.2,2)};
\addplot[black!35,dotted,line width=0.5pt,forget plot] coordinates {(0.8,2) (0.8,1)};
\addplot[only marks,mark=*,mark size=1.3pt,tsblue,forget plot] coordinates {(0.2,2) (0.8,1)};
\addplot[only marks,mark=*,mark size=1.3pt,tsblue,fill=white,forget plot] coordinates {(0.2,0) (0.8,2)};
\end{axis}
\begin{axis}[
 name=simpB, at={(simpA.outer north east)}, anchor=outer north west,
 width=0.5\linewidth, height=4.9cm,
 axis lines=left, tick align=outside,
 axis line style={black!65}, tick style={black!65},
 label style={font=\footnotesize}, tick label style={font=\footnotesize},
 title style={font=\small,yshift=-4pt}, clip=false,
 xmin=-6.524, xmax=4.872, ymin=0, ymax=0.289,
 xlabel={}, title={(b) $\Delta_n$ and $L$, $\varsigma=(1,-1)$},
 scaled y ticks=false, yticklabel style={/pgf/number format/fixed}]
\addplot[const plot,fill=tsblue!18,draw=tsblue!55,line width=0.3pt,forget plot]
 table[x=x,y=f]{\simpieceabars} \closedcycle;
\addplot[only marks,mark=o,mark size=0.85pt,black!80,line width=0.3pt,forget plot]
 table[x=x,y=g]{\simpieceacurve};
\addplot[tsred,line width=0.9pt,forget plot]
 table[x=x,y=l]{\simpieceacurve};
\end{axis}
\begin{axis}[
 name=simpC, at={(simpA.outer south west)}, anchor=outer north west, yshift=-0.25cm,
 width=0.5\linewidth, height=4.9cm,
 axis lines=left, tick align=outside,
 axis line style={black!65}, tick style={black!65},
 label style={font=\footnotesize}, tick label style={font=\footnotesize},
 title style={font=\small,yshift=-4pt}, clip=false,
 xmin=0, xmax=1, ymin=-0.3, ymax=3.4,
 xtick={0,0.2,0.4,0.8,1}, xticklabels={$0$,$0.2$,$x_0$,$0.8$,$1$},
 ytick={0,1,2,3},
 xlabel={}, title={(c) $f_0$ with $\varsigma=(1,1)$: monotone stretch}]
\addplot[black!45,densely dashed,line width=0.5pt,forget plot] coordinates {(0.4,-0.3) (0.4,1)};
\addplot[tsblue,line width=1.1pt,forget plot] coordinates {(0,0) (0.2,0)};
\addplot[tsblue,line width=1.1pt,forget plot] coordinates {(0.2,1) (0.8,1)};
\addplot[tsblue,line width=1.1pt,forget plot] coordinates {(0.8,3) (1,3)};
\addplot[black!35,dotted,line width=0.5pt,forget plot] coordinates {(0.2,0) (0.2,1)};
\addplot[black!35,dotted,line width=0.5pt,forget plot] coordinates {(0.8,1) (0.8,3)};
\addplot[only marks,mark=*,mark size=1.3pt,tsblue,forget plot] coordinates {(0.2,1) (0.8,3)};
\addplot[only marks,mark=*,mark size=1.3pt,tsblue,fill=white,forget plot] coordinates {(0.2,0) (0.8,1)};
\end{axis}
\begin{axis}[
 name=simpD, at={(simpC.outer north east)}, anchor=outer north west,
 width=0.5\linewidth, height=4.9cm,
 axis lines=left, tick align=outside,
 axis line style={black!65}, tick style={black!65},
 label style={font=\footnotesize}, tick label style={font=\footnotesize},
 title style={font=\small,yshift=-4pt}, clip=false,
 xmin=-6.577, xmax=4.962, ymin=0, ymax=0.274,
 xlabel={}, title={(d) $\Delta_n$ and $L$, $\varsigma=(1,1)$},
 scaled y ticks=false, yticklabel style={/pgf/number format/fixed}]
\addplot[const plot,fill=tsblue!18,draw=tsblue!55,line width=0.3pt,forget plot]
 table[x=x,y=f]{\simpiececbars} \closedcycle;
\addplot[only marks,mark=o,mark size=0.85pt,black!80,line width=0.3pt,forget plot]
 table[x=x,y=g]{\simpiececcurve};
\addplot[tsred,line width=0.9pt,forget plot]
 table[x=x,y=l]{\simpiececcurve};
\end{axis}
\end{tikzpicture}
\caption{Two piecewise constant signals with change points $0.2$ and $0.8$, $x_0=0.4$,
$c=0.5$, $\lambda=c\sqrt{n}\approx 61.2$, $\sigma=1$, so that $x_0-\tau_{\ell}=0.2$ and $\tau_R-x_0=0.4$. Left: the signal $f_0$, with levels $(0,2,1)$
on the three pieces in (a), so that the piece containing $x_0$ is a local maximum, and $(0,1,3)$
in (c), so that it is part of a monotone stretch; the dashed line marks $x_0$. Right: histogram of
$\Delta_n$ for $n=15000$ and centered exponential errors, from $10^5$ replications (bars); the
same histogram when all the levels of $f_0$ are multiplied by three, so that the jump signs are
unchanged (circles); and the simulated density of the limit $L$ of
Theorem~\ref{thm:main}, from $2\times10^5$ replications (red curve).}
\label{fig:sim-piece}
\end{figure}

\begin{figure}[!htbp]
\centering
\pgfplotstableread[col sep=space]{
t up lo gauss
0.000 4.997e-01 5.003e-01 5.000e-01
0.100 4.586e-01 4.597e-01 4.602e-01
0.200 4.186e-01 4.185e-01 4.207e-01
0.300 3.792e-01 3.793e-01 3.821e-01
0.400 3.408e-01 3.406e-01 3.446e-01
0.500 3.036e-01 3.040e-01 3.085e-01
0.600 2.685e-01 2.693e-01 2.743e-01
0.700 2.366e-01 2.374e-01 2.420e-01
0.800 2.059e-01 2.075e-01 2.119e-01
0.900 1.782e-01 1.798e-01 1.841e-01
1.000 1.539e-01 1.539e-01 1.587e-01
1.100 1.315e-01 1.311e-01 1.357e-01
1.200 1.115e-01 1.112e-01 1.151e-01
1.300 9.405e-02 9.349e-02 9.680e-02
1.400 7.880e-02 7.819e-02 8.076e-02
1.500 6.541e-02 6.502e-02 6.681e-02
1.600 5.364e-02 5.350e-02 5.480e-02
1.700 4.445e-02 4.365e-02 4.457e-02
1.800 3.637e-02 3.566e-02 3.593e-02
1.900 2.940e-02 2.891e-02 2.872e-02
2.000 2.405e-02 2.324e-02 2.275e-02
2.100 1.929e-02 1.863e-02 1.786e-02
2.200 1.549e-02 1.480e-02 1.390e-02
2.300 1.239e-02 1.196e-02 1.072e-02
2.400 9.720e-03 9.435e-03 8.198e-03
2.500 7.635e-03 7.515e-03 6.210e-03
2.600 5.930e-03 5.910e-03 4.661e-03
2.700 4.605e-03 4.590e-03 3.467e-03
2.800 3.630e-03 3.615e-03 2.555e-03
2.900 2.795e-03 2.820e-03 1.866e-03
3.000 2.220e-03 2.280e-03 1.350e-03
3.100 1.725e-03 1.755e-03 9.676e-04
3.200 1.285e-03 1.335e-03 6.871e-04
3.300 1.015e-03 1.030e-03 4.834e-04
3.400 8.000e-04 8.000e-04 3.369e-04
3.500 6.000e-04 6.200e-04 2.326e-04
3.600 4.700e-04 4.350e-04 1.591e-04
3.700 3.650e-04 3.400e-04 1.078e-04
3.800 2.450e-04 2.750e-04 7.235e-05
3.900 1.900e-04 2.300e-04 4.810e-05
4.000 1.550e-04 1.850e-04 3.167e-05
4.100 nan 1.350e-04 2.066e-05
4.200 nan 1.050e-04 1.335e-05
4.300 nan nan 8.540e-06
4.400 nan nan 5.413e-06
4.500 nan nan 3.398e-06
4.600 nan nan 2.112e-06
4.700 nan nan 1.301e-06
4.800 nan nan nan
4.900 nan nan nan
5.000 nan nan nan
5.100 nan nan nan
5.200 nan nan nan
5.300 nan nan nan
5.400 nan nan nan
5.500 nan nan nan
5.600 nan nan nan
}\simtaila
\pgfplotstableread[col sep=space]{
t up lo gauss
0.000 5.111e-01 4.889e-01 5.000e-01
0.100 4.698e-01 4.489e-01 4.602e-01
0.200 4.298e-01 4.084e-01 4.207e-01
0.300 3.900e-01 3.704e-01 3.821e-01
0.400 3.506e-01 3.337e-01 3.446e-01
0.500 3.128e-01 2.987e-01 3.085e-01
0.600 2.767e-01 2.656e-01 2.743e-01
0.700 2.423e-01 2.344e-01 2.420e-01
0.800 2.100e-01 2.058e-01 2.119e-01
0.900 1.805e-01 1.793e-01 1.841e-01
1.000 1.545e-01 1.558e-01 1.587e-01
1.100 1.305e-01 1.343e-01 1.357e-01
1.200 1.092e-01 1.154e-01 1.151e-01
1.300 9.119e-02 9.824e-02 9.680e-02
1.400 7.476e-02 8.317e-02 8.076e-02
1.500 6.107e-02 7.029e-02 6.681e-02
1.600 4.939e-02 5.851e-02 5.480e-02
1.700 3.966e-02 4.884e-02 4.457e-02
1.800 3.139e-02 4.029e-02 3.593e-02
1.900 2.484e-02 3.317e-02 2.872e-02
2.000 1.946e-02 2.714e-02 2.275e-02
2.100 1.507e-02 2.203e-02 1.786e-02
2.200 1.164e-02 1.799e-02 1.390e-02
2.300 8.850e-03 1.458e-02 1.072e-02
2.400 6.650e-03 1.163e-02 8.198e-03
2.500 4.955e-03 9.415e-03 6.210e-03
2.600 3.700e-03 7.470e-03 4.661e-03
2.700 2.745e-03 6.030e-03 3.467e-03
2.800 2.065e-03 4.830e-03 2.555e-03
2.900 1.440e-03 3.760e-03 1.866e-03
3.000 1.075e-03 3.025e-03 1.350e-03
3.100 7.500e-04 2.315e-03 9.676e-04
3.200 5.550e-04 1.880e-03 6.871e-04
3.300 3.950e-04 1.470e-03 4.834e-04
3.400 3.100e-04 1.105e-03 3.369e-04
3.500 2.400e-04 8.150e-04 2.326e-04
3.600 1.950e-04 6.150e-04 1.591e-04
3.700 1.450e-04 4.300e-04 1.078e-04
3.800 1.100e-04 3.300e-04 7.235e-05
3.900 nan 2.250e-04 4.810e-05
4.000 nan 1.700e-04 3.167e-05
4.100 nan 1.200e-04 2.066e-05
4.200 nan nan 1.335e-05
4.300 nan nan 8.540e-06
4.400 nan nan 5.413e-06
4.500 nan nan 3.398e-06
4.600 nan nan 2.112e-06
4.700 nan nan 1.301e-06
4.800 nan nan nan
4.900 nan nan nan
5.000 nan nan nan
5.100 nan nan nan
5.200 nan nan nan
5.300 nan nan nan
5.400 nan nan nan
5.500 nan nan nan
5.600 nan nan nan
}\simtailb
\begin{tikzpicture}
\begin{axis}[
 name=simtA,
 width=0.5\linewidth, height=4.9cm,
 axis lines=left, tick align=outside,
 axis line style={black!65}, tick style={black!65},
 label style={font=\footnotesize}, tick label style={font=\footnotesize},
 title style={font=\small,yshift=-4pt}, clip=false,
 xmin=0, xmax=5.6, ymin=1e-6, ymax=1.0, ymode=log,
 xlabel={$t$}, title={(a) $\varsigma=(1,-1)$},
 legend style={at={(0.03,0.03)},anchor=south west,font=\scriptsize,draw=none,fill=none,cells={anchor=west}}]
\addplot[tsred,line width=0.8pt] table[x=t,y=up]{\simtaila};
\addlegendentry{upper tail}
\addplot[tsblue,line width=0.8pt] table[x=t,y=lo]{\simtaila};
\addlegendentry{lower tail}
\addplot[black,densely dashed,line width=0.6pt] table[x=t,y=gauss]{\simtaila};
\addlegendentry{Gaussian}
\end{axis}
\begin{axis}[
 name=simtB, at={(simtA.outer north east)}, anchor=outer north west,
 width=0.5\linewidth, height=4.9cm,
 axis lines=left, tick align=outside,
 axis line style={black!65}, tick style={black!65},
 label style={font=\footnotesize}, tick label style={font=\footnotesize},
 title style={font=\small,yshift=-4pt}, clip=false,
 xmin=0, xmax=5.6, ymin=1e-6, ymax=1.0, ymode=log,
 xlabel={$t$}, title={(b) $\varsigma=(1,1)$},
 legend style={at={(0.03,0.03)},anchor=south west,font=\scriptsize,draw=none,fill=none,cells={anchor=west}}]
\addplot[tsred,line width=0.8pt] table[x=t,y=up]{\simtailb};
\addlegendentry{upper tail}
\addplot[tsblue,line width=0.8pt] table[x=t,y=lo]{\simtailb};
\addlegendentry{lower tail}
\addplot[black,densely dashed,line width=0.6pt] table[x=t,y=gauss]{\simtailb};
\addlegendentry{Gaussian}
\end{axis}
\end{tikzpicture}
\caption{Tails of the two limit laws of Figure~\ref{fig:sim-piece}, on a logarithmic scale.
With $m$ and $s$ the mean and the standard deviation of the simulated limit $L$, the
curves show $\PP(L-m>ts)$ (upper tail) and $\PP(L-m<-ts)$ (lower tail),
and the corresponding curve for a Gaussian variable (dashed).}
\label{fig:sim-tails}
\end{figure}
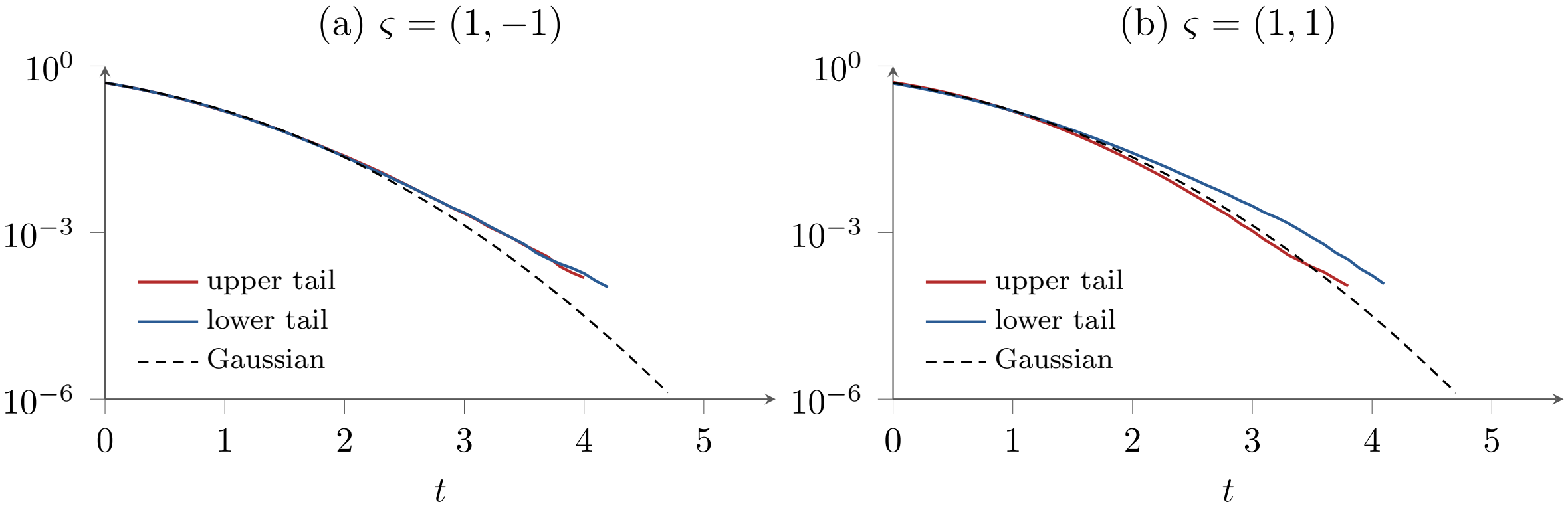
Figure~\ref{fig:sim-piece} shows the
results for two piecewise constant signals with change points $0.2$ and
$0.8$, with $x_0=0.4$ and $c=0.5$: in the first, the constancy piece containing
$x_0$ is a local maximum, $\varsigma=(1,-1)$, and in the second it forms a
monotone stretch, $\varsigma=(1,1)$. In both experiments the histogram of $\Delta_n$ is very close to
the simulated density of the limit; the Kolmogorov distance between the two
simulated distributions is at most $0.014$. In
Figure~\ref{fig:sim-piece} we also show the histogram of $\Delta_n$ when all
the levels of the signal, and hence all its jumps, are multiplied by three. It
cannot be distinguished from the first histogram, in agreement with the fact that the limit depends on the signs of the jumps and not on their sizes. Coming to the shapes of the densities, all simulated densities are unimodal and
bell-shaped. For piecewise constant signals the laws are shifted, and they need
not be symmetric about their mean. In particular, the limiting distribution seems to have a negative bias when the constancy piece forms a local maximum. 
On a logarithmic scale, the tails look different from
the Gaussian ones and they become nearly
linear, in agreement with the exponential tails of Proposition~\ref{lem:limit_laws}.

\subsection{Important aspects of Theorem~\ref{thm:main} and its proof}\label{subsec:main_imp_aspects}
Now that we have discussed the crucial properties of the limit, let us highlight certain important insights revealed by 
Theorem~\ref{thm:main} and its proof.\\
\\
\noindent\emph{1. Heavy-tailed errors and parametric rate of convergence.}
Most of the theory for TVD with the squared loss is concerned with Gaussian or
sub-Gaussian errors; see the discussions in \cite{MadridPadillaChatterjee} and \cite{MadridPadilla2024}. 
This includes the pointwise bounds in \cite{ZhangChatterjee} 
and \cite{Chat}. Heavier tails have been handled either by 
changing the loss, as in quantile versions of TVD and trend
filtering \cite{MadridPadillaChatterjee, ghoshal2026exact} or  for the squared loss by bounds
on the mean squared error under a fourth moment condition and an additional
condition on the tails in \cite{MadridPadilla2024}. To the best of our knowledge, Theorem~\ref{thm:main} is the first available result on TVD with squared loss that establishes optimal rate of convergence under
finite moments of order $2+\delta$. Let us briefly explain our idea behind this generalization. As we mentioned before, the iterated logarithmic factors in the pointwise bounds in \cite{ZhangChatterjee} originate from a non-asymptotic law of the iterated logarithm on the partial sums of data, where the logarithmic factor depends on the length of the associated discrete interval; see Lemma 9 therein. In contrast, we develop a new maximal inequality in Lemma~\ref{lem:env} where the upper bound contains a logarithmic factor that depends on the relative length of the discrete interval with respect to $n$, not the absolute length. This is exactly what helps us to obtain the parametric rate of convergence and it is the only place in the proof where we require finiteness of more than two moments. The key idea behind the proof of this maximal inequality is to decompose the interval lengths into dyadic
scales and apply Doob's and Rosenthal's inequalities at each
scale, where finite $2+\delta$ moments suffice. The logarithmic factor present in the bound is chosen to ensure summability of tail probabilities across scales, uniformly in $n$. See Remark~\ref{rem:envelope_bound} for the precise statement of this lemma, related discussion and Appendix~\ref{app:step1} for its proof.\\
\\
\emph{2. Unboundedness of the limiting process and failure of continuous mapping theorem.}
The natural first step towards the proof of Theorem~\ref{thm:main} is deriving the limiting distribution when the signal is constant. However, let us briefly illustrate the major obstacle one faces in that task. Assume without loss of generality that $f\equiv 0$ and $Y=\eps$. Thus, by \eqref{eq:chat}, the pointwise estimate at any point is a min-max/max-min of penalized averages of the errors only. By Donsker's invariance principle, the rescaled partial sum process of the errors weakly converges to a Brownian motion and one thus may be tempted to prove weak convergence of the process inside $\sup-\inf$ and then apply the continuous 
mapping theorem with the $\sup-\inf$ operator.
Unfortunately, this is not applicable in our setting due to 
two fundamental reasons. First, the natural choice of topology is the one induced by the
supremum norm, under which the max-min operation is Lipschitz
continuous. However, the limiting process of rescaled local
averages,
\begin{equation}\label{eq:functional_H}
H(u,v):=\frac{\sigma\{W(x_0+v)-W(x_0-u)\}}{u+v},
\end{equation}
is almost surely unbounded in every neighborhood of the origin,
as follows from the law of the iterated logarithm. Consequently,
weak convergence in the space of bounded functions equipped
with the supremum norm cannot be invoked. One may instead consider
the weaker topology of uniform convergence on compact subsets
away from the origin. While weak convergence of the process
can indeed be established under this topology, the max-min
functional is in general discontinuous with respect to it.
Secondly, the limiting penalty coefficient $C^{(0,0)}$ is discontinuous
and their finite-sample counterparts do not converge
uniformly. This difficulty persists even on domains bounded
away from the origin, making the verification of the sequential
continuity condition in the above theorem nontrivial.\\
\\
To overcome the first difficulty, we develop a truncation
argument in which we discard inner intervals of length less
than $\eta$ and outer intervals extending less than $2\eta$
on either side of $x_0$, where $\eta>0$ is the truncation parameter. We show that the probability that
this truncation changes the value of the max-min functional
vanishes as $\eta\downarrow0$, both in the limit and uniformly
for all sufficiently large $n$ in the finite-sample setting.
On the resulting localized domain, we overcome the second
difficulty by exploiting the direction of the discontinuities
of the penalty coefficients to establish the requisite
sequential continuity property
(see Lemma~\ref{lem:main_lemma_weak_convergence}).
\smallskip

\noindent
\emph{3. Piecewise constant signals and an oracle estimator.}
A fundamental question in the piecewise constant setting is how
information from the neighboring levels of the signal propagates
to the TVD fit at the target location $x_0$. To understand this,
consider the setting of Theorem~\ref{thm:main} and let
$$
\ell_n:=\lceil n\tau_{\ell}\rceil,\qquad
r_n:=\lceil n\tau_r\rceil-1,
$$
with $\ell_n=1$ if $\tau_{\ell}=0$ and $r_n=n$ if $\tau_r=1$,
so that $[\ell_n:r_n]$ is the interval of constancy of the signal
containing $i_0$. Let $[\hat\ell_n:\hat r_n]$ denote the maximal
interval containing $i_0$ on which the TVD fit $\hat\theta$ is
constant. Now, consider the hypothetical situation where we are given this estimated constancy
interval and the fitted values outside it. It follows immediately
from \eqref{eqn:tvd_defn} that the influence of the latter on
$\hat\theta_{i_0}$ is entirely captured by the two neighboring
fitted values $\hat\theta_{\hat\ell_n-1}$ and
$\hat\theta_{\hat r_n+1}$. Indeed,
$$
\hat\theta_{i_0}
=\argmin_{t\in\R}\Big\{
\frac12\sum_{i=\hat\ell_n}^{\hat r_n}(Y_i-t)^2
+\lambda_n|t-\hat\theta_{\hat\ell_n-1}|
+\lambda_n|\hat\theta_{\hat r_n+1}-t|
\Big\},
$$
where the corresponding penalty term is omitted if an end point
coincides with a sample boundary.
In fact, the first-order optimality conditions reveal that even
less information suffices. Indeed, the TVD estimator satisfies
$$
\hat\theta_i-Y_i+\lambda_n(z_{i-1}-z_i)=0,
\qquad 1\le i\le n,
$$
where $z_0=z_n=0$ and
$z_i\in\partial|\cdot|(\hat\theta_{i+1}-\hat\theta_i)$,
$1\le i<n$. Summing these identities over the estimated
interval of constancy gives
$$
\hat\theta_{i_0}
=\bar Y_{[\hat\ell_n:\hat r_n]}
+\frac{\lambda_n}{\hat r_n-\hat\ell_n+1}
\big(z_{\hat r_n}-z_{\hat\ell_n-1}\big).
$$
By maximality of the estimated interval of constancy, the two dual
variables are precisely the signs of the fitted jumps at its
end points, with the usual convention at the sample boundaries.
Thus, given the estimated interval of constancy and the observations
within it, knowledge of these two signs alone suffices to
determine the fitted value at $i_0$.

However, the primary challenge is that the estimated constancy
interval is itself data dependent and need not coincide with
the true interval of constancy. A key technical contribution of our work is that by the same optimality conditions, the influence
of the observations outside the \emph{true} interval of constancy
on the entire fit is captured by the two dual variables
$z_{\ell_n-1}$ and $z_{r_n}$ (see Lemma~\ref{lem:restrict}).
Although these variables need not be signs of fitted jumps,
we show in Lemma~\ref{lem:conv_sign_variables} that, for
$\lambda_n=c\sqrt n$ with any fixed $c>0$,
$$
z_{\ell_n-1}\overset{\PP}{\longrightarrow}\varsigma_{\ell},
\qquad
z_{r_n}\overset{\PP}{\longrightarrow}\varsigma_r.
$$
Remarkably, this holds for every configuration of jump signs,
without requiring exact recovery of the change points.

This suggests replacing the two dual variables by their
probabilistic limits. Accordingly, consider an oracle who knows
the locations and signs of the jumps at the ends of the
interval of constancy containing $x_0$, but not their magnitudes.
Let the oracle fit an ordinary TVD estimator $\widetilde\theta$
with the same tuning parameter $\lambda_n$ to the modified
observations
\begin{equation}\label{eq:oracle_data}
\widetilde Y_i
:=Y_i-\lambda_n\varsigma_{\ell}\1\{i=\ell_n\}
+\lambda_n\varsigma_r\1\{i=r_n\},
\qquad \ell_n\le i\le r_n.
\end{equation}
We show in Proposition~\ref{prop:oracle_est_asymp_equiv} that
$$
n^{1/2} \big|\hat\theta_{i_0}
-\widetilde\theta_{i_0-\ell_n+1}\big|
\overset{\PP}{\longrightarrow}0.
$$
This asymptotic equivalence allows us to extend our proof for
a constant signal to the piecewise constant setting. More
importantly, it provides a precise understanding of the local
adaptivity of TVD. For a fixed piecewise constant signal, the
limiting distribution depends on $f_0$ only through the position
of $x_0$ within its interval of constancy and the signs of the
jumps at its end points. Thus, with a tuning parameter that
does not depend on $f_0$, TVD automatically isolates the
interval of constancy containing $x_0$.

\subsection{Organization of the paper}\label{subsec:organization}

The rest of the paper is organized as follows. In Section~\ref{sec:isotonic}, we build connections between the 
pointwise limit law of TVD and that of the classical isotonic least squares estimator culminating in the statement of Theorem~\ref{thm:large_c}. Sections~\ref{sec:proof} and \ref{sec:proof_isotonic} contain the proofs of Theorem~\ref{thm:main} and Theorem~\ref{thm:large_c} 
respectively. Section~\ref{sec:summary} summarizes our
contributions. Proofs of all the intermediate results used in Sections~\ref{sec:proof} and \ref{sec:proof_isotonic} are collected in appendices~\ref{app:null} and \ref{app:isotonic}. In 
appendix~\ref{app:limit_laws}, we give the proof of Proposition~\ref{lem:limit_laws}.\\
\\
\emph{Notation.} For integers $s\le t$ we write $[s:t]=\{s,s+1,\dots,t\}$ and
$[n]=[1:n]$; such sets are called (discrete) intervals. The number of elements
of an interval $I$ is denoted by $|I|$, and for a vector $y$ we write
$\bar y_I=|I|^{-1}\sum_{j\in I}y_j$. We write $a\wedge b$ and $a\vee b$ for the
minimum and the maximum of two real numbers, $x_+=x\vee0$, $\lfloor x\rfloor$
and $\lceil x\rceil$ for the integer part of $x$ and the smallest integer not
smaller than $x$, $\1\{\cdot\}$ for the indicator of an event or a condition,
and $\operatorname{sign}(x)\in\{-1,0,1\}$ for the sign of $x$. For a function
$f$ on $[0,1]$, $f(x-)$ denotes the left limit at $x$. For a function $h$ on a
set $T$ we write $\|h\|_T=\sup_{t\in T}|h(t)|$. We denote a standard Brownian motion on $[0,1]$ by $W$. We use $\mathbb P$, $\mathbb E$ and ${\rm Var}$ to denote the law, expectation, and variance respectively for both the 
probability space associated with the observed sample $Y$ and 
the Brownian motion $W$; the intended meaning will always be clear from the context. Convergence in distribution and
in probability are denoted by $\xrightarrow{\ d\ }$ and
$\overset{\PP}{\longrightarrow}$, equality in distribution by
$\overset{d}{=}$, and $X_n=o_\PP(a_n)$ means that $X_n/a_n\to0$ in probability.

\smallskip

We work with $\lambda_n = c n^{1/2},\, n \ge 1$ where the 
parameter $c > 0$ does not depend on $n$. Also, $i_0=\lceil nx_0\rceil$ and $\Delta_n$ is the statistic defined in 
Section~\ref{subsec:main}. $W$ denotes a standard Brownian 
motion on $[0,1]$ and $B$ denotes a standard two-sided 
Brownian motion, i.e., $B(t)=B_1(t)$ and $B(-t)=B_2(t)$ for $t\ge0$, where $B_1$ and
$B_2$ are independent standard Brownian motions. Pairs $(a,b)$ and $(u,v)$ of nonnegative numbers always stand for the outer interval $[x_0-a,x_0+b]$ and the inner interval $[x_0-u,x_0+v]$ and their discrete counterparts are denoted by 
$J_n(a,b)$ and $I_n(u,v)$ respectively. The letter $C$ with 
indices or arguments, as in $C_{I,J}$, $C_n(a,b;u,v)$ and $C(a,b;u,v)$, always denote coefficients of the penalty terms; without arguments. On the other hand, we use $C'$ to denote finite positive constants that depend at most on $\delta, \sigma$ and $\E(|\eps_1|^{2 + \delta})$ and whose 
exact value may change from place to place. 

\section{Connection with isotonic regression}\label{sec:isotonic}

The min-max/max-min formula in \eqref{eq:chat} resembles the min-max/max-min formula for the classical isotonic least 
squares regression. The latter estimator is defined as 
\begin{equation}\label{eq:isotonic_estimator}
\widehat \theta^{\mathrm{iso}}
:=\underset{\theta_1\le\cdots\le\theta_n}
{\operatorname{argmin}}\;
\sum_{i=1}^n(Y_i-\theta_i)^2,
\end{equation}
and the pointwise value of this estimator (see
\cite{RWD}) is given by
$$\hat\theta^{\mathrm{iso}}_i=\max_{s\le i}\min_{t\ge i}\bar Y_{[s:t]}=\min_{s\le i}\max_{t\ge i}\bar Y_{[s:t]}.$$
The connection between TVD and isotonic regression goes beyond mere resemblance between their min-max/max-min 
representations. Indeed, for a function that is increasing in a neighborhood of $x_0$, \cite[Theorem~12]{MvdG} shows that when the tuning parameter $\lambda_n$ grows faster than $n^{1/3}$ but slower than $n^{2/3}$, TVD behaves near $x_0$ 
like the isotonic least squares estimator and converges at 
the nonparametric rate $n^{-1/3}$ to the classical Chernoff's distribution. The Chernoff's distribution is ubiquitous in the 
shape-constrained estimation literature (see, for instance, 
\cite{groeneboom}) and is defined as the slope at $0$ of the  greatest convex minorant of the map $t\mapsto B(t) + t^2$ where $B$ is a standard two-sided Brownian motion. For 
piecewise constant signals, it is therefore natural to ask how 
the limits in Theorem~\ref{thm:main} are related to the limit 
of the isotonic least squares estimator that is fitted to the observations in the corresponding interval of constancy. We answer this question in this section. 

\smallskip

We show that the two limits are different for every
value of $c$. In the spirit of \cite{MvdG}, by looking at the limiting behavior of the random variable $L$ as $c\to\infty$, we then deduce that the isotonic limit is recovered exactly when the underlying interval of constancy forms a monotone stretch. However, we also show that such recovery is not possible for a constant signal or when the jumps at the two ends are in two different directions. To 
the best of our knowledge, this is the first work to establish such precise connection between the large sample behavior of 
the two estimators under piecewise constant signals.

\smallskip

Let us start with describing the pointwise limit of the 
isotonic regression estimator when the signal is constant. In 
our notation, it was shown in \cite[Corollary~2.6]{HanKato} 
that for $x_0\in (0,1)$, constant $f_0$ and sub-exponential errors,
\begin{equation}\label{eq:iso_flat}
\sqrt n\,\big(\hat\theta^{\mathrm{iso}}_{i_0}-f_0(x_0)\big)\ \xrightarrow{\ d\ }\
\sup_{0<u\le x_0}\ \inf_{0\le v\le1-x_0}\
\frac{\sigma\big(W(x_0+v)-W(x_0-u)\big)}{u+v}.
\end{equation}
In fact, the result bounded the Kolmogorov distance between the two sides by a constant multiple of $n^{-1/2}$ up to a 
logarithmic factor. The right-hand side of \eqref{eq:iso_flat} is the left derivative at $x_0$ of the greatest convex
minorant of $\sigma W$ on $[0,1]$. The analogous statement for the Grenander estimator of a density which is flat on an interval goes back to \cite{CD99}.

\smallskip

It is convenient to state the results of this section for a general constancy
piece. In the setting of Section~\ref{subsec:main}, for $0\le u\le x_0 - \tau_{\ell}$ and
$0\le v\le \tau_r - x_0$ with $u+v>0$, we write in the spirit of \eqref{eq:functional_H} that
$$
H(u,v):=\frac{\sigma\big(W(x_0+v)-W(x_0-u)\big)}{u+v}
$$
for the limit of the rescaled local averages and define
\begin{equation}\label{eq:iso_updown}
\mathbb D^{\uparrow}:=\sup_{0<u\le x_0 - \tau_{\ell}}\ \inf_{0\le v\le \tau_r - x_0}H(u,v),
\qquad
\mathbb D^{\downarrow}:=\sup_{0<v\le \tau_r - x_0}\ \inf_{0\le u\le x_0 - \tau_{\ell}}H(u,v).
\end{equation}
For a constant signal, 
$$x_0 - \tau_{\ell}=x_0, \,\, \tau_r - x_0=1-x_0,$$ 
and $\mathbb D^{\uparrow}$ is the
right side of \eqref{eq:iso_flat}. In general, by \eqref{eq:iso_flat} and the Brownian scaling, $\mathbb D^{\uparrow}$ is the limit at $x_0$ of the isotonic least squares estimator computed from the observations in the 
interval of constancy $[l_n:r_n]$ alone. Similarly $\mathbb D^{\downarrow}$ is the corresponding limit for the 
{\em antitonic} least squares estimator which is obtained by applying \eqref{eq:iso_flat} to the observations in the 
reversed order. Both random variables are almost surely
finite, since $$|H(u,v)|\le\sigma\,\frac{\mathrm{osc}(W)}{u+v},$$ where
$\mathrm{osc}(W)$ denotes the difference between the maximum and the minimum of $W$ over $[\tau_{\ell},\tau_r]$. In the following proposition, we show that the pointwise limit of TVD is different from the limit of isotonic regression for every (deterministic) value of $c > 0$. Moreover, we make another simple observation: when the underlying signal is constant, the monotonicity constraint in isotonic regression induces a systematic directional bias in the pointwise limit, whereas TVD remains asymptotically unbiased throughout the interior of $[0,1]$.
\begin{proposition}\label{prop:iso_different}
Assume the setting of Section~\ref{subsec:main} with an 
arbitrary configuration $\varsigma$ of jump signs and put $m_0:=\min\{x_0 - \tau_{\ell},\tau_r - x_0\}$. Write
$\mathbb D^\uparrow(x_0)$ for the limit of the isotonic regression estimator fitted inside the flat region $[\tau_{\ell},\tau_r)$.
\begin{enumerate}
\item[(i)] \emph{Tails of the isotonic limit.} For every $\mu>0$, we have
\begin{align*}
\PP\big(\mathbb D^{\uparrow}(x_0)\ge\mu\big)&\le
\exp\Big(-\frac{\mu^2\,\tau_r - x_0^2}{2\sigma^2(x_0 - \tau_{\ell}+\tau_r - x_0)}\Big), \mbox{ and}\\
\PP\big(\mathbb D^{\uparrow}(x_0)\le-\mu\big)&\le
\exp\Big(-\frac{\mu^2\,x_0 - \tau_{\ell}^2}{2\sigma^2(x_0 - \tau_{\ell}+\tau_r - x_0)}\Big).
\end{align*}
\item[(ii)] Suppose $f_0$ is constant on $[0,1]$. Then, the map $x_0\mapsto\E(\mathbb D^\uparrow(x_0))$ is strictly
increasing on $(0,1)$. Moreover, 
$$\E(\mathbb D^\uparrow(x_0))
\begin{cases}
<0, & \text{if } x_0<1/2,\\
=0, & \text{if } x_0=1/2,\\
>0, & \text{if } x_0>1/2.
\end{cases}$$
\end{enumerate}
Consequently, for every $c>0$ and $x_0 \in (0, 1)$, the laws 
of $L$ (which depends on $c$) and $\mathbb D^{\uparrow}$ are different. Further, when $x_0\neq \frac{1}{2}$, isotonic regression is asymptotically biased whereas TVD is asymptotically unbiased.
\end{proposition}
According to \cite[Theorem~12]{MvdG}, TVD is `close' to 
isotonic regression when the tuning parameter is large and the signal is increasing near the point of interest. In our setting, the tuning parameter $\lambda_n$ is $c n^{1/2}$ and 
the natural counterpart is to let $c\to\infty$ in the limits of
Theorem~\ref{thm:main}. In the next theorem, $L$, $\mathbb
D^{\uparrow}$ and $\mathbb D^{\downarrow}$ are constructed 
from the same Brownian motion $W$. Moreover, we would like to point out that the limiting random variable $L$ depends on the vector of jump signs $\varsigma$ and the constant $c$ (recall \eqref{def:LU}), we keep $\varsigma$ fixed and look at the limit of $L$ as $c\to \infty$. So, $c$ can be thought of as a parameter in this result, but we make that implicit in the notations. 
\begin{theorem}\label{thm:large_c}
Assume the setting of Section~\ref{subsec:main} and let
$$
c_0:=\frac{\sigma\,\mathrm{osc}(W)}{2}\Big(1+\frac{\tau_r- \tau_{\ell}}{\min\{x_0 - \tau_{\ell},\tau_r - x_0\}}\Big),
$$
where $\mathrm{osc}(W)$ is the difference between the maximum and the minimum
of $W$ over $[\tau_{\ell},\tau_r]$.
\begin{enumerate}
\item[(i)]\emph{Constant signal.} If $f_0$ is constant, then
$L=\sigma W(1)$ for every $$c\ge\sigma\sup_{0\le t\le1}|W(t)-tW(1)|.$$
\item[(ii)]\emph{Jumps in the same direction.} If $\varsigma=(1,1)$ (resp. $(-1, -1)$), then almost surely $L=\mathbb D^{\uparrow}$ (resp. $\mathbb D^{\downarrow}$) for every $c\ge c_0$.
\item[(iii)] \emph{All other configurations.} If
$\varsigma_{\ell}\ne\varsigma_{r}$, then almost surely
$$
\lim_{c\to\infty}\Big\{L-\frac{c\,(\varsigma_{r}-\varsigma_{\ell})}{\tau_r- \tau_{\ell}}\Big\}
=\frac{\sigma\{W(\tau_r)-W(\tau_{\ell})\}}{\tau_r- \tau_{\ell}} .
$$
\end{enumerate}
In particular, as $c\to\infty$, $\PP(L=\sigma W(1))\to1$ in case (i), $\PP(L=\mathbb D^{\uparrow})\to1$ (resp. $\PP(L=\mathbb D^{\downarrow})\to1$) in case (ii) and
$L-\frac{c\,(\varsigma_{r}-\varsigma_{\ell})}{\tau_r- \tau_{\ell}}$ converges in distribution
to the $N\big(0, \frac{\sigma^2}{\tau_r- \tau_{\ell}}\big)$ distribution in case (iii).
\end{theorem}

Let us now discuss some important aspects of 
Theorem~\ref{thm:large_c}.\\
\\
\emph{Case (ii)} is the counterpart, for a flat piece, of \cite[Theorem~12]{MvdG}. If the signal jumps upward at both ends of the interval of constancy,
then it is nondecreasing in a neighborhood of the piece, and on the event $\{c_0\leq c\}$,
the limit of TVD at $x_0$ is exactly the limit of the isotonic least squares
estimator based on the observations in the piece. In the
proof, the coefficient $C$ vanishes on the pairs for which the outer
interval reaches the right end of the constant piece and the inner interval shares its
left end point with the outer one; for $c\ge c_0$ all the other pairs carry a
penalty which is too large for them to matter, and the max-min defining $L$ reduces to the max-min in \eqref{eq:iso_updown}.\\
\\
\emph{Case (i)} shows that this is not what happens under a constant signal.
Here, the limit
of TVD then coincides with the limit $\sigma W(1)$ of the sample mean, which
is Gaussian, and it does not approach the isotonic limit \eqref{eq:iso_flat},
whatever the value of $c$; recall that by
Proposition~\ref{prop:iso_different}(ii), the latter is not symmetric about
zero when $x_0\ne\frac12$.  The only outer interval
for which no inner interval carries a negative coefficient in the max-min form of $L$ is the whole of
$[0,1]$, and for this outer interval the coefficient vanishes only when the
inner interval is $[0,1]$ as well, see \eqref{tab:penalty_coefficients} for the values of the limiting penalty coefficient. For large $c$, only this pair matters, and
it gives the average over the whole sample. This validates the intuition that for large enough tuning parameter, the TV penalty dominates the squared loss and the sample mean is fitted to every design point.\\
\\
\emph{Case (iii)} covers a piece on which the signal has a local maximum or a
local minimum, and the pieces adjacent to the boundary of $[0,1]$. Here $L$ has no limit as $c\to\infty$: it diverges to $-\infty$
if $\varsigma_{\ell}>\varsigma_{r}$ and to $+\infty$ if $\varsigma_{\ell}<\varsigma_{r}$,
almost surely and linearly in $c$. However, after subtracting the bias of $c(\varsigma_{r}-\varsigma_{\ell})/(x_0 - \tau_{\ell}+\tau_r - x_0)$, 
the limit is the Gaussian limit of the average of the errors over the piece.
This shows that for large $c$, the estimator at $x_0$ behaves like the average of the
observations inside the interval of constancy, but shifted towards the levels of the neighboring
pieces.

\smallskip

We emphasize that Theorem~\ref{thm:large_c} concerns the limit laws of
Theorem~\ref{thm:main}: the sample size tends to infinity first, and then
$c\to\infty$. It suggests that analogous statements could perhaps hold for the estimator
itself when $\lambda_n/\sqrt n\to\infty$ and $\lambda_n/n\to0$, but these
require separate arguments, because the oracle approximation of
Proposition~\ref{prop:oracle_est_asymp_equiv} is proved for $\lambda_n=c\sqrt n$
only. We do not pursue this direction in the present work.

\section{Proof of Theorem~\ref{thm:main}}\label{sec:proof}
In this section, we prove Theorem~\ref{thm:main} assuming several intermediate results established in Appendix~\ref{app:null}. We state the specific consequences needed wherever they are used, allowing the reader to follow the argument without consulting the appendix.

Let us start with the case when $f_0$ is constant so that
$$\tau_{\ell} = 0,\: \tau_r = 1,\,\, x_0 - \tau_{\ell} = x_0,\,\, \tau_r - x_0  = 1-x_0 \,\,\, \mbox{and } \,\,\, \varsigma=(0,0)$$
 Here, $\wL(a)=1-\tfrac12\1\{a=x_0\}$ and $\wR(b)=1-\tfrac12\1\{b=1-x_0\}$.  For the ease of presentation,  we derive the limit of the
max-min functional at the point $x_0=\tfrac12$. The proof for any other
interior point can be carried out similarly in this case with some minor changes, we omit such details for conciseness. While we will not provide proofs for all the auxiliary results required in this section, we will refer the reader to the appropriate area in Appendix~\ref{app:null} where the detailed proofs can be found.

Since
the TVD objective is equivariant under adding a constant to $(Y,\theta)$, we
may assume without loss of generality that $f_0\equiv0$, so that
$$
Y=\eps := (\eps_1, \ldots, \eps_n),\qquad i_0=\lceil n/2\rceil,\qquad
\Delta_n=\sqrt n\,\hat\theta^{(\lambda_n)}_{i_0}.
$$
For $x_0=\tfrac12$ and a constant signal, it is perhaps convenient to write the limit in terms of the (standard) two-sided Brownian motion
\begin{equation}\label{def:two_sided}
B(t):=W(\tfrac12+t)-W(\tfrac12), \quad |t|\le\tfrac12.
\end{equation}
Then, $$Z(a,b;u,v)=\{\sigma(B(v)-B(-u))+2c\,C(a,b;u,v)\}/(u+v)$$ with $(a,b)\in[0,\tfrac12]^2$. \\
\\
The pointwise formula \eqref{eq:chat} at $i=i_0$ is a max-min over pairs of
nested discrete intervals around $i_0$. The first step is to index these
intervals by the points of a fixed square, so that the finite-sample
functional and its candidate limit are defined on the same domain.\\
\\
Let us write $P_{\max}:=i_0-1$ and $Q_{\max}:=n-i_0$, so that the intervals
$J\subseteq[n]$ containing $i_0$ are exactly the intervals
$[\,i_0-P:i_0+Q\,]$ with $0\le P\le P_{\max}$ and $0\le Q\le Q_{\max}$. With
$i_0=\lceil n/2\rceil$, we have $P_{\max}=\lceil n/2\rceil-1\le\lfloor n/2\rfloor$
and $Q_{\max}=\lfloor n/2\rfloor$. For $a,b\in[0,\tfrac12]$, define
\begin{equation}\label{eq:pnqn}
p_n(a):=\lfloor an\rfloor\wedge P_{\max},\qquad
q_n(b):=\lfloor bn\rfloor\wedge Q_{\max},
\end{equation}
and set
\begin{equation}\label{eq:JnIn}
J_n(a,b):=\big[\,i_0-p_n(a)\;:\;i_0+q_n(b)\,\big],\qquad
I_n(u,v):=\big[\,i_0-p_n(u)\;:\;i_0+q_n(v)\,\big],
\end{equation}
so that $I_n(u,v)\subseteq J_n(a,b)$ whenever $0\le u\le a$ and $0\le v\le b$.
Write
\begin{equation}\label{eq:D_n}
    D_n(u,v):=\frac{|I_n(u,v)|}{n}=\frac{p_n(u)+q_n(v)+1}{n}.
\end{equation}

Thus, $(a,b)$ records the lengths of the two parts of the outer interval on
either side of $i_0$, as fractions of $n$, and $(u,v)$ does the same for the
inner interval. Lemma~\ref{lem:param} shows that the parameters $(a,b)$ and $(u,v)$ run exactly over the pairs of
nested intervals $i_0\in I\subseteq J$ of $[n]$; each of $a,b,u,v$ is
rounded down to the grid $\{0,\tfrac1n,\tfrac2n,\dots\}$, so that the rescaled
length $D_n(u,v)$ of $I_n(u,v)$ differs from $u+v$ by at most $1/n$. Now, define the following weights
\begin{equation}\label{eq:wn}
w_{\ell, n}(a):=1-\tfrac12\1\{p_n(a)=P_{\max}\},\qquad
w_{r, n}(b):=1-\tfrac12\1\{q_n(b)=Q_{\max}\},
\end{equation}
and, for $(a,b)\in[0,\tfrac12]^2$, $0\le u\le a$, $0\le v\le b$,
\begin{equation}\label{eq:Cn}
C_n(a,b;u,v):=1-w_{\ell, n}(a)\,\1\{p_n(u)=p_n(a)\}-w_{r, n}(b)\,\1\{q_n(v)=q_n(b)\}. 
\end{equation}

Now, let us define the following two-point processes:
\begin{equation}\label{eq:Hn}
H_n(u,v):=\sqrt n\,\bar\eps_{I_n(u,v)},\qquad (u,v)\in[0,\tfrac12]^2 ,
\end{equation}
and, since
$\sqrt n\cdot2\lambda_n/|I_n(u,v)|=2c/D_n(u,v)$ by \eqref{eq:D_n}, define
\begin{align}
Z_n(a,b;u,v)&:=H_n(u,v)+\frac{2c}{D_n(u,v)}\,C_n(a,b;u,v),\label{eq:Zn}\\
Z'_n(a,b;u,v)&:=H_n(u,v)-\frac{2c}{D_n(u,v)}\,C_n(a,b;u,v),\label{eq:Zn'}
\end{align}
and
\begin{equation}\label{eq:LnUn}
\begin{aligned}
L_n&:=\sup_{(a,b)\in[0,\frac12]^2}\ \inf_{\substack{0\le u\le a\\ 0\le v\le b}} Z_n(a,b;u,v),\\
U_n&:=\inf_{(a,b)\in[0,\frac12]^2}\ \sup_{\substack{0\le u\le a\\ 0\le v\le b}}
Z_n'(a,b;u,v).
\end{aligned}
\end{equation}
It follows from \eqref{eq:chat} and Lemmas~\ref{lem:param}-\ref{lem:Cn} that 
\begin{equation}\label{prop:exact}
    L_n=\Delta_n=U_n.
\end{equation}
Thus the statistic of interest can be expressed as a sup--inf 
(or inf--sup) of the process $Z_n$ over a domain which does 
not depend on $n$. Let us now compare this to the continuum picture. Accordingly, for $(a,b)\in[0,\frac12]^2$, $0\le u\le a$ and $0\le v\le b$ we set
\begin{equation}\label{eq:wcont}
\wL(a):=1-\tfrac12\1\{a=\tfrac12\},\qquad \wR(b):=1-\tfrac12\1\{b=\tfrac12\} \:\:\mbox{ and}
\end{equation}
\begin{equation}\label{eq:Ccont}
C(a,b;u,v):=1-\wL(a)\,\1\{u=a\}-\wR(b)\,\1\{v=b\}.
\end{equation}
Also, for $u+v>0$, let
\begin{align}\label{defn:limit_Z_defn}
Z(a,b;u,v)&:=\frac{\sigma\big(B(v)-B(-u)\big)}{u+v}+\frac{2c}{u+v}\,C(a,b;u,v).
\end{align}
Recalling the definition of $L$ from \eqref{def:LU}, we can therefore write
\begin{equation}\label{eq:Lc}
L = \sup_{\substack{(a,b)\in[0,1/2]^2\\ a+b>0}}\ \
\inf_{\substack{0\le u\le a,\ 0\le v\le b\\ u+v>0}}Z(a,b;u,v).
\end{equation}
In view of \eqref{prop:exact} and Remark~\ref{rem:mirror} 
below, it suffices to show that $L_n\xrightarrow{\ d\ }L$. 
\begin{remark}\label{rem:mirror}
Both suprema and infima in \eqref{eq:LnUn} are over finitely many distinct
values, because $Z_n$ and $Z_n'$ depend on $(a,b,u,v)$ only through the four
integers \sloppy$p_n(a),q_n(b),p_n(u),q_n(v)$. Hence they are attained, and $L_n,U_n$ are measurable functions of $\eps$. Writing $L_n(\eps)$ for
the dependence on the error vector, the identity $\sup(-x)=-\inf x$ applied
twice gives
\begin{equation}\label{eq:UL}
U_n(\eps)=-L_n(-\eps).
\end{equation}
Since $-\eps$ satisfies \eqref{eq:errors} whenever $\eps$ does, every
statement about the max-min functional $L_n$ yields the corresponding
statement about the min-max functional $U_n$. This is why we only prove the weak convergence
$L_n$ in our subsequent analysis. We then separately argue why the two random variables $L$ and $U$ not only have same law, but they are equal almost surely, given they are defined on the same Brownian motion.
\end{remark}

Now, as we have already discussed, continuous mapping theorem with max-min functional can not be used here, as that functional is continuous with respect to the supremum norm, but the supremum norm of the limiting process is not finite. Moreover, the Brownian part of the limiting process is unbounded itself in the full domain and the penalty coefficients lack continuity. To overcome these obstacles, we proceed in two steps. First, we remove from
the domain the regions which are responsible for the unboundedness, by a
localization argument. Secondly, on the localized domain we do not treat
$Z_n$ as a single process. Only the noise part $H_n$ is treated as a random
process; the penalty part is deterministic, and its limit is taken inside the
max-min by an argument which uses the direction of the discontinuities of
$C$ (Lemma~\ref{lem:main_lemma_weak_convergence}). Let us now describe our localization scheme.

\smallskip

The three difficulties described above are caused by two kinds of intervals:
inner intervals which are short, that is, with $u+v$ close to zero, and outer
intervals which have a short side, that is, with $a$ or $b$ close to zero. If
the intervals at which the max-min in \eqref{eq:LnUn} is attained are, with
high probability, of neither kind, then the two regions can be removed from
the domain without changing the value of $L_n$, and on the remaining domain
$H$ is bounded and continuous.

\smallskip

It is instructive to compare with the role of localization in the asymptotic
theory of $M$-estimators; see \cite{KimPollard} and
\cite[Section~3.2]{VW}. There, one first shows that the optimizer lies in a
shrinking neighborhood of the true parameter, and the rate at which this
neighborhood shrinks is the rate of convergence of the estimator, which has
to be determined as part of the argument. Here the situation is different. The
normalization $\sqrt n$ is already built into the macroscopic
parametrization, and the regions to be removed are neighborhoods of the
singular set of the limit process, of a fixed size $\eta$. All that is needed
is that the probability that the truncation changes the value of the
max-min tends to zero as $\eta\downarrow0$, uniformly for large $n$. No rate
of decay in $\eta$ is required, and $\eta$ is not coupled with $n$: we let
$n\to\infty$ for fixed $\eta$, and then let $\eta\downarrow0$. This is
formalized by the following elementary lemma, which goes back to
\cite{Rao}.

\begin{lemma}[Rao (1969)]\label{lem:rao}
Suppose that three families of random variables $\{W_{n,\eta}\}$, $\{W_n\}$ and
$\{W_\eta\}$, and a random variable $W$, satisfy:
\begin{enumerate}
\item $\lim_{\eta\to0}\PP(W_\eta\ne W)=0$.
\item $\lim_{\eta\to0}\limsup_{n\to\infty}\PP(W_{n,\eta}\ne W_n)=0$;
\item for every $\eta>0$, $W_{n,\eta}\xrightarrow{\ d\ }W_\eta$ as $n\to\infty$;
\end{enumerate}
Then $W_n\xrightarrow{\ d\ }W$ as $n\to\infty$.
\end{lemma}

We now describe the localization scheme used in our setup. Throughout,
$\eta\in(0,\tfrac18]$ is the localization parameter. For
$(a,b)\in[0,\frac12]^2$ let
\begin{equation}\label{eq:D(a,b)}
\begin{split}
D(a,b)&:=\{(u,v):0\le u\le a,\ 0\le v\le b,\ u+v>0\},\\
D_{\eta}(a,b)&:=\{(u,v)\in D(a,b):\ u+v\ge\eta\},
\end{split}
\end{equation}
and define the
localized quantities
\begin{equation}\label{eq:localized}
\begin{aligned}
L_{n,\eta}&:=\sup_{(a,b)\in[2\eta,\frac12]^2}\ \inf_{(u,v)\in D_{\eta}(a,b)}Z_n(a,b;u,v),\\
L_{\eta}&:=\sup_{(a,b)\in[2\eta,\frac12]^2}\ \inf_{(u,v)\in D_{\eta}(a,b)}Z(a,b;u,v).
\end{aligned}
\end{equation}
In the light of Lemma~\ref{lem:rao}, applied with $W_{n,\eta}=L_{n,\eta}$,
$W_n=L_n$, $W_\eta=L_{\eta}$ and $W=L$, the convergence
$L_n\xrightarrow{\ d\ }L$ follows from the next proposition.
\begin{proposition}\label{prop:rao_in_our_case}
Under the settings of Section~\ref{subsec:main}, the followings hold.
    \begin{enumerate}
    \item[(1)]Almost surely, there is a random $\eta_*>0$ with $L_{\eta}=L$ for every
$\eta\in(0,\eta_*]$.  Consequently
$\displaystyle\lim_{\eta\downarrow0}\PP(L_{\eta}\ne L)=0$.
 \item [(2)] $\displaystyle\lim_{\eta\downarrow0}\limsup_{n\to\infty}\PP\big(L_{n,\eta}\ne L_n\big)=0 .$
 \item [(3)] For every fixed $\eta\in(0,\frac18]$, $L_{n,\eta}\xrightarrow{\ d\ }L_{\eta}$.
\end{enumerate}
\end{proposition}
Let us now prove Proposition~\ref{prop:rao_in_our_case}.
\begin{proof}[Proof of Proposition~\ref{prop:rao_in_our_case}-(1)] We will need some new definitions. To this end, for 
$(a,b)\in[0,\frac12]^2$ such that $a+b>0$, let
\begin{equation}\label{eq:defn_I}
   \mathbb I(a,b):=\inf_{(u,v)\in D(a,b)}Z(a,b;u,v). 
\end{equation}
Similarly, if $a+b\ge\eta$, let
\begin{equation}\label{eq:I_eta}
    \mathbb I_\eta(a,b):=\inf_{(u,v)\in D_{\eta}(a,b)}Z(a,b;u,v),
\end{equation}
(recall \eqref{eq:D(a,b)} for $D_{\eta}$). In view of these definitions and \eqref{eq:localized}, we can write
$$L=\sup_{\substack{(a,b)\in[0,1/2]^2\\a+b>0}}\mathbb I(a,b)
\: \mbox{ and } \:
L_{\eta}=\sup_{(a,b)\in[2\eta,\frac12]^2}\mathbb I_\eta(a,b).
$$
By Lemma~\ref{lem:outer}, the outer supremum in the definition of $L$ is attained away from $0$, i.e., there almost surely 
exists a random $\eta_0>0$ such that
$$L=\sup_{(a,b)\in [\eta_0,\,1/2]^2} \mathbb I (a,b).$$
Let us now compare $\mathbb I(a,b)$ against $\mathbb I_{\eta}(a,b)$. By Lemma~\ref{lem:inner}, there is a random $\eta_1>0$ such that for every $\eta\in (0,\eta_1]$ and every $(a,b)\in [\eta,1/2]^2$,
$$\mathbb I(a,b)=\mathbb{I}_{\eta}(a,b).$$
Setting
$$\eta_*:=\min\{\eta_0/2,\eta_1\}\in(0,\tfrac18],$$
we therefore have for any $\eta \in (0, \eta_*]$,
$$
L_{\eta}=\sup_{(a,b)\in[2\eta,\frac12]^2}\mathbb I_\eta(a,b)
=\sup_{(a,b)\in[2\eta,\frac12]^2}\mathbb I(a,b)
\ \ge\ \sup_{(a,b)\in[\eta_0,\frac12]^2}\mathbb I(a,b)=L
$$
with probability 1. Conversely, the second supremum in this display is at most $L$, because it
is a supremum over a subset of the domain in \eqref{eq:Lc}. Hence,
$L_{\eta}=L$ for all $\eta\in(0,\eta_*]$.\\
\\
For the second statement, fix any deterministic $\eta>0$. By what we
have proved, $\PP(L_{\eta}\ne L)\le\PP(\eta_*<\eta)$. As $\eta\downarrow0$,
the events $\{\eta_*<\eta\}$ decrease to $\{\eta_*\le0\}$, which has
probability zero. Hence, $\lim_{\eta\downarrow0}\PP(L_{\eta}\ne L)=0$ by
continuity of probability.
\end{proof}

\begin{proof}[Proof of Proposition~\ref{prop:rao_in_our_case}-(2)]
   In the spirit of the proof of Proposition~\ref{prop:rao_in_our_case}-(1), for  $(a,b)\in[0,\frac12]^2$ let us define
$$
\mathbb I_n(a,b):=\min_{(u,v)\in D(a,b)}Z_n(a,b;u,v),
$$
and, if $a+b\ge\eta$, let
$\mathbb I_{n,\eta}(a,b):=\displaystyle\min_{(u,v)\in D_{\eta}(a,b)}Z_n(a,b;u,v)$, so that
$$L_n=\max_{(a,b)\in[0,\frac12]^2}\mathbb I_n(a,b),\quad
L_{n,\eta}=\max_{(a,b)\in[2\eta,\frac12]^2}\mathbb I_{n,\eta}(a,b).$$ For
$\theta\in(0,\frac12]$, define
\begin{equation}\label{eq:L_n_leqgeq_theta}
    L^{<\theta}_n:=\max_{\substack{(a,b)\in[0,\frac12]^2\\ \min(a,b)<\theta}}\mathbb I_n(a,b),
\qquad
L^{\ge\theta}_n:=\max_{(a,b)\in[\theta,\frac12]^2}\mathbb I_n(a,b),
\end{equation}
and for $\eta>0$,
\begin{equation}\label{eq:G_n_V_n}
    G_{n,\eta}:=\min_{\substack{(u,v)\in[0,\frac12]^2\\ 0\le u+v<\eta}}
\Big[H_n(u,v)+\frac{2c}{D_n(u,v)}\Big],
\qquad
V_n:=\max_{(a,b)\in [0,\frac12]^2}\, Z_n(a,b;a,b).
\end{equation}
We emphasize that the domain of $G_{n,\eta}$ does not depend on $(a,b)$.
 Now, we claim that for any $\eta\in(0,\frac18]$ and $n\ge2/\eta$, the following inclusion holds:
\begin{equation}\label{eq:claimstep1}
\big\{L^{<2\eta}_n<L^{\ge2\eta}_n\big\}\cap\big\{G_{n,\eta}>V_n\big\}
\subseteq\big\{L_{n,\eta}=L_n\big\}.
\end{equation}
Let us prove this claim. Assume that both events on the left occur. Since
$L_n=\max\{L^{<2\eta}_n,L^{\ge2\eta}_n\}$, the first event gives
$L_n=\max_{(a,b)\in[2\eta,\frac12]^2}\mathbb I_n(a,b)$. Fix
$(a,b)\in[2\eta,\frac12]^2$, and let $(u,v)\in[0,a]\times[0,b]$ with
$u+v<\eta$. Recall the definitions of $p_n(\cdot)$ and $q_n(\cdot)$ from \eqref{eq:pnqn}. We claim that $p_n(u)<p_n(a)$. Otherwise
Lemma~\ref{lem:param}-(i) and (iv) would give
$$
u\ \ge\ \frac{p_n(a)}{n}\ \ge\ a-\frac1n\ \ge\ 2\eta-\frac\eta2\ >\ \eta,
$$
which contradicts $u<\eta$. Similarly, $q_n(v)<q_n(b)$. Hence,
$C_n(a,b;u,v)=1$ for $u+v<\eta$ by \eqref{eq:Cn} (see Table~\ref{tab:penalty_coefficients} also). Moreover, since $u,v<\eta<a\wedge b$, the
set of these inner pairs is $\{(u,v)\in[0,\frac12]^2:u+v<\eta\}$, does not depend on $(a,b)$, if
$(a,b)\in[2\eta,\frac12]^2$. This is exactly where we use the distinct natures of the outer and inner localization and it should also be evident why the factor of $2$ is present in $2\eta$ for the outer localization.  Therefore,
$$
\mathbb I_n(a,b)=\min\big\{G_{n,\eta},\ \mathbb I_{n,\eta}(a,b)\big\}
\qquad\text{for all }(a,b)\in[2\eta,\tfrac12]^2 .
$$
Since $a+b\ge4\eta$, the pair $(a,b)$ itself lies in $D_{\eta}(a,b)$, so on the
second event
$$
\mathbb I_{n,\eta}(a,b)\le Z_n(a,b;a,b)\le V_n<G_{n,\eta},
$$
and therefore $\mathbb I_n(a,b)=\mathbb I_{n,\eta}(a,b)$.  Taking the maximum
over $(a,b)\in[2\eta,\frac12]^2$ gives $L_n=L_{n,\eta}$.\\
\\
Now, it follows from \eqref{eq:claimstep1} and union bound,
$$\lim_{\eta\downarrow 0}\limsup_{n\to\infty}\PP(L_{n,\eta}\neq L_n) \leq \lim_{\eta\downarrow 0}\limsup_{n\to\infty} \PP(L^{<2\eta}_n\geq L^{\geq 2\eta}_n)+ \lim_{\eta\downarrow 0}\limsup_{n\to\infty}\PP(G_{n,\eta}\leq V_n)=0$$
where the final equality follows from Lemma~\ref{lem:outer_n} and Lemma~\ref{lem:GV}. The proofs of these lemmas can be found in Appendix~\ref{app:step1}.
\end{proof}
\begin{remark}\label{rem:envelope_bound}
We would like to emphasize that while the decomposition in \eqref{eq:claimstep1} is similar to the approach we took in proving part (1) of the proposition, the key distinction is that localization in the limit is a pathwise
argument exploiting the continuity and the law of the iterated
logarithm of Brownian motion, whereas localization at finite $n$
requires us
to establish suitable probabilistic analogues of these properties
that hold uniformly in all sufficiently large $n$. Indeed, one of the key ingredients in the proof is the following result.

\begin{lemma}[Uniform envelope]\label{lem:env}
Assume \eqref{eq:errors} and let $\phi:(0,1]\to(0,\infty)$ be the function defined as
$$\phi(s) = \sigma\, \sqrt{\frac{\log(e/s)}{s}}.$$
For $\alpha > 0$, define the event
$$
\Omega^*_n(\alpha)=\Big\{|H_n(u,v)|\le \alpha\,\phi(u+v)\ \text{ for all }
(u,v)\in[0,\tfrac12]^2\text{ with }u+v\ge\tfrac1n\Big\}.
$$
Then there exists $C' \in (0, \infty)$ depending only on $\delta, \sigma$ and $\E(|\eps_1|^{2 + \delta})$ such that
$$
\sup_{n\ge1}\PP\big(\Omega^*_n(\alpha)^c\big)\le\frac{C'}{\alpha^{2 + \delta}}.
$$
\end{lemma}
The above uniform envelope may be viewed as a probabilistic analogue
of the upper bound afforded by the law of the iterated logarithm,
with a weaker logarithmic factor. But, the main feature of this result is that the logarithmic factor in $\phi$
involves the length of the interval \emph{relative to $n$}, and not $n$
itself. It is therefore of order one for intervals of length $O(n)$,
which is why no $\log n$ factor appears in Theorem~\ref{thm:main}, and for short intervals the envelope
$\phi(s)$ is still of smaller order than the penalty $c/s$. It should be noted that while such bound is fairly easy to obtain for sub-Gaussian errors via union bounds on dyadic partition, we establish this result only under finite $2+\delta$ moments, thereby incorporating heavy-tailed errors. Indeed, this is the only place in the proof where we need finite moments of order higher than $2$. The proof is carried out via a dyadic decomposition of the scales combined with Doob's and
Rosenthal's inequalities, see Appendix~\ref{app:step1}.
\end{remark}
\begin{proof}[Proof of Proposition~\ref{prop:rao_in_our_case}-(3)]
   Fix $\eta\in(0,\frac18]$, and let us define
\begin{equation}\label{eq:S_eta_T_eta}
S_\eta:=[2\eta,\tfrac12]^2,\qquad
T_\eta=\{(u,v)\in[0,\tfrac12]^2:u+v\ge\eta\},    
\end{equation}

so that, for $(a,b)\in S_\eta$,
$D_{\eta}(a,b)=\{(u,v)\in T_\eta:u\le a,\ v\le b\}$ is a nonempty compact set. For
a bounded function $h:T_\eta\to\R$ define
\begin{align*}
F_n(h)
 &:=\sup_{(a,b)\in S_\eta}\ \inf_{(u,v)\in D_{\eta}(a,b)}
   \Big\{h(u,v) + 2c\,\frac{C_n(a,b;u,v)}{D_n(u,v)}\Big\},\\
F(h)
 &:=\sup_{(a,b)\in S_\eta}\ \inf_{(u,v)\in D_{\eta}(a,b)}
   \Big\{h(u,v) + 2c\,\frac{C(a,b;u,v)}{u+v}\Big\},
\end{align*}
so that $L_{n,\eta}=F_n(H_n)$ and $L_{\eta}=F(H)$, where
$H(u,v)=\sigma \, \tfrac{B(v)-B(-u)}{u+v}$ and the functions are restricted to
$T_\eta$. Now, the following lemma shows that if a sequence of bounded maps $h_n$ on $T_\eta$ converges uniformly to a map $h$, continuous on $T_{\eta}$, then the sequence $F_n(h_n)$ converges to $F(h)$.

\begin{lemma}\label{lem:main_lemma_weak_convergence}
Let $h_n$ be a sequence of deterministic, bounded real-valued functions on $T_\eta$, and
let $h$ be a continuous real-valued function on $T_\eta$ such that
$$
\|h_n-h\|_{T_\eta}:=\sup_{(u,v)\in T_\eta}|h_n(u,v)-h(u,v)|\longrightarrow0.
$$
Then, $F_n(h_n)\to F(h)$ as $n\to\infty$.
\end{lemma}
The proof of this lemma can be found in Appendix~\ref{app:step2}. The key idea in the proof is to exploit the
direction of the discontinuities of the penalty coefficients,
which allows us to establish matching lower and upper bounds
for the sequence $F_n(h_n)$ in a limiting sense, despite the lack of uniform convergence of $C_n$ to $C$.
Now, coming back to the original proof, by Lemma~\ref{lem:coupling},
one can construct random functions $\widetilde H_n$
on $[0,\frac12]^2$, $n\ge1$, and a standard two-sided Brownian motion $B$ on
$[-\tfrac12,\tfrac12]$, both on a common probability space, such that for every $n$, the process $\{\widetilde H_n(u,v)\}$ has the same
distribution as $\{H_n(u,v)\}$. Moreover, with $H(u,v):=\sigma\big(B(v)-B(-u)\big)/(u+v)$, almost surely
$$
\sup_{(u,v)\in T_\eta}\big|\widetilde H_n(u,v)-H(u,v)\big|\longrightarrow0
\qquad\text{for every }\eta\in(0,1).$$
Since the
restriction of $H$ to $T_\eta$ is continuous, the functions $\widetilde H_n$
are bounded, and $\|\widetilde H_n-H\|_{T_\eta}\to0$ almost surely, it thus follows from
Lemma~\ref{lem:main_lemma_weak_convergence} that
$F_n(\widetilde H_n)\to F(H)$ almost surely, and hence in distribution. Since
$F_n(\widetilde H_n)$ has the same distribution as $F_n(H_n)=L_{n,\eta}$, and
$F(H)$ has the same distribution as $L_{\eta}$, the proof is thus complete.
\end{proof}
This concludes the proof of Theorem~\ref{thm:main} for the case of constant signal. \\
\\
We now consider a piecewise constant signal $f_0$ and a point $x_0$ in the
interior of an interval of constancy $[\tau_{\ell},\tau_r)$, in the notation of
Section~\ref{subsec:main}.  As before, we may assume $f_0(x_0)=0$. Recall that
$l_n=\lceil n\tau_{\ell}\rceil$ and $r_n=\lceil n\tau_r\rceil-1$, with $l_n=1$ if
$\tau_{\ell}=0$ and $r_n=n$ if $\tau_r=1$, so that
$$
i_0\in[l_n:r_n]\qquad\text{and}\qquad
Y_i=\eps_i\quad\text{for }i\in[l_n:r_n].
$$
 The proof of Theorem~\ref{thm:main} for such signal has essentially two parts. In the first part, we prove Proposition~\ref{prop:oracle_est_asymp_equiv}, that reduces the original problem into deriving the limit of an oracle TVD estimator with same tuning parameter fitted to endpoint-corrected observations in the interval $[l_n:r_n]$. The second part of the proof involves transferring the proof ideas of Section~\ref{sec:proof} to this restricted problem and derive the pointwise limit of this oracle estimator.
So, let us begin by identifying the precise oracle estimator we talked about in Section~\ref{subsec:main_imp_aspects}.
\begin{proposition}[Oracle estimator]\label{prop:oracle_est_asymp_equiv}
Assume the setting of Theorem~\ref{thm:main}. Let
$\widetilde\theta^{\,Oracle}\in\R^{r_n-l_n+1}$ be the unique minimizer of
\begin{equation}\label{eq:oracle_obj}
\widetilde Q_n(v):=\frac12\sum_{i=l_n}^{r_n}(Y_i-v_i)^2
+\lambda_n\sum_{i=l_n}^{r_n-1}|v_{i+1}-v_i|
+\lambda_n\varsigma_{\ell}v_{l_n}-\lambda_n\varsigma_{r}v_{r_n}
\end{equation}
over $v=(v_{l_n},\dots,v_{r_n})\in\R^{r_n-l_n+1}$. In other words, $\widetilde\theta^{\,Oracle}\in\R^{r_n-l_n+1}$ is the ordinary TVD estimator with tuning parameter $\lambda_n$, fitted to the following endpoint-corrected observations in $[l_n:r_n]$:
$$\widetilde Y_i:=Y_i-\lambda_n\varsigma_{\ell}\1\{i=l_n\}+\lambda_n\varsigma_{r}\1\{i=r_n\},
\qquad l_n\le i\le r_n.$$
Then,
$$
\Big|\hat\theta^{(\lambda_n)}_{i_0}-\widetilde\theta^{\,Oracle}_{i_0-l_n+1}\Big|
=o_{\PP}\Big(\frac1{\sqrt n}\Big).
$$
\end{proposition}
Towards the proof of the above proposition, let us start with the optimality conditions associated with the convex optimization problem in \eqref{eqn:tvd_defn}. First, note that the objective in \eqref{eqn:tvd_defn} is coercive, i.e., the value of the objective function at $\theta$ goes to $\infty$ as $\left\|\theta\right\|\to \infty$. Moreover, the objective is strictly convex. Therefore, its
minimizer exists and is unique. The optimality conditions state that $\hat\theta$ is
the minimizer if and only if there exist $z_1,\dots,z_{n-1}$, with
$z_0=z_n=0$, satisfying
\begin{equation}\label{eq:tvd-kkt}
0=\hat\theta_i-Y_i+\lambda_n\,(z_{i-1}-z_i),\qquad 1\le i\le n,
\end{equation}
and
\begin{equation}\label{eqn:tvd-subgradients}
z_i\in
\begin{cases}
\{1\},&\hat\theta_{i+1}>\hat\theta_i,\\
[-1,1],&\hat\theta_{i+1}=\hat\theta_i,\\
\{-1\},&\hat\theta_{i+1}<\hat\theta_i,
\end{cases}
\qquad 1\le i<n.
\end{equation}
By \eqref{eq:tvd-kkt} the dual variables are determined by $\hat\theta$, namely
$\lambda_n z_k=\sum_{i\le k}(\hat\theta_i-Y_i)$. They record the direction of the
jumps of the fit: $z_i=1$ at an upward jump and $z_i=-1$ at a downward jump.\\
\\
The first observation is that the equations \eqref{eq:tvd-kkt} with
$l_n\le i\le r_n$ involve the observations outside the piece only through the
two numbers $z_{l_n-1}$ and $z_{r_n}$.

\begin{lemma}[Restriction to a constant piece]\label{lem:restrict}
The vector $(\hat\theta_i)_{l_n\le i\le r_n}$ is the unique minimizer over
$v=(v_{l_n},\ldots,v_{r_n})\in\R^{r_n-l_n+1}$ of
$$
Q_n(v):=\frac12\sum_{i=l_n}^{r_n}(\eps_i-v_i)^2
+\lambda_n\sum_{i=l_n}^{r_n-1}|v_{i+1}-v_i|
+\lambda_n z_{l_n-1}v_{l_n}
-\lambda_n z_{r_n}v_{r_n},
$$
where $z_{l_n-1}$ and $z_{r_n}$ are the dual variables of the TVD problem for
the whole sample, defined in \eqref{eq:tvd-kkt}--\eqref{eqn:tvd-subgradients}.
\end{lemma}

By completing the square, it is not hard to see that minimizing the objective function $Q_n$ is equivalent to fitting a TVD with the same tuning parameter on the sample \(\{Y_{l_n},\cdots,Y_{r_n}\}\), with the endpoints being possibly modified according to values of the dual variables. This provides us with the following interpretation. Suppose there are two statisticians, A and B. A observes the entire sample and fits TVD on that sample. Whereas B only observes the sample \(\{Y_{l_n},\cdots,Y_{r_n}\}\) corresponding to the constant piece, but gets to know the values of the dual variables $z_{l_n-1}$ and $z_{r_n}$ (corresponding to the original TVD fit) from A. Then, Lemma~\ref{lem:restrict} states that B can exactly compute the value of the TVD estimator at $x_0$. The proof of this lemma can be found in Appendix~\ref{app:oracle_exact}. However, note that these two random dual variables are themselves functions of $\hat{\theta}$ and therefore, Lemma~\ref{lem:restrict} is not much useful on its own. However, we show that these dual variables are indeed consistent estimators of the true jump signs.

\begin{lemma}[Dual variables at the change points]\label{lem:conv_sign_variables}
In the setting of Theorem~\ref{thm:main},
$$
z_{l_n-1}\overset{\PP}{\longrightarrow}\varsigma_{\ell},\qquad
z_{r_n}\overset{\PP}{\longrightarrow}\varsigma_{r} .
$$
\end{lemma}

Let us briefly compare Lemma~\ref{lem:conv_sign_variables} with related results. At a change
point of the fit, the dual variable is equal to the sign of the fitted
jump, for every $\lambda_n$; the lemma concerns the change points of the
signal. The existing results on these are stated in terms of the
recovery of the change points. For Gaussian or sub-exponential errors and
$\lambda_n$ of larger order than $\sqrt n$, the change points and their signs
are recovered, exactly or approximately, provided no two consecutive jumps
have the same direction, and recovery fails otherwise, see
\cite{Rinaldo,QianJia,RojasWahlberg,RinaldoCorr}. At the scale
$\lambda_n\asymp\sqrt n$ and for sub-Gaussian errors, every change point of the
signal has a change point of the fit nearby ( see \cite{HLL,LSRT}), but exact
recovery is not to be expected. Lemma~\ref{lem:conv_sign_variables} shows that the dual
variables at the change points of the signal nevertheless converge in
probability to the jump signs. This is a weaker conclusion than recovery of
the change points, but it holds at the scale $\lambda_n=c\sqrt n$, for every
configuration of jump signs, and under the moment condition
\eqref{eq:errors}. We refer the reader to Appendix~\ref{app:oracle_reduction} for the proof of Lemma~\ref{lem:conv_sign_variables}.
\\
Lemmas~\ref{lem:restrict} and~\ref{lem:conv_sign_variables} suggest replacing
the two dual variables in $Q_n$ by their limits. This leads to the objective
$\widetilde Q_n$ of \eqref{eq:oracle_obj} and to the oracle estimator
$\widetilde\theta^{\,Oracle}$ of Proposition~\ref{prop:oracle_est_asymp_equiv}. The
following result is the precise form of that lemma.
\begin{lemma}[Oracle estimator: deterministic bound]\label{lem:oracle_bound}
For every $n$ such that $l_n\le i_0\le r_n$ and every realization of the data,
\begin{equation}\label{eqn:oracle_upper_bound}
\Big|\hat{\theta}_{i_0}-\widetilde \theta^{\,Oracle}_{i_0-l_n+1}\Big|
\ \le\ \lambda_n\,\frac{|z_{l_n-1}-\varsigma_{\ell}|}{i_0-l_n+1}
+\lambda_n\,\frac{|z_{r_n}-\varsigma_{r}|}{r_n-i_0+1}.
\end{equation}
\end{lemma}
\begin{proof}[Proof of Lemma~\ref{lem:oracle_bound}]
For real numbers $x,v,t$ we have
$\frac12(x-v)^2+tv=\frac12(x-t-v)^2+tx-\frac12t^2$. Applying this identity to
the coordinate $v_{l_n}$ with $t=\lambda_n z_{l_n-1}$ and to the coordinate
$v_{r_n}$ with $t=-\lambda_n z_{r_n}$, we get
$$
Q_n(v)=\frac12\sum_{i=l_n}^{r_n}\big(Y^{z}_i-v_i\big)^2
+\lambda_n\sum_{i=l_n}^{r_n-1}|v_{i+1}-v_i|+\kappa_n,
$$
where $\kappa_n$ does not depend on $v$ and
$$
Y^{z}_i:=\eps_i-\lambda_n z_{l_n-1}\1\{i=l_n\}+\lambda_n z_{r_n}\1\{i=r_n\},
\qquad l_n\le i\le r_n .
$$
In the same way, with
$Y^{\varsigma}_i:=\eps_i-\lambda_n\varsigma_{\ell}\1\{i=l_n\}+\lambda_n\varsigma_{r}\1\{i=r_n\}$,
$$
\widetilde Q_n(v)=\frac12\sum_{i=l_n}^{r_n}\big(Y^{\varsigma}_i-v_i\big)^2
+\lambda_n\sum_{i=l_n}^{r_n-1}|v_{i+1}-v_i|+\widetilde\kappa_n .
$$
Hence, by Lemma~\ref{lem:restrict}, $(\hat\theta_i)_{l_n\le i\le r_n}$ is the
TVD estimator with tuning parameter $\lambda_n$ computed from the data vector
$Y^z$, and $\widetilde\theta^{\,Oracle}$ is the TVD estimator with tuning
parameter $\lambda$ computed from $y^\varsigma$. The formula \eqref{eq:chat}
holds for every data vector. We apply it to the two data vectors, with the
index set $[l_n:r_n]$ in the role of $[n]$. For an interval
$I\subseteq[l_n:r_n]$ we have
$\bar Y^{z}_I=\bar\eps_I+\{-\lambda_n z_{l_n-1}\1\{l_n\in I\}+\lambda_n z_{r_n}\1\{r_n\in I\}\}/|I|$,
and similarly for $Y^\varsigma$. Therefore,
$$
\hat\theta_{i_0}=\max_{J}\min_{I}F(I,J),\qquad
\widetilde\theta^{\,Oracle}_{i_0-l_n+1}=\max_{J}\min_{I}G(I,J),
$$
where the maxima are over the intervals $J\subseteq[l_n:r_n]$ containing
$i_0$, the minima are over the intervals $I\subseteq J$ containing $i_0$, and
\begin{align}\label{eq:oracle_maxmin_discrete}
F(I,J)&:=\bar\eps_I+\frac{2\lambda_n C_{I,J}-\lambda_n z_{l_n-1}\1\{l_n\in I\}
+\lambda_n z_{r_n}\1\{r_n\in I\}}{|I|},\nonumber\\
G(I,J)&:=\bar\eps_I+\frac{2\lambda_n C_{I,J}-\lambda_n\varsigma_{\ell}\1\{l_n\in I\}
+\lambda_n\varsigma_{r}\1\{r_n\in I\}}{|I|}.
\end{align}
Here $C_{I,J}$ is given by \eqref{eq:Cunified} with $l_n$ and $r_n$ in place of
$1$ and $n$; it is the same for the two data vectors. Since $i_0\in I$, the condition $l_n\in I$
implies $|I|\ge i_0-l_n+1$, and $r_n\in I$ implies $|I|\ge r_n-i_0+1$. Hence,
for all pairs $(I,J)$ as above,
$$
|F(I,J)-G(I,J)|\le
\lambda_n\,\frac{|z_{l_n-1}-\varsigma_{\ell}|}{i_0-l_n+1}
+\lambda_n\,\frac{|z_{r_n}-\varsigma_{r}|}{r_n-i_0+1}=:d_n .
$$
For each $J$, taking the minimum over $I$ in the inequalities
$G(I,J)-d_n\le F(I,J)\le G(I,J)+d_n$ gives
$\min_IG(I,J)-d_n\le\min_IF(I,J)\le\min_IG(I,J)+d_n$, and taking the maximum
over $J$ gives \eqref{eqn:oracle_upper_bound}.
\end{proof}
We are now ready to prove Proposition~\ref{prop:oracle_est_asymp_equiv}.
\begin{proof}[Proof of Proposition~\ref{prop:oracle_est_asymp_equiv}]
The objective \eqref{eq:oracle_obj} is strictly convex and coercive, so
$\widetilde\theta^{\,Oracle}$ is well defined. Both $\hat\theta$ and
$\widetilde\theta^{\,Oracle}$ are shifted by a constant when the same constant
is added to all the observations, so we may assume $f_0(x_0)=0$. Since
$(i_0-l_n+1)/n\to a'>0$ and $(r_n-i_0+1)/n\to b'>0$, the bound
\eqref{eqn:oracle_upper_bound} with $\lambda_n=cn^{1/2}$ gives
$$
n^{1/2}\,\Big|\hat\theta_{i_0}-\widetilde\theta^{\,Oracle}_{i_0-l_n+1}\Big|
\le c\,\frac{|z_{l_n-1}-\varsigma_{\ell}|}{(i_0-l_n+1)/n}
+c\,\frac{|z_{r_n}-\varsigma_{r}|}{(r_n-i_0+1)/n},
$$
and the right side tends to zero in probability by
Lemma~\ref{lem:conv_sign_variables}.
\end{proof}

Coming back to the proof of Theorem~\ref{thm:main} for piecewise constant signal, 
by Proposition~\ref{prop:oracle_est_asymp_equiv} and Slutsky's theorem, it
remains to show that $\sqrt n\,\widetilde\theta^{\,Oracle}_{i_0-l_n+1}$
converges in distribution to $L$. The formula
$\widetilde\theta^{\,Oracle}_{i_0-l_n+1}=\max_{J}\min_{I}G(I,J)$, where
$G(I,J)$ is defined in \eqref{eq:oracle_maxmin_discrete}, has exactly the
structure of the formula treated in Section~\ref{sec:proof}: it is a max-min
over pairs of nested intervals containing $i_0$, of local averages of the
same errors plus a penalty of the same form. In particular, let us now redefine $P_{\max}:=i_0-l_n$ and $Q_{\max}:=r_n-i_0$, and
for $0\le a\le x_0-\tau_{\ell}$, $0\le b\le \tau_r-x_0$, let
$$
p_n(a):=\Big\lfloor\frac{a}{x_0-\tau_{\ell}}P_{\max}\Big\rfloor,\qquad
q_n(b):=\Big\lfloor\frac{b}{\tau_r-x_0}Q_{\max}\Big\rfloor,
$$
with $J_n(a,b)$, $I_n(u,v)$, $D_n(u,v)$ and $H_n(u,v)$ defined from $p_n$ and
$q_n$ as in \eqref{eq:pnqn}-\eqref{eq:D_n}. Put
$m_0:=\min\{x_0-\tau_{\ell},\,\tau_r-x_0\}$. From the definitions of $i_0$, $l_n$ and $r_n$,
\begin{equation}\label{eq:PQ_bounds}
-1\le P_{\max}-n(x_0-\tau_r)\le1,\qquad-2\le Q_{\max}-n(\tau_{r}-x_0)\le0 .
\end{equation}
Let us now redefine the weights in \eqref{eq:wn} as 
\begin{align}\label{eq:wn_general}
w^{\varsigma}_{\ell,n}(a)&:=1-\frac{1-\varsigma_{\ell}}{2}\1\{p_n(a)=P_{\max}\},\nonumber\\
w^{\varsigma}_{r,n}(b)&:=1-\frac{1+\varsigma_{r}}{2}\1\{q_n(b)=Q_{\max}\},
\end{align}
and the constant in \eqref{eq:Cn} as
\begin{equation}\label{eq:oracle_Cn_weights}
C_n^\varsigma(a,b;u,v):=1-w^{\varsigma}_{\ell,n}(a)\1\{p_n(u)=p_n(a)\}
-w^{\varsigma}_{r,n}(b)\1\{q_n(v)=q_n(b)\}.
\end{equation}
Note that the weights and constants in \eqref{eq:wn} and \eqref{eq:Cn} are recovered exactly from the above definitions when $\varsigma=(0,0)$. Now, the formula \eqref{eq:oracle_maxmin_discrete} implies
\begin{equation}\label{eq:oracle_sup_inf}
\sqrt n\,\widetilde\theta^{\,Oracle}_{i_0-l_n+1}
=\sup_{\substack{0\le a\le a'\\0\le b\le b'}}\
\inf_{\substack{0\le u\le a\\0\le v\le b}}
\Big\{H_n(u,v)+\frac{2c}{D_n(u,v)}\,C_n^\varsigma(a,b;u,v)\Big\}
\end{equation}
(see Lemma~\ref{lem:oracle_exact} for a rigorous proof). This is the analogue of
\eqref{prop:exact}. The coefficient $C_n^\varsigma$ has the same form
as $C_n$ in \eqref{eq:Cn}; only the two end point weights are different, and
its pointwise limit is the coefficient $C^\varsigma$ of
\eqref{eq:oracle_C_limit}. The proof of Theorem~\ref{thm:main} for constant signals uses the errors only through the local averages over
intervals around $i_0$, and the penalty only through a few properties of its
coefficients. We therefore do not repeat that proof here. There are only three
differences: the intervals now range over the interval of constancy $[l_n:r_n]$
instead of $[1:n]$, the point $i_0$ need not be at the center of the piece,
and the weights attached to the two ends of the piece are
$(1+\varsigma_{\ell})/2$ and $(1-\varsigma_{r})/2$ instead of $\tfrac12$. We refer the reader to
Appendix~\ref{app:transfer}, where we go through the steps of
Section~\ref{sec:proof} and verify in details that each of them remains valid under
these changes. This concludes the proof of weak convergence of $L_n$ to $L$ for piecewise constant signals. Now, using a general form of \eqref{eq:LnUn} (see the statement and proof of Lemma~\ref{lem:symmetry}) for piecewise constant signals, one can argue easily that the $\inf$--$\sup$ form of the oracle estimator converges in law to $U$. This would imply $U_n\overset{d}{\to} U$. We defer the proof of the almost sure equality between $L$ and $U$ to Appendix~\ref{app:L_equals_U}. 
\hfill$\square$

\section{Proof of Theorem~\ref{thm:large_c}}\label{sec:proof_isotonic}
For the max-min functional of a deterministic, continuous function
$w:[\tau_{\ell},\tau_r]\to\R$, we first describe in Lemma~\ref{lem:large_c_det} which outer and inner intervals stay active for different sign combinations $\varsigma$ when $c$ is large. Continuity and a mild assumption on the local oscillations of the function $w$ is made in this result. We then replace $w$ by $\sigma W$ and use continuity of Brownian path and law of iterated logarithm to derive Theorem~\ref{thm:large_c}.

\smallskip

To this end, we set up a few notations that will be helpful in order to state Lemma~\ref{lem:large_c_det}. For $0\le a\le x_0 - \tau_{\ell}$, $0\le b\le \tau_r-x_0$ with $a+b>0$ and
$0\le u\le a$, $0\le v\le b$ with $u+v>0$, let
\begin{align*}
H_w(u,v)&:=\frac{w(x_0+v)-w(x_0-u)}{u+v} \mbox{ and}\\
Z_w(a,b;u,v)&:=H_w(u,v)+\frac{2c\,C^\varsigma(a,b;u,v)}{u+v},
\end{align*}
where $C^\varsigma$ is as defined in \eqref{eq:oracle_C_limit}. Further, let
$$
L(w):=\sup_{\substack{0\le a\le x_0-\tau_{\ell},\,0\le b\le \tau_r- x_0\\a+b>0}}\
\inf_{\substack{0\le u\le a,\,0\le v\le b\\u+v>0}} Z_w(a,b;u,v).
$$
Let $\Omega:=\max w-\min w$ be the oscillation of $w$ over $[\tau_{\ell},\tau_r]$,
let $\Delta:=w(\tau_r)-w(\tau_{\ell})$, and let $m_0:=\min\{x_0-\tau_{\ell},\,\tau_r-x_0\}$. Then,
$|\Delta|\le\Omega$ and
\begin{equation}\label{eq:Hw_bound}
|H_w(u,v)|\le\frac{\Omega}{u+v}\qquad\text{for all }(u,v).
\end{equation}
For an outer pair $(a,b)$ we write
$$
\mathbb I_w(a,b):=\inf_{\substack{0\le u\le a,\,0\le v\le b\\u+v>0}}
Z_w(a,b;u,v)
$$
for the inner infimum in $L^\varsigma_c(w)$, so that
$L(w)=\sup_{(a,b)}\mathbb I_w(a,b)$. We are now ready to state Lemma~\ref{lem:large_c_det}.

\begin{lemma}\label{lem:large_c_det}
Let $w:[\tau_{\ell},\tau_r]\to\R$ be continuous and $c>0$.
\begin{enumerate}
\item[(a)] Let $\varsigma=(0,0)$, and let
$\ell_w(t):=w(\tau_{\ell})+\Delta\,\frac{t-\tau_{\ell}}{\tau_r-\tau_{\ell}}$ be the chord of $w$. If
$$c\ge\displaystyle\sup_{\tau_{\ell}\le t\le\tau_r}|w(t)-\ell_w(t)|,$$
then
$$L(w)=\frac{\Delta}{\tau_r-\tau_{\ell}}.$$
\item[(b)] Let $\varsigma=(1,1)$, and suppose that
$\liminf_{h\downarrow0}h^{-1}[w(x_0+h)-w(x_0)]=-\infty$. If
$$c\ge\frac12\Omega\,[1+(\tau_r-\tau_{\ell})/m_0],$$ then
$$
L(w)=\sup_{0<a\le x_0-\tau_{\ell}}\ \inf_{0\le v\le \tau_r-x_0}H_w(a,v).
$$
\item[(c)] Let $\varsigma=(-1,-1)$, and suppose that
$\limsup_{h\downarrow0}h^{-1}[w(x_0-h)-w(x_0)]=+\infty$. If
$$c\ge\frac12\Omega\,[1+(\tau_r-\tau_{\ell})/m_0],$$ then
$$
L(w)=\sup_{0<b\le \tau_r}\ \inf_{0\le u\le x_0-\tau_{\ell}}H_w(u,b).
$$
\item[(d)] Suppose $\varsigma_{\ell}\ne\varsigma_{r}$. Then
$$
\lim_{c\to\infty}\left[L(w)-\frac{c\,(\varsigma_{r}-\varsigma_{\ell})}{\tau_r-\tau_{\ell}}\right]
=\frac{\Delta}{\tau_r-\tau_{\ell}} .
$$
\end{enumerate}
\end{lemma}
We refer the reader to Appendix~\ref{app:isotonic} for the proof of this result. Let us now prove Theorem~\ref{thm:large_c}. 
\begin{proof}[Proof of Theorem~\ref{thm:large_c}]
We apply Lemma~\ref{lem:large_c_det} to the restriction of $w:=\sigma W$ to
$[\tau_{\ell},\tau_r]$, for which $H_w=H$, $\Omega=\sigma\,\mathrm{osc}(W)$,
$L(w)=L^{\varsigma}_c$, and the right sides in parts (b) and (c) of
the lemma are $\mathbb D^{\uparrow}$ and $\mathbb D^{\downarrow}$. Moreover, we work on the set of probability $1$ where the Brownian path is continuous.\\
\\
(i) If $f_0$ is constant, then $\tau_{\ell}=0$, $\tau_r=1$, $\varsigma=(0,0)$,
$\tau_r-\tau_{\ell}=1$ and $\ell_w(t)=\sigma tW(1)$, and the desired statement follows from path continuity of Brownian motion and
Lemma~\ref{lem:large_c_det}(a).\\
\\
(ii) The process $h\mapsto W(x_0+h)-W(x_0)$, $0\le h\le 1-x_0$,
is a standard Brownian motion. By the law of the iterated logarithm
at zero \cite[Theorem~2.9.23]{KS},
$\liminf_{h\downarrow0}h^{-1}\{W(x_0+h)-W(x_0)\}=-\infty$ on a set of probability one. The
process $h\mapsto W(x_0-h)-W(x_0)$, $0\le h\le x_0$, is also a standard
Brownian motion, so that
$\limsup_{h\downarrow0}h^{-1}\{W(x_0-h)-W(x_0)\}=+\infty$ almost surely, by
the same argument. On the intersection of these two events the claims follow
from Lemma~\ref{lem:large_c_det}(b) and (c).\\
\\
(iii) This follows from path continuity and Lemma~\ref{lem:large_c_det}(d).\\
\\
For the last statement of the theorem, note that in case (i),
$$\PP(L=\sigma W(1))\ge\PP\big(\sigma\sup_{0\le t\le1}|W(t)-tW(1)|\le c\big),$$
and in case (ii),
$$\PP(L=\mathbb D^{\uparrow})\ge\PP(c_0\le c).$$
Both lower
bounds tend to one as $c\to\infty$, because the random variables
$\sup_{0\le t\le1}|W(t)-tW(1)|$ and $c_0$ are almost surely finite. In case
(iii), almost sure convergence implies convergence in distribution, and
$\sigma\{W(\tau_r)-W(\tau_{\ell})\}/(\tau_r-\tau_{\ell})$ has the
$N\big(0,\sigma^2/(\tau_r-\tau_{\ell})\big)$ distribution. The proof is thus complete.
\end{proof}

\section{Summary of contributions}\label{sec:summary}

Let us now summarize the main contributions of this paper.
\begin{itemize}
\item \emph{A pointwise limit theorem for TVD.} For a piecewise constant
signal, a point $x_0$ in the interior of an interval of constancy and the tuning parameter
$\lambda_n=c\sqrt n$ ($c>0$ is fixed), we show that the pointwise estimation error of TVD 
converges in distribution
to an explicit max-min functional of Brownian motion
(Theorem~\ref{thm:main}). The rate of convergence is exactly $n^{-1/2}$, without logarithmic
factors, and the errors are only assumed to have a finite moment of order
$2+\delta$. To the best of our knowledge this is the first limiting distribution
result for TVD at a point where the signal is flat and also the first theoretical work on TVD under such a relaxed moment assumption .

\smallskip

\item \emph{Only the signs of the jumps matter.} The limit depends on the
signal through the position of $x_0$ within its interval of constancy and the
directions of the two jumps at the ends of the piece, and on nothing else. The
mechanism is described by the oracle estimator of
Proposition~\ref{prop:oracle_est_asymp_equiv}: up to an error of order
$o_\PP(n^{-1/2})$, the estimate at $x_0$ is a TVD estimate computed from the
observations in the piece alone, in which the rest of the sample is replaced
by a shift of the first and the last observation by $\lambda_n$. To the best of our knowledge, this is the first result of its kind explaining the local adaptivity mechanism of TVD in such an explicit manner.

\smallskip

\item \emph{Techniques.} The proof of Theorem~\ref{thm:main} does not go
through weak convergence of the process inside the max-min, which is
unbounded and has a discontinuous deterministic part. Rather, it combines a sophisticated
localization argument which requires no rates, a new maximal inequality for local
averages over all intervals and all scales without any logarithmic factor and a
one-sided treatment of the discontinuous penalty coefficient. We expect these
ingredients to be useful for other estimators which admit similar pointwise representations.

\smallskip

\item \emph{Relation with isotonic regression.} We show that the limit of TVD is different from the limit of isotonic regression
for every $c$ and we determine the behavior of the limits as $c\to\infty$:
the isotonic limit is recovered when the interval of constancy forms a monotone stretch in the signal, the limit of the sample mean is recovered under a
constant signal, and in the remaining cases the limit is a Gaussian variable
shifted by the shrinkage bias.
\end{itemize}

\appendix
\section{Proofs of the results used in Section~\ref{sec:proof}}\label{app:null}
This appendix section is devoted to proving the results 
invoked in Section~\ref{sec:proof}. Throughout, we abbreviate 
$a'=x_0-\tau_{\ell}$ and $b'=\tau_r-x_0$.

\subsection{Chatterjee's constants and the parametrization}\label{app:param}

We first record the constants in \cite{Chat} in their original form and check
that \eqref{eq:Cunified} is an equivalent way of writing them.

\begin{definition}[\cite{Chat}, Definition~1.2]\label{def:C}
Fix an interval $J=[j_1:j_2]\subseteq[n]$ and a subinterval $I=[s:t]\subseteq J$.
Throughout, $I\subset J$ denotes that $I$ lies strictly in the interior of $J$,
i.e.\ $I$ contains neither end point of $J$.
\begin{itemize}
\item If $1<j_1\le j_2<n$, then
$C_{I,J}=1$ if $I\subset J$; $\;-1$ if $I=J$; $\;0$ otherwise.
\item If $1=j_1\le j_2<n$, then
$C_{I,J}=1$ if $I\subset J$; $\;-\tfrac12$ if $I=J$; $\;\tfrac12$ if $1=s\le t<j_2$;
$\;0$ if $1<s\le t=j_2$.
\item If $1<j_1\le j_2=n$, then
$C_{I,J}=1$ if $I\subset J$; $\;-\tfrac12$ if $I=J$; $\;\tfrac12$ if $j_1<s\le t=n$;
$\;0$ if $j_1=s\le t<n$.
\item If $J=[1:n]$, then
$C_{I,J}=1$ if $I\subset J$; $\;0$ if $I=J$; $\;\tfrac12$ otherwise.
\end{itemize}
\end{definition}
 To summarize, values of $C(a,b;u,v)$ can be tabulated as follows.
\begin{table}[H]
\centering
\renewcommand{\arraystretch}{1.4}
\begin{tabular}{|c|cccc|}
\hline
 & $u<a,\;\; v<b$ & $u=a,\;\; v<b$ & $u<a,\;\; v=b$ & $u=a,\;\; v=b$\\
\hline
$a<\frac12,\;\; b<\frac12$ & $1$ & $0$ & $0$ & $-1$\\
$a=\frac12,\;\; b<\frac12$ & $1$ & $\frac12$ & $0$ & $-\frac12$\\
$a<\frac12,\;\; b=\frac12$ & $1$ & $0$ & $\frac12$ & $-\frac12$\\
$a=\frac12,\;\; b=\frac12$ & $1$ & $\frac12$ & $\frac12$ & $0$\\
\hline
\end{tabular}
\caption{Values of the limiting penalty coefficient
$C(a,b;u,v)$ for a constant signal at $x_0=\frac12$ according to the boundary configurations of the inner
and outer intervals.}
\label{tab:penalty_coefficients}
\end{table}
\begin{lemma}[Unified form of the constants]\label{lem:unified}
For every $J=[j_1:j_2]\subseteq[n]$ and every $I=[s:t]\subseteq J$, the
constant $C_{I,J}$ of Definition~\ref{def:C} is given by \eqref{eq:Cunified}.
\end{lemma}

\begin{proof}
All four cases of Definition~\ref{def:C} are checked directly, using that
$I\subset J$ is equivalent to $\{s>j_1\}\cap\{t<j_2\}$ and $I=J$ to
$\{s=j_1\}\cap\{t=j_2\}$.\\
\\
\emph{Case $1<j_1\le j_2<n$.}  Here $\wL=\wR=1$ and the right side of
\eqref{eq:Cunified} is $1-\1\{s=j_1\}-\1\{t=j_2\}$, which equals $1$ if
$I\subset J$, $-1$ if $I=J$, and $0$ if exactly one end point is shared.\\
\\
\emph{Case $1=j_1\le j_2<n$.}  Here $\wL=\tfrac12$, $\wR=1$, and the right side
is $1-\tfrac12\1\{s=1\}-\1\{t=j_2\}$.  This equals $1$ when $s>1,t<j_2$
(i.e.\ $I\subset J$); $\;1-\tfrac12-1=-\tfrac12$ when $I=J$; $\;\tfrac12$ when
$s=1$, $t<j_2$; and $0$ when $s>1$, $t=j_2$.  This is Definition~\ref{def:C}.\\
\\
\emph{Case $1<j_1\le j_2=n$.}  Symmetric to the previous case, with
$\wL=1$, $\wR=\tfrac12$.\\
\\
\emph{Case $J=[1:n]$.}  Here $\wL=\wR=\tfrac12$ and the right side is
$1-\tfrac12\1\{s=1\}-\tfrac12\1\{t=n\}$, equal to $1$ if $I\subset J$, to $0$
if $I=J$, and to $\tfrac12$ if $I$ contains exactly one of $1,n$.
\end{proof}
We now start with some elementary properties of the continuum parametrization that we use heavily in our analysis. Recall the quantities defined in \eqref{eq:pnqn}, \eqref{eq:JnIn} and \eqref{eq:D_n}.
\begin{lemma}[Elementary properties of the parametrization]\label{lem:param}
For all $n\ge 1$ and all $a,b,u,v\in[0,\tfrac12]$:
\begin{enumerate}
\item[(i)] $0\le a-\frac{p_n(a)}{n}\le\frac1n$ and
$0\le b-\frac{q_n(b)}{n}\le\frac1n$;
\item[(ii)] $|D_n(u,v)-(u+v)|\le\frac1n$;
\item[(iii)] if $u+v\ge\frac1n$ then $\tfrac12(u+v)\le D_n(u,v)\le 2(u+v)$;
\item[(iv)] $\{u\in[0,a]:p_n(u)=p_n(a)\}=[\,p_n(a)/n,\;a\,]$ and
$\{v\in[0,b]:q_n(v)=q_n(b)\}=[\,q_n(b)/n,\;b\,]$;
\item[(v)] $\{J_n(a,b):(a,b)\in[0,\tfrac12]^2\}$ is exactly the set of
intervals of $[n]$ containing $i_0$, and for each fixed $(a,b)$,
$\{I_n(u,v):0\le u\le a,\ 0\le v\le b\}$ is exactly the set of intervals
$I$ with $i_0\in I\subseteq J_n(a,b)$.
\end{enumerate}
\end{lemma}
\begin{proof}
(i) If $p_n(a)=\lfloor an\rfloor$ this is the definition of the floor.  If
$p_n(a)=P_{\max}<\lfloor an\rfloor$ then $P_{\max}<an$, so
$a-P_{\max}/n>0$; moreover $P_{\max}=\lceil n/2\rceil-1\ge n/2-1$ and
$a\le\tfrac12$ give $a-P_{\max}/n\le\tfrac12-(\tfrac12-\tfrac1n)=\tfrac1n$.
The argument for $q_n$ is identical, using
$Q_{\max}=\lfloor n/2\rfloor\ge\frac{n-1}{2}$, which gives the
(even smaller) bound $b-Q_{\max}/n\le\frac1{2n}$.\\
\\
(ii) By (i), $u-\frac1n\le\frac{p_n(u)}{n}\le u$ and
$v-\frac1n\le\frac{q_n(v)}{n}\le v$.  Adding and using
$D_n=\frac{p_n(u)+q_n(v)+1}{n}$ gives
$u+v-\frac1n\le D_n(u,v)\le u+v+\frac1n$.\\
\\
(iii) The upper bound follows from (ii) and $\frac1n\le u+v$.  For the lower
bound, if $u+v\ge\frac2n$ then $D_n\ge u+v-\frac1n\ge\frac12(u+v)$ by (ii); if
$\frac1n\le u+v<\frac2n$ then $D_n\ge\frac1n>\frac12(u+v)$.\\
\\
(iv) Put $P:=p_n(a)$.  If $P<P_{\max}$ then $P=\lfloor an\rfloor$ and, for
$u\le a$, $p_n(u)=P$ iff $\lfloor un\rfloor=P$ iff
$u\in[P/n,(P+1)/n)$; intersecting with $[0,a]$ gives $[P/n,a]$.  If
$P=P_{\max}$ then, for $u\le a$, $p_n(u)=P_{\max}$ iff
$\lfloor un\rfloor\ge P_{\max}$ iff $u\ge P_{\max}/n$, i.e.\
$u\in[P_{\max}/n,a]$.  The statement for $q_n$ is identical.\\
\\
(v) As $a$ ranges over $[0,\tfrac12]$, $\lfloor an\rfloor$ takes every value in
$\{0,1,\dots,\lfloor n/2\rfloor\}$, hence $p_n$ takes every value in
$\{0,\dots,P_{\max}\}$ because $P_{\max}\le\lfloor n/2\rfloor$.  Likewise $q_n$
takes every value in $\{0,\dots,Q_{\max}\}$ because
$Q_{\max}=\lfloor n/2\rfloor$.  This gives the first assertion.  For the
second, $p_n$ and $q_n$ are nondecreasing, so $0\le u\le a$ and $0\le v\le b$
imply $p_n(u)\le p_n(a)$, $q_n(v)\le q_n(b)$, i.e.\
$i_0\in I_n(u,v)\subseteq J_n(a,b)$; conversely, if
$i_0\in I=[i_0-p:i_0+q]\subseteq J_n(a,b)$ then $p\le p_n(a)$ and
$q\le q_n(b)$; since $p\le p_n(a)\le\lfloor an\rfloor\le an$, the point
$u:=p/n$ lies in $[0,a]$ and satisfies $\lfloor un\rfloor=p\le P_{\max}$, i.e.\
$p_n(u)=p$.  Similarly there is $v\in[0,b]$ with $q_n(v)=q$.
\end{proof}
\begin{lemma}\label{lem:Cn}
For $(a,b)\in[0,\tfrac12]^2$, $0\le u\le a$, $0\le v\le b$, let $C_n(a,b;u,v)$ be as defined in \eqref{eq:Cn}. Then, 
$$
C_n(a,b;u,v)=C_{I_n(u,v),\,J_n(a,b)} ,
$$
where  for discrete nested intervals $I,J$, $C_{I,J}$ is defined in \eqref{eq:Cunified}.
\end{lemma}
\begin{proof}
Write $J=J_n(a,b)=[j_1:j_2]$ and $I=I_n(u,v)=[s:t]$, so that
$j_1=i_0-p_n(a)$, $j_2=i_0+q_n(b)$, $s=i_0-p_n(u)$, $t=i_0+q_n(v)$.  Then
$s=j_1\iff p_n(u)=p_n(a)$ and $t=j_2\iff q_n(v)=q_n(b)$.  Moreover
$j_1=1\iff p_n(a)=i_0-1=P_{\max}$ and $j_2=n\iff q_n(b)=n-i_0=Q_{\max}$, so
$w_{\ell, n}(a)=\wL(J)$ and $w_{r, n}(b)=\wR(J)$ in the notation of
\eqref{eq:Cunified}. The claim follows from \eqref{eq:Cunified} and
\eqref{eq:Cn}.
\end{proof}

\subsection{Brownian preliminaries and finiteness of $L$}\label{app:BM}
We now recall some elementary properties of the Brownian path 
that will be used in the proofs. To this end, let us write 
$$
g(v):=\frac{\sigma B(v)}{v}\ \ (v>0) \: \mbox{ and } \:\:
\rho(s):=\sup_{|t|\le s}|B(t)|\ \ (s\ge0)
$$
where $B$ is the two-sided Brownian motion from 
\eqref{def:two_sided}. Note that $1-\wL(a)-\wR(b)\in\{-1,-\tfrac12,0\}$, and that for all $u,v\ge0$
\begin{equation}\label{eq:rhobd}
|B(v)-B(-u)|\le|B(v)|+|B(-u)|\le2\rho\big(\max(u,v)\big)\le2\rho(u+v).
\end{equation}

\begin{lemma}\label{lem:BM}
The following hold almost surely.
\begin{enumerate}
\item[(a)] $\rho$ is nondecreasing and continuous, and $\rho(s)\downarrow0$ as
$s\downarrow0$.
\item[(b)] $\displaystyle\liminf_{v\downarrow0}\frac{B(v)}{v}=-\infty$;
consequently $\inf_{0<v<b}g(v)=-\infty$ for every $b>0$.
\item[(c)] $\displaystyle\limsup_{u\downarrow0}\frac{B(-u)}{u}=+\infty$;
consequently $\inf_{0<u<a} -\sigma \,\frac{B(-u)}{u} = -\infty$ for every $a>0$.
\end{enumerate}
\end{lemma}

\begin{proof}
(a) Monotonicity is clear. Continuity and $\rho(0+)=0$ follow from the
continuity of the path $t\mapsto B(t)$ and from $B(0)=0$.\\
\\
(b) By the law of the iterated logarithm for Brownian motion at time zero (\cite[Theorem~2.9.23]{KS}), 
$$\liminf_{v\downarrow0}\tfrac{B(v)}{\sqrt{2v\log\log(1/v)}}=-1$$ almost surely. Since \sloppy
$\sqrt{2v\log\log(1/v)}/v\to\infty$ as $v\downarrow0$, this gives
$\liminf_{v\downarrow0}B(v)/v=-\infty$, and then
$\inf_{0<v<b}g(v)\le\sigma\liminf_{v\downarrow0}B(v)/v=-\infty$.\\
\\
(c) The process $t\mapsto B(-t)$, $t\ge0$, is a standard Brownian motion, and
so is its negative. Applying (b) to the latter gives
$\limsup_{u\downarrow0}B(-u)/u=+\infty$, and
$\inf_{0<u<a}(-\sigma B(-u)/u)\le-\sigma\limsup_{u\downarrow0}B(-u)/u=-\infty$.
\end{proof}

\begin{lemma}[Finiteness of $L$]\label{lem:finite}
Let 
\begin{equation}\label{def:fV}
V:=\sup_{\substack{(a,b)\in[0,1/2]^2\\ a+b>0}}Z(a,b;a,b).
\end{equation}
Almost surely $V<\infty$, and $\mathbb I(a,b)>-\infty$ for every
$(a,b)\in(0,1/2]^2$.  Consequently, $-\infty<L\le V<\infty$.
\end{lemma}

\begin{proof}
We first prove $V<\infty$. By Lemma~\ref{lem:BM}(a) pick $s_0\in(0,\tfrac12)$ with
$2\sigma\rho(s_0)\le c$.  If $a+b\le s_0$ then $a,b<\tfrac12$, so
$1-\wL(a)-\wR(b)=-1$, and by \eqref{eq:rhobd} and monotonicity of $\rho$,
$$
Z(a,b;a,b)\le\frac{2\sigma\rho(a+b)-2c}{a+b}\le\frac{2\sigma\rho(s_0)-2c}{a+b}
\le\frac{-c}{a+b}\le-\frac{c}{s_0}.
$$
If $a+b>s_0$ then, using \eqref{eq:rhobd}, $|1-\wL-\wR|\le1$ and $a+b\le1$,
$$
Z(a,b;a,b)\le\frac{2\sigma\rho(1)+2c}{s_0}<\infty .
$$
Hence $V\le\big(2\sigma\rho(1)+2c\big)/s_0<\infty$; trivially $V>-\infty$.\\
\\
\emph{$\mathbb I(a,b)>-\infty$ for $(a,b)\in(0,1/2]^2$.}  Fix such $(a,b)$ and
$(u,v)$ with $0\le u\le a$, $0\le v\le b$, $u+v>0$.  There are four cases,
according to \eqref{eq:Ccont}.
\begin{itemize}
\item $u<a$ and $v<b$: then $C=1$ and, by \eqref{eq:rhobd},
$$
Z=\frac{2c+\sigma(B(v)-B(-u))}{u+v}\ \ge\ \frac{2c-2\sigma\rho(u+v)}{u+v}=:\varphi(u+v),
$$
where $s\mapsto\varphi(s)$ is continuous on $(0,a+b]$ and $\varphi(s)\to+\infty$
as $s\downarrow0$ (because $\rho(s)\to0$ and $c>0$); hence
$\inf_{0<s\le a+b}\varphi(s)>-\infty$.
\item $u=a$, $v<b$: then $C=1-\wL(a)\in\{0,\tfrac12\}$ is nonnegative and
$u+v\ge a$, so $Z\ge-2\sigma\rho(1)/a$.
\item $u<a$, $v=b$: then $C=1-\wR(b)\ge0$ and $u+v\ge b$, so
$Z\ge-2\sigma\rho(1)/b$.
\item $u=a$, $v=b$: then $Z=Z(a,b;a,b)\in\R$.
\end{itemize}
Combining the four cases, $Z(a,b;\cdot,\cdot)$ is bounded below on the inner
domain by a finite (random) constant, so $\mathbb I(a,b)>-\infty$.\\
\\
Finally $L\ge\mathbb I(\tfrac14,\tfrac14)>-\infty$ and, since
$\mathbb I(a,b)\le Z(a,b;a,b)=Z(a,b;a,b)\le V$ whenever $a+b>0$, also $L\le V<\infty$.
\end{proof}

\begin{remark}
The inner infimum $\mathbb I(a,b)$ may be equal to $-\infty$ when
$\min(a,b)=0$. For instance, for $b=0$ and $a\in(0,\tfrac12)$ one has
$C(a,0;u,0)=0$ for all $u<a$, so that
$\mathbb I(a,0)\le\inf_{0<u<a}\big(-\sigma B(-u)/u\big)=-\infty$ by
Lemma~\ref{lem:BM}-(c).  This is harmless: $L$ is a supremum, and
Lemma~\ref{lem:outer} shows that it is attained away from the axes.
\end{remark}

\subsection{A coupling for the local averages}\label{app:coupling}

The following lemma is used in the proofs of parts $(2)$ and $(3)$ of Proposition~\ref{prop:rao_in_our_case}. For $\eta\in(0,1)$ recall from \eqref{eq:S_eta_T_eta} that
$$
T_\eta:=\{(u,v)\in[0,\tfrac12]^2:\ u+v\ge\eta\}.
$$

\begin{lemma}[Uniform convergence of the local averages]\label{lem:coupling}
There exist, on a common probability space, random functions $\widetilde H_n$
on $[0,\frac12]^2$, $n\ge1$, and a standard two-sided Brownian motion $B$ on
$[-\tfrac12,\tfrac12]$, such that:
\begin{enumerate}
\item[(i)] for every $n$, the process $\{\widetilde H_n(u,v)\}$ has the same
distribution as $\{H_n(u,v)\}$, where $H_n$ is defined in \eqref{eq:Hn};
\item[(ii)] with $H(u,v):=\sigma\big(B(v)-B(-u)\big)/(u+v)$, almost surely
$$
\sup_{(u,v)\in T_\eta}\big|\widetilde H_n(u,v)-H(u,v)\big|\longrightarrow0
\qquad\text{for every }\eta\in(0,1).
$$
\end{enumerate}
\end{lemma}

\begin{proof}
Let $M_n(t):=n^{-1/2}\sum_{i=1}^{\lfloor nt\rfloor}\eps_i$, $0\le t\le1$. Since
$\sum_{i\in I_n(u,v)}\eps_i=\sqrt n\,\{M_n(t_n^+(v))-M_n(t_n^-(u))\}$ with
$$
t_n^+(v):=\frac{i_0+q_n(v)}{n},\qquad t_n^-(u):=\frac{i_0-p_n(u)-1}{n},
$$
and $|I_n(u,v)|=nD_n(u,v)$, we have
\begin{equation}\label{eq:Hn_from_Mn}
H_n(u,v)=\frac{M_n\big(t_n^+(v)\big)-M_n\big(t_n^-(u)\big)}{D_n(u,v)} .
\end{equation}
By Donsker's theorem (\cite[Theorem~14.1]{Bil}), $M_n$ converges in
distribution to $\sigma W$ in the space $D[0,1]$ with the Skorokhod topology,
where $W$ is a standard Brownian motion. This space is separable, so by the
Skorokhod representation theorem (\cite[Theorem~6.7]{Bil}) there are, on a
common probability space, processes $\widetilde M_n$ with the same
distribution as $M_n$ and a standard Brownian motion $\widetilde W$ such that
$\widetilde M_n\to\sigma\widetilde W$ in the Skorokhod topology, almost surely.
Since the limit has continuous paths, the convergence is uniform:
$$
\|\widetilde M_n-\sigma\widetilde W\|_\infty\longrightarrow0
\qquad\text{almost surely}.
$$
Define $\widetilde H_n$ by \eqref{eq:Hn_from_Mn} with $\widetilde M_n$ in place
of $M_n$, and $B(t):=\widetilde W(\tfrac12+t)-\widetilde W(\tfrac12)$. Then (i)
holds, because $H_n$ is the same measurable function of $M_n$ as
$\widetilde H_n$ is of $\widetilde M_n$.\\
\\
For (ii), fix a sample point at which $\widetilde W$ is continuous and
$\|\widetilde M_n-\sigma\widetilde W\|_\infty\to0$, and let $\omega$ be the
modulus of continuity of $\widetilde W$ on $[0,1]$. Since
$0\le i_0/n-\tfrac12\le\frac1{2n}$, Lemma~\ref{lem:param}(i) gives
$$
\big|t_n^+(v)-(\tfrac12+v)\big|\le\frac2n,\qquad
\big|t_n^-(u)-(\tfrac12-u)\big|\le\frac3n,
$$
uniformly in $u,v\in[0,\frac12]$. Hence the numerators
$N_n(u,v):=\widetilde M_n(t_n^+(v))-\widetilde M_n(t_n^-(u))$ and
$N(u,v):=\sigma\{\widetilde W(\tfrac12+v)-\widetilde W(\tfrac12-u)\}$ satisfy
$$
\sup_{u,v}|N_n(u,v)-N(u,v)|\le2\|\widetilde M_n-\sigma\widetilde W\|_\infty
+2\sigma\,\omega(3/n)\longrightarrow0 .
$$
Let $\eta\in(0,1)$ and $n\ge2/\eta$. By Lemma~\ref{lem:param}(ii),
$|D_n(u,v)-(u+v)|\le\frac1n$ and $D_n(u,v)\ge\eta/2$ on $T_\eta$. Therefore,
on $T_\eta$,
$$
\Big|\frac{N_n}{D_n}-\frac{N}{u+v}\Big|
\le\frac{|N_n-N|}{D_n}+|N|\,\frac{|D_n-(u+v)|}{D_n\,(u+v)}
\le\frac2\eta\,\sup_{u,v}|N_n-N|+\frac{4\sigma\|\widetilde W\|_\infty}{\eta^2\,n},
$$
which tends to zero. This proves (ii).
\end{proof}

\subsection{Results required in the proof of Proposition~\ref{prop:rao_in_our_case}-(1)}\label{app:step3}
Recall the definitions of $\mathbb I$ and $\mathbb{I}_{\eta}$ from \eqref{eq:defn_I}-\eqref{eq:I_eta}.
\begin{lemma}\label{lem:outer}
Almost surely, there exists a random $\eta_0>0$, such that
$$L=\displaystyle\sup_{(a,b)\in[\eta_0,1/2]^2}\mathbb I(a,b).$$
\end{lemma}

\begin{proof}
We work on the event of probability one on which the conclusions of
Lemmas~\ref{lem:BM} and~\ref{lem:finite} hold. By Lemma~\ref{lem:finite},
$-\infty<L<\infty$, so there is a sequence $(a_k,b_k)\in[0,\frac12]^2$ with
$a_k+b_k>0$ and $\mathbb I(a_k,b_k)\to L$. Passing to a subsequence, we may
assume that $(a_k,b_k)\to(a_*,b_*)\in[0,\frac12]^2$. We show that $a_*>0$ and
$b_*>0$, by excluding three cases.\\
\\
\emph{Case 1: $a_*=0$ and $b_*=0$.} For large $k$ we have $a_k,b_k<\tfrac12$,
hence $C(a_k,b_k;a_k,b_k)=-1$, and by \eqref{eq:rhobd},
$$
\mathbb I(a_k,b_k)\le Z(a_k,b_k;a_k,b_k)\le
\frac{2\sigma\rho(a_k+b_k)-2c}{a_k+b_k}.
$$
By Lemma~\ref{lem:BM}(a) there is $s_0\in(0,\tfrac12)$ with
$2\sigma\rho(s_0)\le c$. For large $k$ we have $a_k+b_k\le s_0$, and then
$\mathbb I(a_k,b_k)\le-c/(a_k+b_k)$. The right side tends to $-\infty$, which
contradicts $\mathbb I(a_k,b_k)\to L>-\infty$.\\
\\
\emph{Case 2: $a_*=0$ and $b_*\in(0,\tfrac12]$.} By Lemma~\ref{lem:BM}(b)
there is $v_0\in(0,b_*/2]$ with $g(v_0)<L-1$. For large $k$ we have
$a_k<\tfrac12$ and $b_k>v_0$. Then $(a_k,v_0)\in D(a_k,b_k)$, and
$C(a_k,b_k;a_k,v_0)=1-\wL(a_k)=0$, so that
$$
\mathbb I(a_k,b_k)\le Z(a_k,b_k;a_k,v_0)
=\frac{\sigma\big(B(v_0)-B(-a_k)\big)}{a_k+v_0}.
$$
As $k\to\infty$ we have $a_k\to0$ and $B(-a_k)\to B(0)=0$ by continuity of
the path, so the right side tends to $g(v_0)$. Hence
$L=\lim_k\mathbb I(a_k,b_k)\le g(v_0)<L-1$, a contradiction.\\
\\
\emph{Case 3: $b_*=0$ and $a_*\in(0,\tfrac12]$.} This case is symmetric to
Case~2. By Lemma~\ref{lem:BM}(c) there is $u_0\in(0,a_*/2]$ with
$-\sigma B(-u_0)/u_0<L-1$. For large $k$ we have $b_k<\tfrac12$ and
$a_k>u_0$, so that $C(a_k,b_k;u_0,b_k)=0$ and
$$
\mathbb I(a_k,b_k)\le Z(a_k,b_k;u_0,b_k)
=\frac{\sigma\big(B(b_k)-B(-u_0)\big)}{u_0+b_k}\ \longrightarrow\
-\frac{\sigma B(-u_0)}{u_0},
$$
and the limit is smaller than $L-1$,
a contradiction.\\
\\
Hence $a_*>0$ and $b_*>0$. Put $\eta_0:=\tfrac12\min(a_*,b_*)>0$. For all
large $k$ we have $(a_k,b_k)\in[\eta_0,\frac12]^2$, whence
$$
\sup_{(a,b)\in[\eta_0,1/2]^2}\mathbb I(a,b)\ \ge\ \lim_k\mathbb I(a_k,b_k)=L .
$$
The reverse inequality is trivial.
\end{proof}

\begin{lemma}\label{lem:inner}
Almost surely there is a random $\eta_1\in(0,\frac18]$ such that for every
$\eta\in(0,\eta_1]$ and every $(a,b)\in[\eta,\frac12]^2$,
$$
\mathbb I_\eta(a,b)=\mathbb I(a,b).
$$
\end{lemma}

\begin{proof}
We work on the event of probability one on which the conclusions of
Lemmas~\ref{lem:BM} and~\ref{lem:finite} hold. By Lemma~\ref{lem:BM}(a) there
is $\eta_2\in(0,\frac18]$ with $2\sigma\rho(\eta_2)\le c$, and since
$V<\infty$ there is $\eta_3\in(0,\frac18]$ with $c/\eta_3>V$. Put
$\eta_1:=\min\{\eta_2,\eta_3\}$, and fix $\eta\in(0,\eta_1]$ and
$(a,b)\in[\eta,\frac12]^2$.\\
\\
Let $(u,v)\in D(a,b)$ with $s:=u+v<\eta$. Then $u<\eta\le a$ and
$v<\eta\le b$, so $C(a,b;u,v)=1$, and by \eqref{eq:rhobd} and the
monotonicity of $\rho$,
\begin{align*}
Z(a,b;u,v)&=\frac{\sigma(B(v)-B(-u))+2c}{s}\ \ge\ \frac{2c-2\sigma\rho(\eta_2)}{s}\\
&\ge\ \frac{c}{s}\ >\ \frac{c}{\eta}\ \ge\ \frac{c}{\eta_3}\ >\ V .
\end{align*}
On the other hand $a+b\ge2\eta$, so $(a,b)\in D_{\eta}(a,b)$ and
$$
\mathbb I_\eta(a,b)\le Z(a,b;a,b)=Z(a,b;a,b)\le V .
$$
Thus every inner pair in $D(a,b)\setminus D_{\eta}(a,b)$ gives a value which is
larger than $\mathbb I_\eta(a,b)$, and therefore
$\mathbb I(a,b)=\mathbb I_\eta(a,b)$.
\end{proof}

\subsection{Results required in the proof of Proposition~\ref{prop:rao_in_our_case}-(2)}\label{app:step1}
We first prove Lemma~\ref{lem:env}. To this end, we need the following elementary deterministic bound.
\begin{lemma}\label{aux:h}
Let $h(s)=\log(e/s)/s$.  Then $h$ is decreasing on $(0,e^2]$, and for all
$n\ge1$ and all $u,v\in[0,\frac12]$ with $u+v\ge\frac1n$,
$$
h\Big(\frac{|I_n(u,v)|}{n}\Big)\le 4\,h(u+v),
$$
where $I_n(u,v)$ is defined in \eqref{eq:JnIn}.
\end{lemma}
\begin{proof}
We have $h'(s)=-\frac1{s^2}\big(\log(e/s)+1\big)$, which is negative for
$s\in(0,e^2]$, so $h$ is decreasing there.  By Lemma~\ref{lem:param}-(iii),
$\frac{u+v}{2}\le\frac{|I_n|}{n}\le1\le e^2$ whenever $u+v\ge\frac1n$, so
monotonicity gives $h(|I_n|/n)\le h\big(\frac{u+v}{2}\big)$.  Finally, using
$u+v\le1$,
\begin{align*}
h\Big(\frac{u+v}{2}\Big)&=\frac{2}{u+v}\log\Big(\frac{2e}{u+v}\Big)
=\frac{2}{u+v}\Big[\log2+\log\Big(\frac{e}{u+v}\Big)\Big]\\
&\le\frac{2}{u+v}\Big[\log e+\log\Big(\frac{e}{u+v}\Big)\Big]
\le\frac{4}{u+v}\log\Big(\frac{e}{u+v}\Big)=4h(u+v),
\end{align*}
where the last step uses $\log(e/(u+v))\ge1$.
\end{proof}
Let us now prove Lemma~\ref{lem:env}.
\begin{proof}[Proof of Lemma~\ref{lem:env}]We abbreviate $r = 2 + \delta$. Write $p=p_n(u)$, $q=q_n(v)$, so $I_n(u,v)=[i_0-p:i_0+q]$ and $|I_n|=p+q+1$. Recall that $p\le P_{\max}$ and $q\le Q_{\max}$, so all indices below lie in $[n]$.
Define the one-sided partial sums
$$
R_q:=\sum_{i=i_0+1}^{i_0+q}\eps_i,\qquad
L_p:=\sum_{i=i_0-p}^{i_0-1}\eps_i,\qquad R_0=L_0=0 ,
$$
so that $\sum_{i\in I_n}\eps_i=L_p+\eps_{i_0}+R_q$ and
$|H_n(u,v)|\le(\sqrt n/|I_n|)\big(|R_q|+|L_p|+|\eps_{i_0}|\big)$.  Further, let
$$
\Lambda^R_n:=\max_{1\le q\le Q_{\max}}\frac{|R_q|}{\sigma\sqrt{q\log(en/q)}},
\qquad
\Lambda^L_n:=\max_{1\le p\le P_{\max}}\frac{|L_p|}{\sigma\sqrt{p\log(en/p)}} .
$$
Since $t\mapsto t\log(en/t)$ is increasing on $(0,n)$ and $q\le|I_n|\le n$, we have
$$
|R_q|\le\Lambda^R_n\,\sigma\sqrt{q\log(en/q)}\le\Lambda^R_n\,\sigma\sqrt{|I_n|\log(en/|I_n|)},
$$
and therefore
\begin{equation}\label{eq:onesided}
\frac{\sqrt n}{|I_n|}|R_q|\le\Lambda^R_n\sigma\sqrt{\frac{n\log(en/|I_n|)}{|I_n|}}
=\Lambda^R_n\,\phi(|I_n|/n)\le 2\Lambda^R_n\phi(u+v),
\end{equation}
the last inequality by Lemma~\ref{aux:h}.  The same bound holds for
$(\sqrt n/|I_n|)|L_p|$.  For the centre term, Lemma~\ref{lem:param}-(iii) gives
$|I_n|\ge n(u+v)/2$ when $u+v\ge1/n$, so
\begin{align*}
\frac{\sqrt n}{|I_n|\,\phi(u+v)}
&\le\frac{2}{\sigma}\cdot\frac{\sqrt n}{n(u+v)}\cdot
\sqrt{\frac{u+v}{\log(e/(u+v))}}\\
&=\frac{2}{\sigma\sqrt{n(u+v)\log(e/(u+v))}}\le\frac{2}{\sigma},
\end{align*}
since $n(u+v)\ge1$ and $\log(e/s)\ge1$ for $s\in(0,1]$.  Combining,
$$
|H_n(u,v)|\le\Big[2\Lambda^R_n+2\Lambda^L_n+\tfrac{2}{\sigma}|\eps_{i_0}|\Big]\phi(u+v)
\quad\text{for all }u+v\ge\tfrac1n.
$$
Therefore,
$$
\Omega^*_n(\alpha)^c\subseteq\{\Lambda^R_n>\alpha/6\}\cup\{\Lambda^L_n>\alpha/6\}
\cup\{|\eps_{i_0}|>\sigma \alpha/6\}.
$$
By Markov's inequality, the probability of the last event is at most
$(\frac{6}{\sigma \alpha})^{r}\,\E(|\eps_{i_0}|^{r})$.  It therefore suffices to show that
$$
\sup_n\PP(\Lambda^R_n>x)\le\frac{C'}{x^{r}}\qquad\text{for all }x>0;
$$
the bound for $\Lambda^L_n$ follows by the same argument.\\
\\
Assume that $Q_{\max}\ge1$, otherwise there is nothing to prove. Let
$J:=\lfloor\log_2Q_{\max}\rfloor$ and $M_j:=2^j$.  For $q\in[M_j,M_{j+1})$ we
have $q\log(en/q)\ge M_j\ell_j$ with $\ell_j:=\log(en/M_{j+1})\ge1$, because
$M_{j+1}\le2^{J+1}\le2Q_{\max}\le n$.  Hence, with $m_j:=M_{j+1}\wedge Q_{\max}$,
\begin{equation}\label{eq:dyadic}
\PP\left(\Lambda^R_n>x\right)\le \sum_{j=0}^{J}\PP\left(\max_{1\le q\le m_j}|R_q|>x\sigma\sqrt{M_j\ell_j}\right).
\end{equation}
Fix $j$ and put $x_j:=x\sigma\sqrt{M_j\ell_j}$.  Since $(R_q)_{q\ge0}$ is a martingale, Doob's $L^r$-maximal inequality
(\cite[Section~1.3]{KS}) gives
$$
\E\Big(\max_{1\le q\le m_j}|R_q|\Big)^{r} \le\Big(\frac{r}{r-1}\Big)^r\E(|R_{m_j}|^r),$$
and Rosenthal's inequality (\cite{Ros}) applied to the $m_j\le M_{j+1}$ i.i.d.\ summands
yields
$$
\E(|R_{m_j}|^r)\le C' \big(M_{j+1}\E(|\eps_1|)^r+(M_{j+1}\sigma^2)^{r/2}\big).
$$
Combining with Markov's inequality and $M_{j+1}=2M_j$,
\begin{equation}\label{eq:pj}
p_j:=\PP\Big(\max_{1\le q\le m_j}|R_q|\ge x_j\Big)
\le\frac{C'}{x^r}\Big(\frac{2\,\E(|\eps_1|^r}{\sigma^r}\,2^{-j\delta/2}\ell_j^{-r/2}
+2^{r/2}\ell_j^{-r/2}\Big),
\end{equation}
where we used $x_j^r=x^r\sigma^rM_j^{r/2}\ell_j^{r/2}$ and
$M_j^{1-r/2}=2^{-j\delta/2}$.\\
\\
For the first summand in \eqref{eq:pj},
$\sum_{j\ge0}2^{-j\delta/2}=(1-2^{-\delta/2})^{-1}<\infty$.  For the second,
set $k=J-j$. Now,
$$2^{J+1}\le n,\;
\ell_{J-k}=\log(en/2^{J-k+1})\ge1+k\log2\Rightarrow \sum_{j=0}^J\ell_j^{-r/2}\le\sum_{k\ge0}(1+k\log2)^{-r/2}<\infty,$$
because
$r/2=1+\delta/2>1$. Both bounds are independent of $n$.  Summing
\eqref{eq:pj} over $j$ and using \eqref{eq:dyadic} gives
$\sup_n\PP(\Lambda^R_n>x)\le C'/x^r$, completing the proof.
\end{proof}
We now control the probabilities of complements of the events in \eqref{eq:claimstep1} uniformly in $n$.
\begin{lemma}\label{lem:GV}
Recall the definitions of $G_{n,\eta}$ and $V_n$ from \eqref{eq:G_n_V_n}. It holds that
$$\displaystyle\lim_{\eta\downarrow0}\limsup_{n\to\infty}\PP\big(G_{n,\eta}\le V_n\big)=0 .$$
\end{lemma}

\begin{proof}
Fix $\alpha>0$. The function $s\mapsto s\log(e/s)$ has derivative $\log(1/s)\ge0$
on $(0,1]$ and tends to zero as $s\downarrow0$. Hence there is
$\eta_0(\alpha)\in(0,1]$ such that
\begin{equation}\label{eq:eta0}
\alpha\sigma\sqrt{s\log(e/s)}\le\frac c2,\quad\text{that is,}\quad
\alpha\phi(s)\le\frac{c}{2s},\qquad 0<s\le\eta_0(\alpha).
\end{equation}
We show that there are a finite constant $M(\alpha)$ and a number
$\eta_1(\alpha)\in(0,\frac18]$, which do not depend on $n$, such that for every
$\eta\in(0,\eta_1(\alpha)]$ and every $n\ge4/\eta$, on $\Omega^*_n(\alpha)\cap E_n$,
\begin{equation}\label{eqn:G_n_geq_V_n}
G_{n,\eta}\ \ge\ \frac{c}{2\eta}\ >\ M(\alpha)\ \ge\ V_n,
\end{equation}
where $E_n:=\{|\eps_{i_0}|\le c\sqrt n\}$. Note that by Chebyshev's inequality,
$\PP(E_n^c)\le\sigma^2/(c^2n)$.

\emph{Lower bound for $G_{n,\eta}$.} Let $\eta\le\eta_0(\alpha)$ and let
$(u,v)\in[0,\frac12]^2$ with $s:=u+v<\eta$. If $s\ge\frac1n$, then
$2c/D_n(u,v)\ge c/s$ by Lemma~\ref{lem:param}-(iii) and on $\Omega^*_n(\alpha)$,
by \eqref{eq:eta0},
$$
H_n(u,v)+\frac{2c}{D_n(u,v)}\ \ge\ -\alpha\phi(s)+\frac cs\ \ge\ \frac{c}{2s}
\ >\ \frac{c}{2\eta}.
$$
If $s<\frac1n$, then $p_n(u)=q_n(v)=0$, $I_n(u,v)=\{i_0\}$, and on $E_n$,
$$
H_n(u,v)+\frac{2c}{D_n(u,v)}=\sqrt n\,\eps_{i_0}+2cn\ \ge\ cn\ \ge\ \frac{c}{2\eta},
$$
because $n\ge4/\eta$. Hence $G_{n,\eta}\ge c/(2\eta)$.\\
\\
\emph{Upper bound for $V_n$.} Let $n\ge4$ and $(a,b)\in[0,\tfrac12]^2$. We
consider three cases.\\
\\
\emph{Case 1: $a+b\ge\frac1n$, $p_n(a)<P_{\max}$ and $q_n(b)<Q_{\max}$.} Then
$C_n(a,b;a,b)=-1$ and $2c/D_n(a,b)\ge c/(a+b)$ by
Lemma~\ref{lem:param}-(iii). Hence, on $\Omega^*_n(\alpha)$,
$$
Z_n(a,b;a,b)\le \alpha\phi(a+b)-\frac{c}{a+b}
\le\sup_{0<s\le1}\Big(\alpha\phi(s)-\frac cs\Big).
$$
The supremum is finite, because $\alpha\phi(s)-c/s$ is continuous on $(0,1]$
and tends to $-\infty$ as $s\downarrow0$.\\
\\
\emph{Case 2: $p_n(a)=P_{\max}$ or $q_n(b)=Q_{\max}$.} By
Lemma~\ref{lem:param}-(i), either $a\ge P_{\max}/n\ge\frac12-\frac1n$ or
$b\ge Q_{\max}/n\ge\frac12-\frac1n$, so that $a+b\ge\frac14$. Also
$C_n(a,b;a,b)\le0$. Since $\phi$ is decreasing on $(0,1]$ by
Lemma~\ref{aux:h}, on $\Omega^*_n(\alpha)$,
$$
Z_n(a,b;a,b)\le H_n(a,b)\le \alpha\phi(a+b)\le \alpha\phi(\tfrac14).
$$

\emph{Case 3: $a+b<\frac1n$.} Then $J_n(a,b)=\{i_0\}$ and $1<i_0<n$, so that
$C_n(a,b;a,b)=-1$, $D_n(a,b)=1/n$, and on $E_n$,
$$
Z_n(a,b;a,b)=\sqrt n\,\eps_{i_0}-2cn\le-cn\le0.
$$
Combining the three cases, on $\Omega^*_n(\alpha)\cap E_n$ and for $n\ge4$,
$$
V_n\le M(\alpha):=\max\Big\{\sup_{0<s\le1}\Big(\alpha\phi(s)-\frac cs\Big),\
\alpha\phi(\tfrac14),\ 0\Big\}<\infty .
$$
With $\eta_1(\alpha):=\min\{\eta_0(\alpha),\,c/(2M(\alpha)+2),\,\tfrac18\}$, this proves
\eqref{eqn:G_n_geq_V_n}.\\
\\
\emph{Conclusion.} By \eqref{eqn:G_n_geq_V_n}, Lemma~\ref{lem:env} and
Chebyshev's inequality, for $\eta\le\eta_1(\alpha)$ and $n\ge4/\eta$,
$$
\PP\big(G_{n,\eta}\le V_n\big)\le\PP\big(\Omega^*_n(\alpha)^c\big)+\PP(E_n^c)
\le\frac{C'}{\alpha^{2 + \delta}}+\frac{\sigma^2}{c^2n}.
$$
Hence
$\limsup_{\eta\downarrow0}\limsup_{n\to\infty}\PP(G_{n,\eta}\le V_n)\le C'/\alpha^{2 + \delta}$
for every $\alpha>0$, and letting $\alpha\to\infty$ completes the proof.
\end{proof}
The next two auxiliary result will be very useful in controlling the probability of complement of the other event in \eqref{eq:claimstep1} uniformly in $n$. To this end, let us recall the definitions of $\mathbb{I}_n$ and $\mathbb{I}_{n,\eta}$ from the proof of Proposition~\ref{prop:rao_in_our_case}-(2).
\begin{lemma}\label{lem:interiorpt}
Let $\alpha>0$.  There is a finite constant $R(\alpha)$, independent of $n$, such
that on $\Omega^*_n(\alpha)\cap E_n$ and for all $n\ge8$,
$$
\mathbb I_n(\tfrac14,\tfrac14)\ \ge\ -R(\alpha).
$$
\end{lemma}
\begin{proof}
For $n\ge8$ we have $p_n(\frac14)=q_n(\frac14)=\lfloor n/4\rfloor$ and
$\lfloor n/4\rfloor<P_{\max}\wedge Q_{\max}$, so that
$w_{\ell, n}(\frac14)=w_{r, n}(\frac14)=1$ and
$C_n(\frac14,\frac14;u,v)\in\{1,0,-1\}$ for every $(u,v)\in[0,\frac14]^2$. We
bound $Z_n(\frac14,\frac14;u,v)$ from below on $\Omega^*_n(\alpha)\cap E_n$ in
each of the three cases.\\
\\
\emph{Case 1: $C_n(\frac14,\frac14;u,v)=-1$.} Then
$I_n(u,v)=J_n(\frac14,\frac14)$, so that
$Z_n(\frac14,\frac14;u,v)=H_n(\frac14,\frac14)-2c/D_n(\frac14,\frac14)$. On
$\Omega^*_n(\alpha)$ we have $H_n(\frac14,\frac14)\ge-\alpha\phi(\frac12)$.
Moreover $|J_n(\frac14,\frac14)|=2\lfloor n/4\rfloor+1\ge n/2-1\ge n/4$, so
$D_n(\frac14,\frac14)\ge\frac14$. Hence
$Z_n(\frac14,\frac14;u,v)\ge-\alpha\phi(\frac12)-8c$.\\
\\
\emph{Case 2: $C_n(\frac14,\frac14;u,v)=0$.} Then exactly one of the
identities $p_n(u)=\lfloor n/4\rfloor$ and $q_n(v)=\lfloor n/4\rfloor$ holds.
By Lemma~\ref{lem:param}-(iv) the corresponding coordinate is at least
$\lfloor n/4\rfloor/n\ge\frac14-\frac1n\ge\frac18$, so $u+v\ge\frac18$. Since
$\phi$ is decreasing on $(0,1]$ by Lemma~\ref{aux:h}, on $\Omega^*_n(\alpha)$,
$$
Z_n(\tfrac14,\tfrac14;u,v)=H_n(u,v)\ge-\alpha\phi(u+v)\ge-\alpha\phi(\tfrac18).
$$

\emph{Case 3: $C_n(\frac14,\frac14;u,v)=1$.} If $u+v\ge\frac1n$, then by
Lemma~\ref{lem:param}-(iii), on $\Omega^*_n(\alpha)$,
\begin{align*}
Z_n(\tfrac14,\tfrac14;u,v)&=H_n(u,v)+\frac{2c}{D_n(u,v)}
\ge-\alpha\phi(u+v)+\frac{c}{u+v}\\
&\ge-\sup_{0<s\le1}\Big(\alpha\phi(s)-\frac cs\Big).
\end{align*}
If $u+v<\frac1n$, then $I_n(u,v)=\{i_0\}$ and, on $E_n$,
$Z_n(\frac14,\frac14;u,v)=\sqrt n\,\eps_{i_0}+2cn\ge cn>0$.\\
\\
Since $\alpha\phi(s)-c/s$ is continuous on $(0,1]$ and tends to $-\infty$ as
$s\downarrow0$, its supremum over $(0,1]$ is finite. The lemma holds with
$$
R(\alpha):=\max\Big\{\alpha\phi(\tfrac12)+8c,\ \alpha\phi(\tfrac18),\
\sup_{0<s\le1}\Big(\alpha\phi(s)-\frac cs\Big),\ 0\Big\}. \qedhere
$$
\end{proof}
We now prove another very useful result, that says with high probability,
for every interval with sufficiently short left side, there exists a choice of the
right side for which the rescaled local average falls below any
prescribed negative threshold, uniformly in all sufficiently large $n$.
\begin{lemma}[Uniform lower dip]\label{lem:dip}
Fix $A>0$ and $b_0\in(0,\frac12)$.  Then,
\begin{enumerate}
\item[(a)] $\displaystyle
\lim_{\theta\downarrow0}\limsup_{n\to\infty}
\PP\Big(\max_{0\le a<\theta}\ \min_{0\le v\le b_0}H_n(a,v)>-A\Big)=0$;
\item[(b)] $\displaystyle
\lim_{\theta\downarrow0}\limsup_{n\to\infty}
\PP\Big(\max_{0\le b<\theta}\ \min_{0\le u\le b_0}H_n(u,b)>-A\Big)=0$.
\end{enumerate}
\end{lemma}

\begin{proof}
We prove (a); the proof of (b) is the same, with Lemma~\ref{lem:BM}(c) in
place of Lemma~\ref{lem:BM}(b). Fix $\theta\in(0,\frac14]$ and
$\delta\in(0,b_0)$. Restricting the inner minimum to $v\in[\delta,b_0]$ can
only increase it, so
$$
\max_{0\le a<\theta}\ \min_{0\le v\le b_0}H_n(a,v)\ \le\
X_n:=\max_{0\le a\le\theta}\ \min_{\delta\le v\le b_0}H_n(a,v).
$$
Let $\widetilde H_n$, $H$ and $B$ be as in Lemma~\ref{lem:coupling}, and let
$\widetilde X_n$ be defined as $X_n$ with $\widetilde H_n$ in place of $H_n$.
The rectangle $[0,\theta]\times[\delta,b_0]$ is contained in $T_\delta$, and
the functional $h\mapsto\sup_{a}\inf_{v}h(a,v)$ is $1$-Lipschitz with respect
to the supremum norm on this rectangle. Hence, by
Lemma~\ref{lem:coupling}(ii), almost surely
$$
\widetilde X_n\longrightarrow X(\theta,\delta):=\sup_{0\le a\le\theta}\
\inf_{\delta\le v\le b_0}\frac{\sigma\big(B(v)-B(-a)\big)}{a+v}.
$$
Since $X_n$ and $\widetilde X_n$ have the same distribution, the Portmanteau
theorem gives
\begin{equation}\label{eq:dip_Portmanteau}
\limsup_{n\to\infty}\PP(X_n>-A)\le\PP\big(X(\theta,\delta)\ge-A\big).
\end{equation}
We now let $\theta\downarrow0$ with $\delta$ fixed. The function $H$ is
uniformly continuous on the compact rectangle $[0,\frac14]\times[\delta,b_0]$,
so $a\mapsto\inf_{\delta\le v\le b_0}H(a,v)$ is continuous on $[0,\frac14]$.
Hence $X(\theta,\delta)$ decreases, as $\theta\downarrow0$, to
$\inf_{\delta\le v\le b_0}H(0,v)=\inf_{\delta\le v\le b_0}g(v)$, and the
events $\{X(\theta,\delta)\ge-A\}$ decrease to
$\{\inf_{\delta\le v\le b_0}g(v)\ge-A\}$. By \eqref{eq:dip_Portmanteau} and
continuity of probability,
$$
\lim_{\theta\downarrow0}\limsup_{n\to\infty}
\PP\Big(\max_{0\le a<\theta}\ \min_{0\le v\le b_0}H_n(a,v)>-A\Big)
\le\PP\Big(\inf_{\delta\le v\le b_0}g(v)\ge-A\Big).
$$
The left side does not depend on $\delta$. As $\delta\downarrow0$ the events
on the right decrease to $\{\inf_{0<v\le b_0}g(v)\ge-A\}$, which has
probability zero by Lemma~\ref{lem:BM}(b). This proves (a).
\end{proof}

\begin{lemma}\label{lem:outer_n}
Recall the definitions of $L^{<\theta}_n$ and $L^{\geq \theta}_n$ from \eqref{eq:L_n_leqgeq_theta}. It holds that
$$\displaystyle\lim_{\theta\downarrow0}\limsup_{n\to\infty}
\PP\big(L^{<\theta}_n\ge L^{\ge\theta}_n\big)=0 .$$
\end{lemma}

\begin{proof}
Fix $\alpha>0$. Let $R(\alpha)$ be the constant of Lemma~\ref{lem:interiorpt}, let
$\eta_0(\alpha)$ be as in \eqref{eq:eta0}, so that
\begin{equation}\label{eq:eta0_use}
\alpha\phi(s)\le\frac{c}{2s}\qquad\text{for all }0<s\le\eta_0(\alpha),
\end{equation}
and put
$$
A:=R(\alpha)+1,\qquad
b_0:=\min\Big\{\frac{c}{4A},\ \frac{\eta_0(\alpha)}{2},\ \frac18\Big\}.
$$
Let $\theta\in(0,b_0]$ and $n\ge\max\{8,A/c\}$. We first show that, on
$\Omega^*_n(\alpha)\cap E_n$,
\begin{equation}\label{eq:outer_n_lower}
L^{\ge\theta}_n>-A,
\end{equation}
and that, for every $(a,b)\in[0,\frac12]^2$ with $\min(a,b)<\theta$, at
least one of the following holds:
\begin{equation}\label{eq:outer_n_cases}
\begin{aligned}
&\text{(a)}\ \ \mathbb I_n(a,b)\le-A;\\
&\text{(b)}\ \ a<\theta\ \text{ and }\ \mathbb I_n(a,b)\le\min_{0\le v\le b_0}H_n(a,v);\\
&\text{(c)}\ \ b<\theta\ \text{ and }\ \mathbb I_n(a,b)\le\min_{0\le u\le b_0}H_n(u,b).
\end{aligned}
\end{equation}

\emph{Proof of \eqref{eq:outer_n_lower}.} Since $\theta\le\frac18$, the pair
$(\frac14,\frac14)$ belongs to $[\theta,\frac12]^2$, so by
Lemma~\ref{lem:interiorpt},
$L^{\ge\theta}_n\ge\mathbb I_n(\frac14,\frac14)\ge-R(\alpha)>-A$.\\
\\
\emph{Proof of \eqref{eq:outer_n_cases}.} Let $\min(a,b)<\theta$. Since
$\theta\le b_0$, exactly one of the following three cases occurs.\\
\\
\emph{Case 1: $\max(a,b)\le b_0$.} Then $a,b\le\frac18$, so
$p_n(a)<P_{\max}$ and $q_n(b)<Q_{\max}$, and $C_n(a,b;a,b)=-1$. Hence
$\mathbb I_n(a,b)\le Z_n(a,b;a,b)=H_n(a,b)-2c/D_n(a,b)$. If
$a+b\ge\frac1n$, then by Lemma~\ref{lem:param}-(iii), \eqref{eq:eta0_use} and
$a+b\le2b_0\le\eta_0(\alpha)$, on $\Omega^*_n(\alpha)$,
$$
\mathbb I_n(a,b)\le \alpha\phi(a+b)-\frac{c}{a+b}\le-\frac{c}{2(a+b)}
\le-\frac{c}{4b_0}\le-A .
$$
If $a+b<\frac1n$, then $I_n(a,b)=\{i_0\}$ and, on $E_n$,
$Z_n(a,b;a,b)=\sqrt n\,\eps_{i_0}-2cn\le-cn\le-A$.\\
\\
\emph{Case 2: $a<\theta$ and $b>b_0$.} Since $a<\frac18$ we have
$w_{\ell, n}(a)=1$. For every $v\in[0,b_0]$ the pair $(a,v)$ is an inner pair
for $(a,b)$, and by \eqref{eq:Cn},
$$
C_n(a,b;a,v)=1-1-w_{r, n}(b)\1\{q_n(v)=q_n(b)\}\le0 ,
$$
so that $Z_n(a,b;a,v)\le H_n(a,v)$. Hence
$\mathbb I_n(a,b)\le\min_{0\le v\le b_0}H_n(a,v)$.\\
\\
\emph{Case 3: $b<\theta$ and $a>b_0$.} By the same argument,
$\mathbb I_n(a,b)\le\min_{0\le u\le b_0}H_n(u,b)$.\\
\\
\emph{Conclusion.} By \eqref{eq:outer_n_lower} and \eqref{eq:outer_n_cases},
for $\theta\in(0,b_0]$ and $n\ge\max\{8,A/c\}$,
\begin{align*}
\big\{L^{<\theta}_n\ge L^{\ge\theta}_n\big\}\subseteq{}&
\Omega^*_n(\alpha)^c\cup E_n^c
\cup\Big\{\max_{0\le a<\theta}\ \min_{0\le v\le b_0}H_n(a,v)>-A\Big\}\\
&\cup\Big\{\max_{0\le b<\theta}\ \min_{0\le u\le b_0}H_n(u,b)>-A\Big\}.
\end{align*}
Indeed, on the complement of the right side we have
$L^{<\theta}_n\le-A<L^{\ge\theta}_n$. By Lemma~\ref{lem:env}, Chebyshev's
inequality and Lemma~\ref{lem:dip},
$$
\lim_{\theta\downarrow0}\limsup_{n\to\infty}
\PP\big(L^{<\theta}_n\ge L^{\ge\theta}_n\big)\le\frac{C}{\alpha^{\,r}} .
$$
The left side does not depend on $\alpha$, so letting $\alpha\to\infty$ completes
the proof.
\end{proof}

\subsection{Results required in the proof of Proposition~\ref{prop:rao_in_our_case}-(3)}\label{app:step2}
It only remains to prove the deterministic result in Lemma~\ref{lem:main_lemma_weak_convergence}. 
\begin{proof}[Proof of Lemma~\ref{lem:main_lemma_weak_convergence}]
Throughout, $n\ge2/\eta$, so that $\eta/2\le D_n(u,v)\le2$ on $T_\eta$ by
Lemma~\ref{lem:param}(ii). Since $|C_n|\le1$, $|C|\le1$ and the functions
$h_n$ are uniformly bounded, all the quantities below are finite. For
$(a,b)\in S_\eta$ write
\begin{align*}
G_n(a,b)&:=\inf_{(u,v)\in D_{\eta}(a,b)}
 \Big\{h_n(u,v)+\frac{2c\,C_n(a,b;u,v)}{D_n(u,v)}\Big\},\\
G(a,b)&:=\inf_{(u,v)\in D_{\eta}(a,b)}
 \Big\{h(u,v)+\frac{2c\,C(a,b;u,v)}{u+v}\Big\}.
\end{align*}
We first record two properties of the coefficients.\\
\\
\emph{Claim 1.} Recall the definition of $S_\eta$ from \eqref{eq:S_eta_T_eta} and let $(a,b)\in S_\eta$ and let $(u_n,v_n)\in D_{\eta}(a,b)$ with
$(u_n,v_n)\to(u,v)$. Then $C_n(a,b;u_n,v_n)\ge C(a,b;u,v)$ for all large $n$.\\
\\
Indeed, if $a<\tfrac12$ then $p_n(a)\le an<n/2-1\le P_{\max}$ for large $n$,
so $w_{\ell, n}(a)=1=\wL(a)$; if $a=\tfrac12$ then $p_n(a)=P_{\max}$ and
$w_{\ell, n}(a)=\tfrac12=\wL(a)$ for all $n$. If $u<a$, then by
Lemma~\ref{lem:param}(i), $p_n(u_n)\le nu_n$ and $p_n(a)\ge na-1$, so
$p_n(u_n)<p_n(a)$ as soon as $n(a-u_n)>1$, which holds for large $n$. Hence,
for large $n$,
$$
w_{\ell, n}(a)\1\{p_n(u_n)=p_n(a)\}\le\wL(a)\1\{u=a\};
$$
if $u=a$, this holds because $w_{\ell, n}(a)=\wL(a)$ for large $n$. The same
holds for the right end point, and the claim follows from \eqref{eq:Cn} and
\eqref{eq:Ccont}.\\
\\
\emph{Claim 2.} Let $(a_n,b_n)\in S_\eta$ with $(a_n,b_n)\to(a,b)$, let
$(u,v)\in D_{\eta}(a,b)$, and put
$$
u_n:=\begin{cases}a_n,&u=a,\\u,&u<a,\end{cases}
\qquad
v_n:=\begin{cases}b_n,&v=b,\\v,&v<b.\end{cases}
$$
Then $(u_n,v_n)\to(u,v)$, and for all large $n$ we have
$(u_n,v_n)\in D^+(a_n,b_n)$ and
$C_n(a_n,b_n;u_n,v_n)\le C(a,b;u,v)$.\\
\\
Indeed, if $u<a$ then $u<a_n$ for large $n$, so $0\le u_n\le a_n$, and
similarly $0\le v_n\le b_n$. If $u_n=a_n$ or $v_n=b_n$, then
$u_n+v_n\ge2\eta>\eta$; otherwise $u_n+v_n=u+v\ge\eta$. Thus
$(u_n,v_n)\in D^+(a_n,b_n)$. For the coefficient, suppose first that $u=a$.
Then $u_n=a_n$ and $\1\{p_n(u_n)=p_n(a_n)\}=1$. If $a<\tfrac12$, then
$a_n\le\tfrac12-\epsilon$ for some $\epsilon>0$ and all large $n$, so
$p_n(a_n)<P_{\max}$ and $w_{\ell, n}(a_n)=1=\wL(a)$ for large $n$; if
$a=\tfrac12$, then $w_{\ell, n}(a_n)\ge\tfrac12=\wL(a)$. In both cases
$$
w_{\ell, n}(a_n)\1\{p_n(u_n)=p_n(a_n)\}\ge\wL(a)\1\{u=a\}
$$
for large $n$. If $u<a$ the right side is zero and the inequality is trivial.
The same holds for the right end point, and the claim follows.\\
\\
\emph{Lower bound: $\liminf_nF_n(h_n)\ge F(h)$.} Fix $(a,b)\in S_\eta$ and
choose $(u_n,v_n)\in D_{\eta}(a,b)$ with
$$
h_n(u_n,v_n)+\frac{2c\,C_n(a,b;u_n,v_n)}{D_n(u_n,v_n)}\le G_n(a,b)+\frac1n .
$$
Passing to a subsequence, which we do not relabel, we may assume that
$G_n(a,b)$ converges to $\liminf_nG_n(a,b)$ and that
$(u_n,v_n)\to(u,v)\in D_{\eta}(a,b)$. Then
$|h_n(u_n,v_n)-h(u,v)|\le\|h_n-h\|_{T_\eta}+|h(u_n,v_n)-h(u,v)|\to0$ and
$D_n(u_n,v_n)\to u+v$, and by Claim~1,
\begin{align*}
\liminf_{n}G_n(a,b)
&\ge\lim_n\Big\{h_n(u_n,v_n)+\frac{2c\,C(a,b;u,v)}{D_n(u_n,v_n)}\Big\}\\
&=h(u,v)+\frac{2c\,C(a,b;u,v)}{u+v}\ \ge\ G(a,b).
\end{align*}
Since $F_n(h_n)\ge G_n(a,b)$, this gives $\liminf_nF_n(h_n)\ge G(a,b)$ for
every $(a,b)\in S_\eta$, and hence $\liminf_nF_n(h_n)\ge F(h)$.\\
\\
\emph{Upper bound: $\limsup_nF_n(h_n)\le F(h)$.} Choose
$(a_n,b_n)\in S_\eta$ with $G_n(a_n,b_n)\ge F_n(h_n)-\frac1n$. Passing to a
subsequence, we may assume that $F_n(h_n)$ converges to
$\limsup_nF_n(h_n)$ and that $(a_n,b_n)\to(a,b)\in S_\eta$. Fix
$(u,v)\in D_{\eta}(a,b)$ and let $(u_n,v_n)$ be as in Claim~2. For large $n$,
\begin{align*}
F_n(h_n)-\frac1n\le G_n(a_n,b_n)
&\le h_n(u_n,v_n)+\frac{2c\,C_n(a_n,b_n;u_n,v_n)}{D_n(u_n,v_n)}\\
&\le h_n(u_n,v_n)+\frac{2c\,C(a,b;u,v)}{D_n(u_n,v_n)},
\end{align*}
and the right side tends to $h(u,v)+2c\,C(a,b;u,v)/(u+v)$. Taking the infimum
over $(u,v)\in D_{\eta}(a,b)$ gives
$\limsup_nF_n(h_n)\le G(a,b)\le F(h)$.
\end{proof}

This concludes the proofs of all the results required in establishing the limit in the case of constant signals. We now focus on the more general case of piecewise constant signals.
Throughout the rest of this appendix section, we let $x_0\in(0,1)$ lies in the interior of a constancy
piece $[\tau_{\ell},\tau_r)$ of $f_0$, we assume $f_0(x_0)=0$, and we write
$\lambda=\lambda_n=c\sqrt n$ and $\hat\theta=\hat\theta^{(\lambda_n)}$. The case
of a constant signal is included: then $\tau_{\ell}=0$, $\tau_r=1$,
$[l_n:r_n]=[1:n]$ and $\varsigma=(0,0)$.
We first focus on the reduction to the oracle TVD estimator.

\subsection{Proofs of results required in oracle reduction for piecewise constant signals}\label{app:oracle_reduction}
We start by proving Lemma~\ref{lem:restrict}.
\begin{proof}[Proof of Lemma~\ref{lem:restrict}]
The function $Q_n$ is the sum of a strictly convex quadratic function, a
convex function and a linear function. Hence it is strictly convex and
coercive, and it has a unique minimizer. It remains to show that
$\hat v:=(\hat\theta_i)_{l_n\le i\le r_n}$ is a minimizer. For this it is enough
to exhibit a subgradient of $Q_n$ at $\hat v$ which is equal to zero.\\
\\
For real numbers $x$ and $s$ with $s=1$ if $x>0$, $s=-1$ if $x<0$ and
$s\in[-1,1]$ if $x=0$, we have $|x'|\ge|x|+s(x'-x)$ for all $x'\in\R$. By
\eqref{eqn:tvd-subgradients}, this applies with $x=\hat v_{i+1}-\hat v_i$ and
$s=z_i$, for $l_n\le i<r_n$. Adding these inequalities to the identities
$\frac12(\eps_i-v_i)^2=\frac12(\eps_i-\hat v_i)^2+(\hat v_i-\eps_i)(v_i-\hat v_i)
+\frac12(v_i-\hat v_i)^2$, we obtain, for every $v\in\R^{r_n-l_n+1}$,
$$
Q_n(v)\ge Q_n(\hat v)+\sum_{i=l_n}^{r_n}g_i\,(v_i-\hat v_i),
\qquad
g_i:=\hat v_i-\eps_i+\lambda_n\,(z_{i-1}-z_i).
$$
Indeed, the coefficient of $v_i-\hat v_i$ coming from the terms
$\lambda_n|v_{i+1}-v_i|$ and $\lambda_n|v_i-v_{i-1}|$ is $-\lambda_n z_i$ for
$i<r_n$ and $+\lambda_n z_{i-1}$ for $i>l_n$, and the two linear terms of $Q_n$
contribute $+\lambda_n z_{l_n-1}$ for $i=l_n$ and $-\lambda_n z_{r_n}$ for
$i=r_n$. Since $Y_i=\eps_i$ for $l_n\le i\le r_n$, the equations
\eqref{eq:tvd-kkt} give $g_i=0$ for every $l_n\le i\le r_n$. Hence
$Q_n(v)\ge Q_n(\hat v)$ for all $v$.
\end{proof}

\begin{proof}[Proof of Lemma~\ref{lem:conv_sign_variables}]
We prove the statement for $z_{l_n-1}$, and indicate at the end the changes for $z_{r_n}$. Recall from \eqref{eqn:jump_sign_defn} that
\begin{align*}
D_{\ell}&:=f_0(\tau_{\ell}-)-f_0(x_0),\quad\varsigma_{\ell} :=\operatorname{sign}(-D_{\ell})
\:\:\text{ if }\tau_{\ell}>0,\\
D_{r}&:=f_0(\tau_r)-f_0(x_0),\quad\:\:\:\,\varsigma_{r}:=\operatorname{sign}(D_{r})
\:\:\:\:\:\,\text{ if }\tau_r<1.
\end{align*}
\emph{Case 1: $\tau_{\ell}=0$.} Then $\varsigma_{\ell}=0$ and $l_n=1$, so that
$z_{l_n-1}=z_0=0=\varsigma_{\ell}$ for all $n$.\\
\\
\emph{Case 2: $\tau_{\ell}>0$ and $D_{\ell}<0$}, so that $\varsigma_{\ell}=1$. Let
$[\tau_{\ell'},\tau_{\ell})$ be the interval of constancy of $f_0$ immediately to the left
of $[\tau_{\ell},\tau_r)$; on this piece $f_0$ is equal to $D_{\ell}$. Fix
$\delta\in\big(0,\min\{\tau_{\ell}-\tau_{\ell'},\,\tau_r-\tau_{\ell}\}\big)$ and let
$m_n:=\lfloor n\delta\rfloor$. Since $n\tau_{\ell}\le l_n<n\tau_{\ell}+1$, for all large
$n$ we have
$$
\theta^*_i=D_{\ell}\ \ (l_n-m_n\le i\le l_n-1),\qquad
\theta^*_i=0\ \ (l_n\le i\le l_n+m_n-1).
$$
Summing \eqref{eq:tvd-kkt} over each of the two windows gives
\begin{align*}
\frac{1}{m_n}\sum_{i=l_n}^{l_n+m_n-1}\hat{\theta}_i
&=\frac{1}{m_n}\sum_{i=l_n}^{l_n+m_n-1}\eps_i
+\frac{\lambda_n}{m_n}\,(z_{l_n+m_n-1}-z_{l_n-1}),\\
\frac{1}{m_n}\sum_{i=l_n-m_n}^{l_n-1}\hat{\theta}_i
&=D_{\ell}+\frac{1}{m_n}\sum_{i=l_n-m_n}^{l_n-1}\eps_i
+\frac{\lambda_n}{m_n}\,(z_{l_n-1}-z_{l_n-m_n-1}).
\end{align*}
By the weak law of large numbers the averages of the errors tend to zero in
probability, and since $|z_i|\le1$ and $\lambda_n/m_n\to0$, so do the last
terms. Hence the first average converges in probability to $0$ and the second
to $D_{\ell}$. As $D_{\ell}<D_{\ell}/2<0$, the event
$$
E_{n,\delta}:=\Big\{\max_{l_n\le i\le l_n+m_n-1}\hat{\theta}_i>\frac{D_{\ell}}{2},\ \
\min_{l_n-m_n\le i\le l_n-1}\hat{\theta}_i<\frac{D_{\ell}}{2}\Big\}
$$
satisfies $\PP(E_{n,\delta})\to1$. We claim that on $E_{n,\delta}$,
\begin{equation}\label{eq:dual_bound}
0\le\lambda_n\,(1-z_{l_n-1})\le
\max\Big\{
\max_{0\le h\le m_n-1}\Big|\sum_{i=l_n}^{l_n+h}\eps_i\Big|,\
\max_{1\le h\le m_n}\Big|\sum_{i=l_n-h}^{l_n-1}\eps_i\Big|
\Big\}.
\end{equation}
The first inequality holds because $z_{l_n-1}\le1$. For the second we
distinguish two cases.\\
\\
(a) Suppose $\hat\theta_{l_n-1}\le D_{\ell}/2$. Let $k+1$ be the smallest index
in $[l_n:l_n+m_n-1]$ with $\hat\theta_{k+1}>D_{\ell}/2$; it exists on
$E_{n,\delta}$. Then $\hat\theta_k\le D_{\ell}/2<\hat\theta_{k+1}$, so $z_k=1$ by
\eqref{eqn:tvd-subgradients}, and $\hat\theta_i\le D_{\ell}/2<0$ for
$l_n\le i\le k$. Summing \eqref{eq:tvd-kkt} over $l_n\le i\le k$,
$$
\lambda_n\,(1-z_{l_n-1})=\lambda_n\,(z_k-z_{l_n-1})
=\sum_{i=l_n}^{k}(\hat\theta_i-\eps_i)\le-\sum_{i=l_n}^{k}\eps_i .
$$
If $k=l_n-1$ the sums are empty and $z_{l_n-1}=1$.\\
\\
(b) Suppose $\hat\theta_{l_n-1}>D_{\ell}/2$. Let $k$ be the largest index in
$[l_n-m_n:l_n-2]$ with $\hat\theta_k\le D_{\ell}/2$; it exists on
$E_{n,\delta}$. Then $z_k=1$, and $\hat\theta_i>D_{\ell}/2>D_{\ell}$ for
$k<i\le l_n-1$. Summing \eqref{eq:tvd-kkt} over $k<i\le l_n-1$, where
$Y_i=D_{\ell}+\eps_i$,
$$
\lambda_n\,(z_{l_n-1}-1)=\lambda_n\,(z_{l_n-1}-z_k)
=\sum_{i=k+1}^{l_n-1}(\hat\theta_i-D_{\ell}-\eps_i)\ \ge\ -\sum_{i=k+1}^{l_n-1}\eps_i .
$$
This proves \eqref{eq:dual_bound}. By Kolmogorov's maximal inequality, applied
to the partial sums of the errors to the right and to the left of $l_n$, for
every $x>0$,
$$
\PP(1-z_{l_n-1}>x)\le\PP(E_{n,\delta}^{\,c})+\frac{2m_n\sigma^2}{x^2\lambda_n^2}.
$$
Since $\lambda_n^2=c^2n$ and $m_n\le n\delta$, it follows that
$$
\limsup_{n\to\infty}\PP(1-z_{l_n-1}>x)\le\frac{2\delta\sigma^2}{x^2c^2}.
$$
The left side does not depend on $\delta$. Letting $\delta\downarrow0$ gives
$z_{l_n-1}\to1$ in probability.\\
\\
\emph{Case 3: $\tau_{\ell}>0$ and $D_{\ell}>0$}, so that $\varsigma_{\ell}=-1$. The TVD
estimator computed from $-Y$ is $-\hat\theta$, with dual variables $-z$. The
vector $-Y$ follows the model \eqref{eq:model} with signal $-f_0$ and errors
$-\eps$, which satisfy \eqref{eq:errors}, and $-f_0$ has an upward jump at
$\tau_{\ell}$. By Case~2, $-z_{l_n-1}\to1$ in probability.\\
\\
\emph{The right end point.} If $\tau_r=1$, then $r_n=n$ and
$z_{r_n}=z_n=0=\varsigma_{r}$. Let $\tau_r<1$ and $D_{r}>0$, so that
$\varsigma_{r}=1$. The argument of Case~2 applies with the windows
$[r_n-m_n+1:r_n]$, on which $\theta^*_i=0$, and $[r_n+1:r_n+m_n]$, on which
$\theta^*_i=D_{r}$. With probability tending to one the fit takes a value
below $D_{r}/2$ in the first window and a value above $D_{r}/2$ in the
second. If $\hat\theta_{r_n+1}>D_{r}/2$, let $k$ be the largest index in
$[r_n-m_n+1:r_n]$ with $\hat\theta_k\le D_{r}/2$. Then $z_k=1$,
$\hat\theta_i>0$ for $k<i\le r_n$, and summing \eqref{eq:tvd-kkt} over these
indices gives
$\lambda_n(1-z_{r_n})=-\sum_{i=k+1}^{r_n}(\hat\theta_i-\eps_i)\le\sum_{i=k+1}^{r_n}\eps_i$.
If $\hat\theta_{r_n+1}\le D_{r}/2$, let $k+1$ be the smallest index in
$[r_n+2:r_n+m_n]$ with $\hat\theta_{k+1}>D_{r}/2$. Then $z_k=1$,
$\hat\theta_i<D_{r}$ for $r_n<i\le k$, and
$\lambda_n(1-z_{r_n})=\sum_{i=r_n+1}^{k}(\hat\theta_i-D_{r}-\eps_i)
\le-\sum_{i=r_n+1}^{k}\eps_i$. The proof is completed as in Case~2, and the
case $D_{r}<0$ follows by passing to $-Y$.
\end{proof}

We now discuss how the proof techniques can be transferred from constant signals to piecewise constant signals.
\subsection{The max-min representation for the oracle estimator}\label{app:oracle_exact}
The primary goal of this subsection is proving Lemma~\ref{lem:oracle_exact}, that states the max-min representation in \eqref{eq:oracle_sup_inf} holds for the oracle estimator. To this end, we first prove the following result on some elementary properties of the parametrization used inside the flat region.
\begin{lemma}[Properties of the parametrization on the piece]
\label{lem:param_piece}
Let $n\ge8/m_0$. Then $P_{\max}\ge1$, $Q_{\max}\ge1$, and for all
$(a,b)\in[0,a']\times[0,b']$, $0\le u\le a$, $0\le v\le b$:
\begin{enumerate}
\item[(i)] $|a-p_n(a)/n|\le\frac4n$ and $|b-q_n(b)/n|\le\frac4n$;
\item[(ii)] $|D_n(u,v)-(u+v)|\le\frac4n$;
\item[(iii)] if $u+v\ge\frac8n$, then
$\frac12(u+v)\le D_n(u,v)\le2(u+v)$; if $u+v<\frac8n$, then
$|I_n(u,v)|\le11$;
\item[(iv)] $\{u\in[0,a]:p_n(u)=p_n(a)\}=[\underline u_n(a),a]$ with
$0\le a-\underline u_n(a)\le\frac2n$, and
$\{v\in[0,b]:q_n(v)=q_n(b)\}=[\underline v_n(b),b]$ with
$0\le b-\underline v_n(b)\le\frac2n$;
\item[(v)] $p_n(a)=P_{\max}$ if and only if $a=a'$, and $q_n(b)=Q_{\max}$ if
and only if $b=b'$; the intervals $J_n(a,b)$ are exactly the intervals
$J\subseteq[l_n:r_n]$ containing $i_0$, and for each $(a,b)$ the intervals
$I_n(u,v)$ with $0\le u\le a$, $0\le v\le b$ are exactly the intervals $I$
with $i_0\in I\subseteq J_n(a,b)$.
\end{enumerate}
\end{lemma}

\begin{proof}
By \eqref{eq:PQ_bounds}, $P_{\max}\ge na'-1\ge na'/2\ge1$ and
$Q_{\max}\ge nb'-2\ge nb'/2\ge1$.\\
\\
(i) By \eqref{eq:PQ_bounds}, $|(a/a')P_{\max}-an|\le1$ and
$-2\le(b/b')Q_{\max}-bn\le0$. Taking integer parts,
$-2<p_n(a)-an\le1$ and $-3<q_n(b)-bn\le0$.\\
\\
(ii) By the proof of (i), $-4<p_n(u)+q_n(v)+1-n(u+v)\le2$.\\
\\
(iii) If $u+v\ge\frac8n$, then $\frac4n\le\frac12(u+v)$ and the two bounds
follow from (ii). If $u+v<\frac8n$, then $|I_n(u,v)|=nD_n(u,v)<n(u+v)+4<12$.\\
\\
(iv) Put $P:=p_n(a)$. For $u\le a$ we have $p_n(u)=P$ if and only if
$(u/a')P_{\max}\ge P$, that is, $u\ge\underline u_n(a):=a'P/P_{\max}$. Since
$P>(a/a')P_{\max}-1$, we get $a-\underline u_n(a)<a'/P_{\max}\le2/n$. The
argument for $q_n$ is the same, with $b'/Q_{\max}\le2/n$.\\
\\
(v) Since $P_{\max}\ge1$, $\lfloor(a/a')P_{\max}\rfloor=P_{\max}$ if and only if
$a=a'$. The function $p_n$ is nondecreasing and takes every value in
$\{0,\dots,P_{\max}\}$ on $[0,a']$, and takes every value in
$\{0,\dots,p_n(a)\}$ on $[0,a]$; the same holds for $q_n$. This gives the
remaining assertions, as in the proof of Lemma~\ref{lem:param}(v).
\end{proof}
We are now ready to prove Lemma~\ref{lem:oracle_exact}.
\begin{lemma}[Exact representation of the oracle estimator]
\label{lem:oracle_exact}
Let $n\ge8/m_0$ and let $C_n^\varsigma$ be defined by
\eqref{eq:oracle_Cn_weights}. Then \eqref{eq:oracle_sup_inf} holds for every
realization of the data. If $f_0$ is constant, the left side of
\eqref{eq:oracle_sup_inf} is equal to $\Delta_n$.
\end{lemma}

\begin{proof}
By Lemma~\ref{lem:param_piece}(v), the right side of
\eqref{eq:oracle_maxmin_discrete}, multiplied by $\sqrt n$, is the supremum
over $(a,b)\in[0,a']\times[0,b']$ of the infimum over $0\le u\le a$,
$0\le v\le b$ of
$$
H_n(u,v)+\frac{2c}{D_n(u,v)}\Big\{C_{I,J}-\frac{\varsigma_{\ell}}{2}\1\{l_n\in I\}
+\frac{\varsigma_{r}}{2}\1\{r_n\in I\}\Big\},
$$
where $I=I_n(u,v)$ and $J=J_n(a,b)$, because $\sqrt n\,\lambda/|I|=c/D_n(u,v)$. It remains to show that the
expression in braces is $C_n^\varsigma(a,b;u,v)$. As in the proof of
Lemma~\ref{lem:Cn}, \eqref{eq:Cunified} with $l_n$ and $r_n$ in place of $1$
and $n$ gives
\begin{align*}
C_{I,J}=1&-\big(1-\tfrac12\1\{p_n(a)=P_{\max}\}\big)\1\{p_n(u)=p_n(a)\}\\
&-\big(1-\tfrac12\1\{q_n(b)=Q_{\max}\}\big)\1\{q_n(v)=q_n(b)\}.
\end{align*}
Moreover $l_n\in I$ if and only if $p_n(u)=P_{\max}$, and since
$p_n(u)\le p_n(a)\le P_{\max}$,
$$
\1\{l_n\in I\}=\1\{p_n(a)=P_{\max}\}\,\1\{p_n(u)=p_n(a)\},
$$
with the analogous identity for $\1\{r_n\in I\}$. Substituting, the
coefficient of $\1\{p_n(u)=p_n(a)\}$ is
$-\{1-\frac{1-\varsigma_{\ell}}{2}\1\{p_n(a)=P_{\max}\}\}=-w^{\varsigma}_{\ell,n}(a)$,
and the coefficient of $\1\{q_n(v)=q_n(b)\}$ is $-w^{\varsigma}_{r,n}(b)$. This
proves \eqref{eq:oracle_sup_inf}. If $f_0$ is constant, then
$[l_n:r_n]=[1:n]$ and $\varsigma=(0,0)$, so that $\widetilde Q_n$ is the TVD
objective and the oracle estimator is $\hat\theta$.
\end{proof}

\subsection{Transfer of the proof architecture from constant signals to the oracle estimator}\label{app:transfer}

Let $L_n^\varsigma$ denote the right side of \eqref{eq:oracle_sup_inf}, that
is,
\begin{align*}
L_n^\varsigma&:=\sup_{\substack{0\le a\le a'\\0\le b\le b'}}\
\inf_{\substack{0\le u\le a\\0\le v\le b}}
Z_n^\varsigma(a,b;u,v),\\
Z_n^\varsigma(a,b;u,v)&:=H_n(u,v)+\frac{2c}{D_n(u,v)}\,C_n^\varsigma(a,b;u,v),
\end{align*}
where $H_n$ is defined in \eqref{eq:Hn} and let
$B(t):=W(x_0+t)-W(x_0)$ for $-a'\le t\le b'$, which is a standard two-sided
Brownian motion on $[-a',b']$. Then
$$Z^\varsigma(a,b;u,v)=\{\sigma(B(v)-B(-u))+2c\,C^\varsigma(a,b;u,v)\}/(u+v).$$
\begin{proposition}\label{prop:general}
The random variable $L^{\varsigma}_c$ is almost surely finite, and
$L_n^\varsigma\xrightarrow{\ d\ }L^{\varsigma}_c$ as $n\to\infty$.
\end{proposition}
\begin{proof}
The proof of Proposition~\ref{prop:general} follows the same path as the proof of
Theorem~\ref{thm:main}(i) at the midpoint, given in Appendix~\ref{app:null},
step by step. In that proof the square $[0,\frac12]^2$, the weights $\wL$,
$\wR$, $w_{\ell, n}$, $w_{r, n}$ and the coefficients $C$, $C_n$ enter only
through a small number of properties. We first list the properties of the
present objects which replace them, and then go through the lemmas of
Appendix~\ref{app:null} and indicate the changes. Throughout, $n\ge8/m_0$.

\medskip\noindent\emph{Properties of the coefficients.} For all
$(a,b)\in[0,a']\times[0,b']$, $0\le u\le a$, $0\le v\le b$:
\begin{enumerate}
\item[(P1)] The weights $\wL^\varsigma$, $\wR^\varsigma$,
$w^{\varsigma}_{\ell,n}$, $w^{\varsigma}_{r,n}$ take values in $\{0,\frac12,1\}$.
Hence $|C^\varsigma|\le1$ and $|C^\varsigma_n|\le1$.
\item[(P2)] $\wL^\varsigma(a)=1$ if $a<a'$, and $\wR^\varsigma(b)=1$ if
$b<b'$. Hence $C^\varsigma(a,b;u,v)=1$ if $u<a$ and $v<b$;
$C^\varsigma(a,b;a,v)=0$ if $a<a'$ and $v<b$; $C^\varsigma(a,b;u,b)=0$ if
$b<b'$ and $u<a$; and $C^\varsigma(a,b;a,b)=-1$ if $a<a'$ and $b<b'$.
\item[(P3)] $w^{\varsigma}_{\ell,n}(a)=\wL^\varsigma(a)$ and
$w^{\varsigma}_{r,n}(b)=\wR^\varsigma(b)$. This follows from
Lemma~\ref{lem:param_piece}(v). Hence the statements of (P2) hold for
$C_n^\varsigma$, with the conditions $u<a$, $v<b$ replaced by
$p_n(u)<p_n(a)$, $q_n(v)<q_n(b)$.
\item[(P4)] If $a_n\to a$ in $[0,a']$, then
$\wL^\varsigma(a_n)\ge\wL^\varsigma(a)$ for all large $n$; similarly for
$\wR^\varsigma$. Indeed, if $a<a'$ both sides are equal to $1$ for large
$n$, and if $a=a'$ the right side is $(1+\varsigma_{\ell})/2\le1$, which is the
smallest value of $\wL^\varsigma$.
\end{enumerate}
In contrast to the case treated in Appendix~\ref{app:null}, the diagonal
coefficient $C^\varsigma(a,b;a,b)$ can be positive. By (P2) this happens only
if $a=a'$ or $b=b'$, and then $a+b\ge m_0$.

\medskip\noindent\emph{Changes in Appendix~\ref{app:BM} and
Appendix~\ref{app:step3}.} We define $\mathbb I(a,b)$, $\mathbb I^R_\eta(a,b)$,
$f$ and $V$ as before, with $Z^\varsigma$ in place of $Z$ and
$[0,a']\times[0,b']$ in place of $[0,\frac12]^2$, and
$\rho(s):=\sup\{|B(t)|:|t|\le s,\ -a'\le t\le b'\}$. The localization
parameter is restricted to $\eta\in(0,m_0/4]$, and the localized outer domain
is $[2\eta,a']\times[2\eta,b']$.
\begin{itemize}
\item Lemma~\ref{lem:finite}. In the proof that $V<\infty$, choose
$s_0<m_0$. If $a+b\le s_0$, then $a<a'$, $b<b'$ and the diagonal coefficient
is $-1$ by (P2); if $a+b>s_0$, the bound uses only $|C^\varsigma|\le1$. In the
proof that $\mathbb I(a,b)>-\infty$ for $a,b>0$, the four cases use
$C^\varsigma=1$ for $u<a$, $v<b$, and
$C^\varsigma(a,b;a,v)=1-\wL^\varsigma(a)\ge0$,
$C^\varsigma(a,b;u,b)=1-\wR^\varsigma(b)\ge0$, which hold by (P1) and (P2). The
reference pair $(\tfrac14,\tfrac14)$ is replaced by $(a'/2,b'/2)$.
\item Lemma~\ref{lem:outer}. In Case~1 the pairs $(a_k,b_k)$ tend to $(0,0)$,
so $a_k<a'$, $b_k<b'$ for large $k$ and the diagonal coefficient is $-1$. In
Cases~2 and~3 the coefficients $C^\varsigma(a_k,b_k;a_k,v_0)$ and
$C^\varsigma(a_k,b_k;u_0,b_k)$ are equal to $0$ by (P2), because $a_k<a'$,
respectively $b_k<b'$, for large $k$.
\item Lemma~\ref{lem:inner} and the proof of Proposition~\ref{prop:rao_in_our_case}-(1)
use only that $C^\varsigma=1$ when $u<a$ and $v<b$, and are unchanged.
\end{itemize}

\medskip\noindent\emph{Changes in Appendix~\ref{app:coupling}.} In
Lemma~\ref{lem:coupling} we take
$T_\eta:=\{(u,v)\in[0,a']\times[0,b']:u+v\ge\eta\}$ and
$B(t):=\widetilde W(x_0+t)-\widetilde W(x_0)$. By
Lemma~\ref{lem:param_piece}(i), $|t_n^+(v)-(x_0+v)|\le5/n$ and
$|t_n^-(u)-(x_0-u)|\le5/n$, and by Lemma~\ref{lem:param_piece}(ii),
$D_n\ge\eta/2$ on $T_\eta$ for $n\ge8/\eta$. The proof is otherwise the same.

\medskip\noindent\emph{Changes in Appendix~\ref{app:step1}.} At the midpoint,
an inner interval with $u+v<\frac1n$ is the single point $\{i_0\}$. Now, by
Lemma~\ref{lem:param_piece}(iii), an inner interval with $u+v<\frac8n$ has at
most $11$ points. Accordingly we put
$$
E_n:=\Big\{\max_{i\in[l_n:r_n],\,|i-i_0|\le10}|\eps_i|\le\frac{c\sqrt n}{11}\Big\},
\qquad\PP(E_n^c)\le\frac{21\cdot121\,\sigma^2}{c^2n},
$$
so that on $E_n$, for every $(u,v)$ with $u+v<\frac8n$, writing
$k=|I_n(u,v)|\le11$,
\begin{equation}\label{eq:short_general}
\begin{aligned}
&|H_n(u,v)|\le\frac{cn}{11}\le\frac{cn}{k},\qquad\text{and hence}\\
&H_n(u,v)+\frac{2c}{D_n(u,v)}\ge\frac{cn}{11},\qquad
H_n(u,v)-\frac{2c}{D_n(u,v)}\le-\frac{cn}{11}.
\end{aligned}
\end{equation}
In all the statements below, the threshold $u+v\ge\frac1n$ is replaced by
$u+v\ge\frac8n$, Lemma~\ref{lem:param} by Lemma~\ref{lem:param_piece}, and the
bounds for a single point by \eqref{eq:short_general}.
\begin{itemize}
\item Lemma~\ref{aux:h} and Lemma~\ref{lem:env}. The event
$\Omega_n^*(K_1)$ is defined with the threshold $u+v\ge\frac8n$. The partial
sums $R_q$ and $L_p$ involve only the errors with indices in $[l_n:r_n]$. The
only change in the proof is that $2Q_{\max}\le n$ need not hold; since
$M_{j+1}\le2Q_{\max}<2n$ we have $\ell_j\ge\log(e/2)>0$ and
$\ell_{J-k}\ge\log(e/2)+k\log2$, and the two series in the last step of the
proof still converge.
\item Proof of the inclusion \eqref{eq:claimstep1}. If
$(a,b)\in[2\eta,a']\times[2\eta,b']$, $u+v<\eta$ and $n>2/\eta$, then
$p_n(u)<p_n(a)$ and $q_n(v)<q_n(b)$ by Lemma~\ref{lem:param_piece}(iv), so that
$C_n^\varsigma(a,b;u,v)=1$ by (P3). The rest of the proof is unchanged.
\item Lemma~\ref{lem:GV}. The lower bound for $G_{n,\eta}$ uses only the
coefficient $1$, and holds for $\eta\le\eta_0(K_1)$ and $n\ge6/\eta$. For the
upper bound on $V_n=\max_{a,b}Z_n^\varsigma(a,b;a,b)$ there are three
cases. If $a<a'$, $b<b'$ and $a+b\ge\frac8n$, the diagonal coefficient is
$-1$ and the bound is as before. If $a+b<\frac8n$, then $a<a'$ and $b<b'$,
and $Z_n^\varsigma(a,b;a,b)\le0$ on $E_n$ by \eqref{eq:short_general}. If
$a=a'$ or $b=b'$, then $a+b\ge m_0$, $D_n(a,b)\ge m_0/2$ and
$C_n^\varsigma\le1$, so that
$Z_n^\varsigma(a,b;a,b)\le K_1\phi(m_0)+4c/m_0$ on $\Omega_n^*(K_1)$. Thus
$V_n\le M(K_1)$ with a constant which does not depend on $n$.
\item Lemma~\ref{lem:interiorpt}. The reference pair is $(a'/2,b'/2)$. By
(P3) the coefficient $C_n^\varsigma(a'/2,b'/2;u,v)$ takes the values $-1$,
$0$ and $1$ only, and the three cases are treated as before: in the first
case $D_n\ge(a'+b')/4$; in the second case $u+v\ge m_0/4$ for
$n\ge8/m_0$, by Lemma~\ref{lem:param_piece}(iv); in the third case
\eqref{eq:short_general} is used when $u+v<\frac8n$.
\item Lemma~\ref{lem:dip} holds for every $b_0\in(0,b')$ in part (a) and
every $b_0\in(0,a')$ in part (b), with the same proof.
\item Lemma~\ref{lem:outer_n}. Take
$b_0:=\min\{c/(4A),\,\eta_0(K_1)/2,\,m_0/2\}$. In Case~1 we have
$a<a'$ and $b<b'$, so the diagonal coefficient is $-1$. In Case~2 we have
$a<a'$, hence $w^{\varsigma}_{\ell,n}(a)=1$ and
$C_n^\varsigma(a,b;a,v)=-w^{\varsigma}_{r,n}(b)\1\{q_n(v)=q_n(b)\}\le0$, because
the weights are nonnegative. Case~3 is symmetric.
\end{itemize}

\medskip\noindent\emph{Changes in Appendix~\ref{app:step2}.} In the proof of
Lemma~\ref{lem:main_lemma_weak_convergence}, Claim~1 uses that
$w^{\varsigma}_{\ell,n}(a)=\wL^\varsigma(a)$, which is (P3), and that
$p_n(u_n)<p_n(a)$ for large $n$ when $u_n\to u<a$, which follows from
Lemma~\ref{lem:param_piece}(i). Claim~2 uses that
$w^{\varsigma}_{\ell,n}(a_n)=\wL^\varsigma(a_n)\ge\wL^\varsigma(a)$ for large $n$
when $a_n\to a$, which is (P3) and (P4). The rest of the proof, and the proof
of Proposition~\ref{prop:rao_in_our_case}-(3), are unchanged.\\
\\
This concludes the proof of Proposition~\ref{prop:general}.
\end{proof}
\subsection{Proof for almost sure equality of $L$ and $U$}\label{app:L_equals_U}
In this subsection, we will argue that min-max form of the limit is almost surely equal to its max-min analogue, for any sign combination $\varsigma$ and any location $x_0$, as long as the latter lies in the interior of a constancy piece. To this end, we first argue that $U\leq L$ almost surely by the following proposition, which is a continuum analogue of
\cite[Proposition~3.1]{Chat}. The two penalty coefficients now
correspond to opposite configurations of the jump signs. 
\begin{proposition}[Well-posedness of the limiting max-min and min-max]
\label{prop:continuum_well_posedness}
Fix $\tau_{\ell}<x_0<\tau_r$ and define
\begin{align*}
\mathcal S&:=\big\{[x_0-a,x_0+b]:0<a\le x_0-\tau_{\ell},\ 0<b\le \tau_r-x_0\big\},\\
\mathcal T&:=\big\{[x_0-u,x_0+v]:0\le u\le x_0-\tau_{\ell},\ 0\le v\le \tau_r-x_0,\ u+v>0\big\}.
\end{align*}
Thus $x_0$ lies in the interior of every outer interval $J\in\mathcal S$, whereas it may be an end point of an inner interval $I\in\mathcal T$.
For $I=[x_0-u,x_0+v]\in\mathcal T$ and $J=[x_0-a,x_0+b]\in\mathcal S$
with $I\subseteq J$, write $C^\varsigma_{I,J}:=C^\varsigma(a,b;u,v)$
as in \eqref{eq:oracle_C_limit}.

Then, for any $f:\mathcal T\to\R$, $g:\mathcal T\to[0,\infty)$ and every $\varsigma\in\{-1,0,1\}^2$,
\begin{equation}\label{eq:continuum_well_posedness}
\begin{aligned}
\sup_{J\in\mathcal S}\ \inf_{\substack{I\in\mathcal T\\ I\subseteq J}}
 \big\{f(I)+C^\varsigma_{I,J}g(I)\big\}\le
\inf_{J\in\mathcal S}\ \sup_{\substack{I\in\mathcal T\\ I\subseteq J}}
 \big\{f(I)-C^{-\varsigma}_{I,J}g(I)\big\}.
\end{aligned}
\end{equation}
The suprema and infima are understood in the extended real line.
\end{proposition}
\begin{proof}
Fix $J_j=[x_0-a_j,x_0+b_j]\in\mathcal S$, $j=1,2$, and put
$I:=J_1\cap J_2=[x_0-u,x_0+v]$, where $u=a_1\wedge a_2$ and
$v=b_1\wedge b_2$. Since $u,v>0$, we have
$I\in\mathcal S\subseteq\mathcal T$. We claim that
\begin{equation}\label{eq:continuum_intersection}
\begin{aligned}
C^\varsigma_{I,J_1}+C^{-\varsigma}_{I,J_2} =-\1\{a_1=a_2<a'\}-\1\{b_1=b_2<b'\} \le0 .
\end{aligned}
\end{equation}
Indeed, if $a_1\ne a_2$, the smaller of the two is strictly less
than $a'$, so exactly one left end point contributes, with weight
one. If $a_1=a_2<a'$, both weights are one. Finally, if
$a_1=a_2=a'$, the two weights add up to
$$
\wL^\varsigma(a')+\wL^{-\varsigma}(a')
=\frac{1+\varsigma_{\ell}}{2}+\frac{1-\varsigma_{\ell}}{2}=1.
$$
Thus the total weight at the left end point is
$1+\1\{a_1=a_2<a'\}$. Similarly, since
$\wR^\varsigma(b')+\wR^{-\varsigma}(b')=1$, the total weight at
the right end point is $1+\1\{b_1=b_2<b'\}$. Subtracting these
two contributions from $2$ proves \eqref{eq:continuum_intersection}.

Since $I\in\mathcal T$ and $g(I)\ge0$, we obtain
\begin{align*}
\inf_{\substack{K\in\mathcal T\\K\subseteq J_1}}
\big\{f(K)+C^\varsigma_{K,J_1}g(K)\big\}
&\le f(I)+C^\varsigma_{I,J_1}g(I) \le f(I)-C^{-\varsigma}_{I,J_2}g(I)\\
&\le\sup_{\substack{K\in\mathcal T\\K\subseteq J_2}}
\big\{f(K)-C^{-\varsigma}_{K,J_2}g(K)\big\}.
\end{align*}
Taking the supremum over $J_1$ and then the infimum over $J_2$ gives \eqref{eq:continuum_well_posedness}.
\end{proof}
Proposition~\ref{prop:continuum_well_posedness} gives the desired
inequality $L\leq U$ with the outer
intervals restricted to $\mathcal S$.
It remains to consider the one-sided outer intervals. If $a=0$
and $b>0$, then for every $0<v<b$,
$$
C^\varsigma(0,b;0,v)=C^{-\varsigma}(0,b;0,v)=0 .
$$
By the law of the iterated logarithm at zero, almost surely
\begin{align*}
\liminf_{v\downarrow0}
\frac{\sigma\{W(x_0+v)-W(x_0)\}}{v}&=-\infty,\\
\limsup_{v\downarrow0}
\frac{\sigma\{W(x_0+v)-W(x_0)\}}{v}&=+\infty .
\end{align*}
Thus, simultaneously for every $b>0$ with $b\le b'$, the inner
infimum is $-\infty$ and the inner supremum is $+\infty$.
The same argument applies when $b=0$ and $a>0$, using the Brownian
motion $u\mapsto W(x_0)-W(x_0-u)$. Hence the one-sided outer
intervals do not affect either functional, and
\begin{equation}\label{eq:L_leq_U}
    L\leq U\text{ almost surely.}
\end{equation}
Now, the following lemma states that $L$ and $U$ have the same law. 
\begin{lemma}\label{lem:symmetry}
In the setting of Theorem~\ref{thm:main}, write $L^{\varsigma}(W)$ and
$U^\varsigma(W)$ for the dependence on the Brownian motion. Then,
$$
U^\varsigma(W)=-L^{-\varsigma}(-W)
$$
for every sample path and
\begin{equation}\label{eq:U_L_law}
   U^\varsigma\overset{d}{=}-L^{-\varsigma}\overset{d}{=}L^{\varsigma}.
\end{equation}
\end{lemma}

\begin{proof}
By \eqref{eq:oracle_Z_limit} and \eqref{eq:oracle_Zprime_limit}, the function
$Z^{-\varsigma}$ computed from the path $-W$ is equal to $-\tilde Z^{\,\varsigma}$
computed from $W$. Hence
\begin{align*}
L^{-\varsigma}(-W) = \sup_{(a,b)}\inf_{(u,v)}\big\{-\tilde Z^{\,\varsigma}(a,b;u,v)\big\} =-\inf_{(a,b)}\sup_{(u,v)}\tilde{Z}^{\,\varsigma}(a,b;u,v)=-U^\varsigma(W),
\end{align*}
which is the first statement. Since $-W$ is a standard Brownian motion, it
follows that $U^\varsigma\overset{d}{=}-L^{-\varsigma}$; in particular
$U^\varsigma$ is almost surely finite.\\
\\
It remains to show that $L^{\varsigma}\overset{d}{=}-L^{-\varsigma}$.
Consider the data vector $-Y$. It follows the model \eqref{eq:model} with the
signal $-f_0$ and the errors $-\eps$, which satisfy \eqref{eq:errors} with the
same $\sigma^2$. The signal $-f_0$ has the same interval of constancy as $f_0$, and
its jump signs at the ends of the piece containing $x_0$ are $-\varsigma$. The
TVD estimator computed from $-Y$ is $-\hat\theta$. Applying the convergence
in distribution proved in Section~\ref{app:transfer} to $-Y$, we get
$-\Delta_n\xrightarrow{\ d\ }L^{-\varsigma}$, that is,
$\Delta_n\xrightarrow{\ d\ }-L^{-\varsigma}$. Since also
$\Delta_n\xrightarrow{\ d\ }L^{\varsigma}$, the two limit laws coincide.
\end{proof}

Combining \eqref{eq:L_leq_U} and \eqref{eq:U_L_law}, we conclude that $L=U$ almost surely.
This concludes the desired proof.
\hfill$\square$

\section{Proof of Proposition~\ref{lem:limit_laws}}\label{app:limit_laws} We 
continue to use $a', b'$ for the (half-)interval lengths $x_0-\tau_{\ell}$ and $\tau_r-x_0$ respectively. Further, let 
$$l:=a'+b' \:\: \mbox{ and } \:\:  m_0:=\min\{a',b'\}.
$$
\begin{proof}[Proof of Proposition~\ref{lem:limit_laws}-(i)] Let $G := W(\tau_r)-W(\tau_{\ell})$ and
$$
B^0(t) := W(t)-W(\tau_{\ell})-\frac{t-\tau_{\ell}}{l}\,G,
\qquad \tau_{\ell}\le t\le\tau_r.
$$
We denote as $R$ the sup--inf entering the definition of $L$ 
in Theorem~\ref{thm:main} computed with $B^0$ in place of $W$. In view of the definition of $B^0$ we can write
$$
W(x_0+v)-W(x_0-u)=B^0(x_0+v)-B^0(x_0-u)+\frac{(u+v)\,G}{l}
$$
for all $0\le u\le a'$ and $0\le v\le b'$. Hence, for every outer pair $(a,b)$ and inner pair $(u,v)$,
$$
Z^\varsigma(a,b;u,v)=Z^\varsigma_0(a,b;u,v)+\frac{\sigma G}{l},
$$
where $Z^\varsigma_0$ is defined as in \eqref{eq:oracle_Z_limit} with $B^0$ in
place of $W$. Taking the infimum over $(u,v)$ and then the 
supremum over $(a,b)$ gives
$$
L=\frac{\sigma G}{l}+R .
$$
Both sides are finite almost surely since $L$ is finite by 
Theorem~\ref{thm:main}. It follows from standard properties of Brownian motion that $G$ is independent of $R$ and $G\sim N(0, l)$.
Let $\phi_s$ denote the density of the $N(0,s)$ distribution
and put $f(x):=\E[\phi_{\sigma^2/l}(x-R)]$. For every Borel set
$A\subseteq\R$, by independence and Tonelli's theorem,
$$
\PP\big(L\in A\big)
=\E\Big[\PP\Big(\frac{\sigma G}{l}\in A-R\ \Big|\ R\Big)\Big]
=\E\Big[\int_A\phi_{\sigma^2/l}(x-R)\,dx\Big]
=\int_Af(x)\,dx .
$$
Thus, $f$ is a density of $L$. Since $\phi_{\sigma^2/l}$ is
positive and bounded by $(2\pi\sigma^2/l)^{-1/2}$, the same holds for $f$.
Finally, every derivative of $\phi_{\sigma^2/l}$ is bounded on $\R$. By the
mean value theorem and dominated convergence, we may differentiate under the
expectation, and by induction $f$ is $k$ times differentiable with
$f^{(k)}(x)=\E[\phi^{(k)}_{\sigma^2/l}(x-R)]$, a continuous function of
$x$, for every $k\ge0$.
\end{proof}

\begin{proof}[Proof of Proposition~\ref{lem:limit_laws}-(ii)]
\emph{Upper bound on the tails.} The proof follows the pattern of the proof of Lemma~\ref{lem:finite}. We bound $L$ from above by choosing the inner interval equal to the outer one and bound from below by fixing the outer interval and estimating the inner infimum case by case. Moreover, we keep 
track of the size of these bounds and estimate their tails. It will be convenient to define some new random variables to this 
end. Let 
\begin{equation}\label{def:psi}
\Psi:=\sup_{\tau_{\ell}\le t\le\tau_r}|W(t)-W(x_0)|.    
\end{equation}
Also let 
\begin{equation}\label{def:Y123}
\begin{gathered}
Y_1^\pm:=\sup_{\substack{0\le u\le a',\ 0\le v\le b'\\u+v>0}}
\frac{\big(\pm\sigma\{W(x_0+v)-W(x_0-u)\}-2c\big)_+}{u+v},\\
Y_2:=\frac{2\sigma\Psi}{m_0} \:\:\: \mbox{ and } \:\:\:
Y_3:=\frac{2\sigma\Psi+2c}{\ell}.
\end{gathered}    
\end{equation}
For every outer pair $(a,b)$ with $a+b>0$, the
inner pair $(u,v)=(a,b)$ is admissible in the definition of $L$, so the
inner infimum is at most $Z(a,b;a,b)$. This is the bound
$\mathbb I(a,b)\le Z(a,b;a,b)$ in the proof of Lemma~\ref{lem:finite}. By
\eqref{eq:oracle_C_limit}, the coefficient $C(a,b;a,b)$ is as
follows.
\begin{itemize}
\item If $a<a'$ and $b<b'$, then $C(a,b;a,b)=-1$, so that
$$
Z(a,b;a,b)=\frac{\sigma\{W(x_0+b)-W(x_0-a)\}-2c}{a+b}\le Y_1^+.
$$
\item If $a=a'$ and $b<b'$, then
$C(a,b;a,b)=-\wL(a')=-(1+\varsigma_{\ell})/2\le0$ and
$a+b\ge a'$, so that $Z(a,b;a,b)\le2\sigma\Psi/a'\le Y_2$. The case
$a<a'$, $b=b'$ is symmetric.
\item If $(a,b)=(a',b')$, then
$C(a',b';a',b')=(\varsigma_{r}-\varsigma_{\ell})/2\le1$, so that
$$
Z(a',b';a',b')\le Y_3.
$$
\end{itemize}
Taking the supremum over $(a,b)$, we obtain
$L\le\max\{Y_1^+,Y_2,Y_3\}$.\\
\\
Now, the outer pair $(a,b)=(a',b')$ is admissible,
so $L\ge\inf_{(u,v)}Z(a',b';u,v)$. We estimate the inner
infimum by the same four cases as in the second part of the proof of
Lemma~\ref{lem:finite}, now with the outer interval equal to the whole piece.
\begin{itemize}
\item If $u<a'$ and $v<b'$, then $C=1$, so that
$$
Z(a',b';u,v)=\frac{\sigma\{W(x_0+v)-W(x_0-u)\}+2c}{u+v}\ge-Y_1^- .
$$
\item If $u=a'$ and $v<b'$, then
$C=1-\wL(a')=(1-\varsigma_{\ell})/2\ge0$ and $u+v\ge a'$, so
that $Z(a',b';u,v)\ge-2\sigma\Psi/a'\ge-Y_2$. The case $u<a'$,
$v=b'$ is symmetric, with $C=(1+\varsigma_{r})/2\ge0$.
\item If $(u,v)=(a',b')$, then $C=(\varsigma_{r}-\varsigma_{\ell})/2\ge-1$,
so that $Z(a',b';a',b')\ge-Y_3$.
\end{itemize}
Hence, $L\ge-\max\{Y_1^-,Y_2,Y_3\}$, which, together
with the preceding upper bound on $L$, yields
\begin{equation}\label{eq:limit_dominated}
\begin{aligned}
\{L\ge x\}&\subseteq\{Y_1^+\ge x\}\cup\{Y_2\ge x\}\cup\{Y_3\ge x\},\\
\{L\le-x\}&\subseteq\{Y_1^-\ge x\}\cup\{Y_2\ge x\}\cup\{Y_3\ge x\}.
\end{aligned}
\end{equation}

\smallskip

We now analyze the tails of $Y_2$ and $Y_3$. Since both $Y_2$ and $Y_3$ are affine functions of $\Psi$ (recall \eqref{def:psi}--\eqref{def:Y123}) and $\Psi$ has a Gaussian tail with variance at most $l = a' + b'$ by classical results (see, e.g.~\cite[Section~2.6]{KS}), we have
\begin{equation}\label{eq:Y23tail}
\PP(Y_2\ge x)+\PP(Y_3\ge x)\le 4e^{-C' \frac{x^2}{l}}
\end{equation}
for some absolute constant $C' \in (0, \infty)$.

Next, let us focus on the tails of $Y_1^\pm$. These terms come 
from short intervals around $x_0$. To analyze them, consider the processes 
\begin{align*}
\beta_1(v) &:=W(x_0+v)-W(x_0),\,\, 0\le v\le1-x_0, \mbox{ and }\\
\beta_2(u) &:=W(x_0)-W(x_0-u), \,\, 0\le u\le x_0,
\end{align*}
so that 
\begin{equation}\label{eq:increment_split}
W(x_0+v)-W(x_0-u)=\beta_1(v)+\beta_2(u).
\end{equation}
Clearly $\beta_1$ and $\beta_2$ are (independent) standard 
Brownian motions. Now if $Y_1^+\ge x$ and $x' \in (0, x)$, 
then there exist $u,v$ with $u+v>0$ such that $$\sigma\{W(x_0+v)-W(x_0-u)\}-2c\ge x'(u+v).$$
Hence by \eqref{eq:increment_split}, we have on the event $\{Y_1^+ \ge x\}$,
$$
\big(\sigma\beta_1(v)-x'v\big) + \big(\sigma\beta_2(u)-x'u\big) \ge 2c .
$$
Extending $\beta_1$ and $\beta_2$ to independent standard Brownian motions on $[0,\infty)$ and putting
$$
S_1:=\sup_{r\ge0}\big\{\sigma\beta_1(r)-x'r\big\},\qquad
S_2:=\sup_{r\ge0}\big\{\sigma\beta_2(r)-x'r\big\},
$$
we get the inclusion
$$\{Y_1^+\ge x\}\subseteq \{S_1 \ge  c\} \cup \{S_2 \ge  c\}.$$ 
By standard results on Brownian motion (see, for instance, \cite[Section~3.5.C]{KS}), $S_1$ and $S_2$ have exponential tails with rate $2x'/\sigma^2$. Taking $x' = x/2$, we thus obtain
\begin{equation*}
\PP(Y_1^+\ge x) \le 2 e^{- C' c x}    
\end{equation*}
for some $C' \in (0, \infty)$ depending on $\sigma$. By symmetry, the same bound holds for $Y_1^-$. Combining these estimates with \eqref{eq:Y23tail}, we get in view of 
\eqref{eq:limit_dominated}, 
$$\liminf_{x \to \infty}  \frac{-\log \PP(|L|\ge x)}{x} > 0.$$
\\
\emph{Lower bound on the tails.} This is more delicate. Let $x$ be sufficiently large (depending on $a', b'$ and $c$) and put
\begin{equation}\label{def:nu}
 s:=\frac{2c}{x},\qquad\nu:=x+\frac{3c}{s}=\frac{5x}{2},\qquad
x_-:=x_0-\frac s2,\qquad x_+:=x_0+\frac s2.   
\end{equation}
Since $x\ge2c/m_0$, we have $s/2\le m_0/2$, so that
$[x_-,x_+]\subset(\tau_{\ell},\tau_r)$. Consider the event
$$
E:=\Big\{\sup_{x_-\le y\le x_+}\big|\sigma\{W(y)-W(x_-)\}-\nu\,(y-x_-)\big|\le\frac c2\Big\}.
$$
We first show that $L\ge x$ on the event $E$. 
Take the outer pair
$(a,b)=(s/2,s/2)$. Since $a<a'$ and $b<b'$, the weights are equal to one, and
$C(a,b;u,v)=1-\1\{u=a\}-\1\{v=b\}$. Let $(u,v)$ be an inner pair. On the event $E$,
$$
\sigma\{W(x_0+v)-W(x_0-u)\}\ge\nu\,(u+v)-c .
$$
If $u<a$ and $v<b$, then $C=1$ and
$Z(a,b;u,v)\ge\nu+c/(u+v)\ge x$. If exactly one of $u=a$ and $v=b$ holds, then $C=0$ and $u+v\ge s/2$, so that
$Z(a,b;u,v)\ge\nu-2c/s\ge x$. If $u=a$ and $v=b$, then
$C=-1$, $u+v=s$ and $Z(a,b;u,v)\ge\nu-3c/s=x$. Hence the
inner infimum attached to $(a,b)$ is at least $x$ and $L\ge x$
on $E$.

It remains to bound $\PP(E)$ from below. Notice that the process
$$\beta(r):=W(x_-+r)-W(x_-), \: 0\le r\le s,$$ 
is a standard Brownian motion. Put $\bar \nu:=\nu/\sigma$ and $\bar c :=c/(2\sigma)$, so 
that
\begin{equation}\label{def:E}
E=\big\{\sup_{0\le r\le s}|\beta(r)-\bar \nu \,r|\le \bar c \big\}.    
\end{equation}
Denoting $X(r):=\beta(r) - \bar\nu r$, $0\le r\le s$, let $\PP_{\bar \nu}$ be the probability measure defined as
$$\frac{d\PP_{\bar \nu}}{d\PP} = \exp(\bar\nu\beta(s) - \bar \nu^2 s/2).$$
By the Girsanov theorem (see, e.g., \cite[Theorem~3.5.1]{KS}), the process $(X(r); 0 \le r \le s)$ is distributed as a standard Brownian motion under $\PP_{\bar\nu}$. In view of 
\eqref{def:E}, we can therefore write,
\begin{align*}
\PP(E)&=\E_{\bar\nu}\Big[\exp\big(-\bar\nu X(s)-\tfrac{\bar\nu^2s}{2}\big)
\1\Big\{\sup_{0\le r\le s}|X(r)|\le\gamma\Big\}\Big]\\
&\ge\exp\big(-\bar\nu\,\bar c - \tfrac{\bar\nu^2s}{2}\big)\,
\PP\Big(\sup_{0\le r\le s}|\beta(r)|\le\gamma\Big),
\end{align*}
where in the final step we used that $|X(s)| \le \bar c$ on the associated event. 
However, by \eqref{def:nu} we have $\bar\nu \bar c  + \bar\nu^2 s/2 = Bx$ with $B=15c/(2\sigma^2)$. Since $\sup_{0\le r\le s}|\beta(r)|$ is almost surely finite under $\PP$, we obtain from the previous display:
$$\limsup_{x \to \infty}  \frac{-\log \PP(|L|\ge x)}{x} < \infty$$
which is precisely the required lower bound on tail.
\end{proof}

\section{Proofs of results used in Section~\ref{sec:isotonic}}\label{app:isotonic}
Like in the previous two sections, we let $a'=x_0-\tau_{\ell}$ and $b'=\tau_r-x_0$. We first prove Lemma~\ref{lem:large_c_det} that concerns the behavior of max-min functional of a deterministic continuous map when $c$ is large.
\begin{proof}[Proof of Lemma~\ref{lem:large_c_det}]
(a) Put $m:=\Delta/(a'+b')$ and $r_w(t):=w(t)-\ell_w(t)$.
By the assumption on $c$, we have $|r_w(t)|\le c$ for all
$t\in[\tau_{\ell},\tau_r]$, and $r_w(\tau_{\ell})=r_w(\tau_r)=0$. Since
$\ell_w$ has slope $m$, for any inner pair $(u,v)$ we have
$$
|H_w(u,v)-m|
=\frac{|r_w(x_0+v)-r_w(x_0-u)|}{u+v}
\le\frac{c}{u+v}\big(\1\{u<a'\}+\1\{v<b'\}\big).
$$
For $\varsigma=(0,0)$, the definition of $C^\varsigma$ gives
\begin{align*}
2C^\varsigma(a',b';u,v)&=\1\{u<a'\}+\1\{v<b'\},\\
2C^\varsigma(a,b;a,b)&=-\1\{a<a'\}-\1\{b<b'\}.
\end{align*}
Thus, for the outer pair $(a',b')$, every inner pair $(u,v)$ gives
$Z_w(a',b';u,v)\ge m$, with equality at $(u,v)=(a',b')$.
Consequently $\mathbb I_w(a',b')=m$. On the other hand, for every
outer pair $(a,b)$ the diagonal choice $(u,v)=(a,b)$ gives
$$
\mathbb I_w(a,b)\le Z_w(a,b;a,b)
=H_w(a,b)-\frac{c}{a+b}\big(\1\{a<a'\}+\1\{b<b'\}\big)\le m.
$$
Taking the supremum over the outer pairs now gives
$L(w)=\Delta/(a'+b')$.\\
\\
(b) By the definitions of $\wL^\varsigma$ and $\wR^\varsigma$, for
$\varsigma=(1,1)$ we have
$\wL^\varsigma(a)=1$ for all $a\in[0,a']$, $\wR^\varsigma(b)=1$ for $b<b'$ and
$\wR^\varsigma(b')=0$. Hence
\begin{equation}\label{eq:C_upup}
C^\varsigma(a,b;u,v)=1-\1\{u=a\}-\1\{v=b\}\1\{b<b'\}.
\end{equation}
Put $m(a):=\inf_{0\le v\le b'}H_w(a,v)$ for $0<a\le a'$, and
$M:=\sup_{0<a\le a'}m(a)$. By \eqref{eq:Hw_bound},
\begin{equation}\label{eq:M_bounds}
m(a)\le H_w(a,b')\le\frac{\Omega}{m_0}\quad(0<a\le a'),
\qquad
M\ge m(a')\ge-\frac{\Omega}{m_0}.
\end{equation}
The assumption on $c$ is equivalent to
\begin{equation}\label{eq:c0_use}
\frac{2c-\Omega}{a'+b'}\ \ge\ \frac{\Omega}{m_0}.
\end{equation}
We consider three kinds of outer pairs.\\
\\
\emph{Outer pairs $(a,b)$ with $b<b'$.} By \eqref{eq:C_upup},
$C^\varsigma(a,b;a,b)=-1$, and by \eqref{eq:Hw_bound}, \eqref{eq:c0_use} and
\eqref{eq:M_bounds},
$$
\mathbb I_w(a,b)\le Z_w(a,b;a,b)\le\frac{\Omega-2c}{a+b}
\le-\frac{2c-\Omega}{a'+b'}\le-\frac{\Omega}{m_0}\le M .
$$

\emph{The outer pair $(0,b')$.} The inner pairs are $(0,v)$ with
$0<v\le b'$. For these $C^\varsigma(0,b';0,v)=0$ by \eqref{eq:C_upup}, so that
$$
\mathbb I_w(0,b')=\inf_{0<v\le b'}\frac{w(x_0+v)-w(x_0)}{v}=-\infty
$$
by the assumption on $w$.\\
\\
\emph{Outer pairs $(a,b')$ with $0<a\le a'$.} For the inner pairs $(a,v)$,
$0\le v\le b'$, we have $C^\varsigma(a,b';a,v)=0$ and
$Z_w(a,b';a,v)=H_w(a,v)$. For the inner pairs $(u,v)$ with $u<a$ we
have $C^\varsigma(a,b';u,v)=1$, and by \eqref{eq:Hw_bound},
\eqref{eq:c0_use} and \eqref{eq:M_bounds},
$$
Z_w(a,b';u,v)\ge\frac{2c-\Omega}{u+v}\ge\frac{2c-\Omega}{a'+b'}
\ge\frac{\Omega}{m_0}\ge m(a).
$$
Hence $\mathbb I_w(a,b')=m(a)$.\\
\\
Taking the supremum over the outer pairs, we obtain $L(w)=M$.\\
\\
(c) This is symmetric to (b). For $\varsigma=(-1,-1)$ we have
$\wL^\varsigma(a')=0$ and $\wR^\varsigma(b)=1$ for all $b$, so that
$C^\varsigma(a,b;u,v)=1-\1\{u=a\}\1\{a<a'\}-\1\{v=b\}$. The proof of (b)
applies with the roles of the left and the right end points exchanged: the
outer pairs with $a<a'$ have a diagonal coefficient equal to $-1$, the outer
pair $(a',0)$ gives $\inf_{0<u\le a'}\{w(x_0)-w(x_0-u)\}/u=-\infty$, and for
$0<b\le b'$ the inner infimum attached to $(a',b)$ is
$\inf_{0\le u\le a'}H_w(u,b)$.\\
\\
(d) Put $\omega_L:=\wL^\varsigma(a')=(1+\varsigma_{\ell})/2$,
$\omega_R:=\wR^\varsigma(b')=(1-\varsigma_{r})/2$ and
$$
\kappa:=1-\omega_L-\omega_R=\frac{\varsigma_{r}-\varsigma_{\ell}}{2},
\qquad
t_c:=\frac{\Delta+2c\kappa}{a'+b'} .
$$
Since $\varsigma_{\ell}\ne\varsigma_{r}$, we have $|\kappa|\ge\frac12$. We have to
show that $L(w)-t_c\to0$ as $c\to\infty$. Let
$\varpi(\delta):=\sup\{|w(x)-w(y)|:|x-y|\le\delta\}$ be the modulus of
continuity of $w$, and put
$$
\epsilon(c):=\sup_{0\le\delta\le(a'+b')/2}
\Big\{\frac{4\varpi(\delta)}{a'+b'}-\frac{(c-2\Omega)\,\delta}{(a'+b')^2}\Big\}\ \ge0 .
$$
We claim that $\epsilon(c)\to0$ as $c\to\infty$. Indeed, given $\eta>0$ choose
$\delta_0\in(0,(a'+b')/2]$ with $4\varpi(\delta_0)\le\eta\,(a'+b')$. For
$c\ge2\Omega$ the expression in braces is at most $\eta$ when
$\delta\le\delta_0$, and since $\varpi\le\Omega$ it is at most
$4\Omega/(a'+b')-(c-2\Omega)\delta_0/(a'+b')^2$ when $\delta\ge\delta_0$, which
is negative for large $c$.\\
\\
We shall use the following estimate. Let $(u,v)$ be such that
$\delta:=a'+b'-(u+v)\le(a'+b')/2$. Then
\begin{equation}\label{eq:Hw_near_full}
\Big|H_w(u,v)-\frac{\Delta}{a'+b'}\Big|\le
\frac{4\varpi(\delta)}{a'+b'}+\frac{2\Omega\,\delta}{(a'+b')^2}.
\end{equation}
Indeed, $a'-u\le\delta$ and $b'-v\le\delta$, so that the numerator
$N:=w(x_0+v)-w(x_0-u)$ of $H_w(u,v)$ satisfies $|N-\Delta|\le2\varpi(\delta)$,
and
$$
H_w(u,v)-\frac{\Delta}{a'+b'}=\frac{N-\Delta}{a'+b'-\delta}
+\frac{\Delta\,\delta}{(a'+b')(a'+b'-\delta)},
$$
where $a'+b'-\delta\ge(a'+b')/2$ and $|\Delta|\le\Omega$. In the same way, for
such $(u,v)$,
\begin{equation}\label{eq:kappa_near_full}
\begin{aligned}
\frac{\kappa}{u+v}-\frac{\kappa}{a'+b'}&=\frac{\kappa\,\delta}{(a'+b')(a'+b'-\delta)},
\qquad\text{and}\\
\frac{|\kappa|\,\delta}{(a'+b')(a'+b'-\delta)}&\ge\frac{\delta}{2(a'+b')^2}.
\end{aligned}
\end{equation}
Throughout the rest of the proof, $c\ge\Omega\,\{3+(a'+b')/m_0\}$.\\
\\
\emph{Case $\kappa<0$.} We first bound $L(w)$ from above by the
supremum of the diagonal values. By \eqref{eq:oracle_C_limit}, the diagonal
coefficient $C^\varsigma(a,b;a,b)=1-\wL^\varsigma(a)-\wR^\varsigma(b)$ is
equal to $-1$ if $a<a'$ and $b<b'$, to $-\omega_L$ if $a=a'$ and $b<b'$, to
$-\omega_R$ if $a<a'$ and $b=b'$, and to $\kappa$ if $(a,b)=(a',b')$. Since
$\omega_L,\omega_R\le1$, in all four cases it is at most $\kappa$. Hence, for
every outer pair $(a,b)$, with $\delta:=a'+b'-(a+b)$,
$$
\mathbb I_w(a,b)\le Z_w(a,b;a,b)\le H_w(a,b)+\frac{2c\kappa}{a+b}.
$$
If $\delta\le(a'+b')/2$, then by \eqref{eq:Hw_near_full} and
\eqref{eq:kappa_near_full}, in which $\kappa<0$,
$$
H_w(a,b)+\frac{2c\kappa}{a+b}\le
t_c+\frac{4\varpi(\delta)}{a'+b'}+\frac{2\Omega\,\delta}{(a'+b')^2}
-\frac{c\,\delta}{(a'+b')^2}\le t_c+\epsilon(c).
$$
If $\delta>(a'+b')/2$, then $a+b<(a'+b')/2$, and since
$\Omega+2c\kappa\le\Omega-c<0$,
\begin{align*}
H_w(a,b)+\frac{2c\kappa}{a+b}&\le\frac{\Omega+2c\kappa}{a+b}
\le\frac{2(\Omega+2c\kappa)}{a'+b'}\\
&=t_c+\frac{2\Omega-\Delta+2c\kappa}{a'+b'}
\le t_c+\frac{3\Omega-c}{a'+b'}\le t_c .
\end{align*}
Hence $L(w)\le t_c+\epsilon(c)$. For the lower bound we use the
outer pair $(a',b')$, for which
$C^\varsigma(a',b';u,v)=1-\omega_L\1\{u=a'\}-\omega_R\1\{v=b'\}$. The inner
pair $(a',b')$ gives the value $t_c$. An inner pair with exactly one of the
identities $u=a'$, $v=b'$ has a nonnegative coefficient and $u+v\ge m_0$, so
that its value is at least $-\Omega/m_0$ by \eqref{eq:Hw_bound}. An inner
pair with $u<a'$ and $v<b'$ has coefficient $1$ and a value of at least
$(2c-\Omega)/(u+v)\ge0$. Since
$t_c\le(\Omega-c)/(a'+b')\le-\Omega/m_0$, all these values are at least
$t_c$, and therefore $L(w)\ge\mathbb I_w(a',b')=t_c$.\\
\\
\emph{Case $\kappa>0$.} For the upper bound we again use the diagonal values.
If $a<a'$ and $b<b'$, then
$Z_w(a,b;a,b)\le(\Omega-2c)/(a+b)\le0$. If exactly one of the
identities $a=a'$, $b=b'$ holds, the diagonal coefficient is $-\omega_L\le0$ or
$-\omega_R\le0$ and $a+b\ge m_0$, so that
$Z_w(a,b;a,b)\le\Omega/m_0$. For $(a,b)=(a',b')$ the diagonal value
is $t_c$, and $t_c\ge(c-\Omega)/(a'+b')\ge\Omega/m_0$. Hence
$L(w)\le t_c$. For the lower bound we use the outer pair
$(a',b')$ once more. For every inner pair,
$C^\varsigma(a',b';u,v)\ge1-\omega_L-\omega_R=\kappa$, so that, with
$\delta:=a'+b'-(u+v)$,
$$
Z_w(a',b';u,v)\ge H_w(u,v)+\frac{2c\kappa}{u+v}.
$$
If $\delta\le(a'+b')/2$, then by \eqref{eq:Hw_near_full} and
\eqref{eq:kappa_near_full}, in which $\kappa>0$,
$$
H_w(u,v)+\frac{2c\kappa}{u+v}\ge
t_c-\frac{4\varpi(\delta)}{a'+b'}-\frac{2\Omega\,\delta}{(a'+b')^2}
+\frac{c\,\delta}{(a'+b')^2}\ge t_c-\epsilon(c).
$$
If $\delta>(a'+b')/2$, then $u+v<(a'+b')/2$, and since
$2c\kappa-\Omega\ge c-\Omega>0$,
\begin{align*}
H_w(u,v)+\frac{2c\kappa}{u+v}&\ge\frac{2c\kappa-\Omega}{u+v}
\ge\frac{2(2c\kappa-\Omega)}{a'+b'}\\
&=t_c+\frac{2c\kappa-2\Omega-\Delta}{a'+b'}
\ge t_c+\frac{c-3\Omega}{a'+b'}\ge t_c .
\end{align*}
Hence $L(w)\ge\mathbb I_w(a',b')\ge t_c-\epsilon(c)$.\\
\\
In both cases $|L(w)-t_c|\le\epsilon(c)$ for all
$c\ge\Omega\,\{3+(a'+b')/m_0\}$, and $\epsilon(c)\to0$.
\end{proof}
We conclude this section with the proof of Proposition~\ref{prop:iso_different} that shows that the isotonic limit and the pointwise limit of TVD are different for every value of $c>0$.
\begin{proof}[Proof of Proposition~\ref{prop:iso_different}]
It suffices to prove this proposition for constant signals.\\
\\
(i) We use the following consequence of the reflection principle
(\cite[Section~2.6]{KS}): if $\beta$ is a standard Brownian motion on $[0,T]$
and $x>0$, then
\begin{equation}\label{eq:reflection}
\PP\Big(\max_{0\le r\le T}\beta(r)\ge x\Big)=2\,\PP\big(\beta(T)\ge x\big)
\le\exp\Big(-\frac{x^2}{2T}\Big).
\end{equation}
Let $\mu>0$. Since $\inf_{0\le v\le b'}H(u,v)\le H(u,b')$, on the event
$\{\mathbb D^{\uparrow}\ge\mu\}$ there is, for every $\mu'<\mu$, some
$u\in(0,a']$ with $H(u,b')\ge\mu'$, that is,
$\sigma\{W(\tau_r)-W(x_0-u)\}\ge\mu'(u+b')\ge\mu'b'$. The process
$\beta(r):=W(\tau_r)-W(\tau_r-r)$, $0\le r\le a'+b'$, is a standard Brownian
motion, and $W(\tau_r)-W(x_0-u)=\beta(b'+u)$. Hence, by
\eqref{eq:reflection},
$$
\PP\big(\mathbb D^{\uparrow}\ge\mu\big)\le
\PP\Big(\max_{0\le r\le a'+b'}\beta(r)\ge\frac{\mu'b'}{\sigma}\Big)
\le\exp\Big(-\frac{\mu'^2b'^2}{2\sigma^2(a'+b')}\Big),
$$
and letting $\mu'\uparrow\mu$ gives the first bound. For the second bound,
note that $\mathbb D^{\uparrow}\ge\inf_{0\le v\le b'}H(a',v)$. On the event
$\{\mathbb D^{\uparrow}\le-\mu\}$ there is therefore, for every $\mu'<\mu$,
some $v\in[0,b']$ with
$\sigma\{W(x_0+v)-W(\tau_{\ell})\}\le-\mu'(a'+v)\le-\mu'a'$, and
\eqref{eq:reflection}, applied to the Brownian motion
$r\mapsto-\{W(\tau_{\ell}+r)-W(\tau_{\ell})\}$, $0\le r\le a'+b'$, gives the second
bound.\\
\\
(ii) By part (i), $\mathbb D^\uparrow(x_0)$ is integrable
for every $x_0\in(0,1)$. Let $W$ be a standard Brownian motion
on $[0,1]$ and, on a common probability space, define
$$
\mathbb D^\uparrow(x)
:=\sup_{0\le s<x}\inf_{x\le t\le1}
\frac{\sigma\{W(t)-W(s)\}}{t-s},
\qquad x\in(0,1).
$$
For any $0<x<y<1$, the domain of the supremum expands and that
of the infimum shrinks as we move from $x$ to $y$. Consequently,
$$
\mathbb D^\uparrow(x)\le\mathbb D^\uparrow(y)
\qquad\text{almost surely}.
$$

We now show that the preceding inequality is strict with positive
probability. Fix $z\in(x,y)$ and consider the event
$$
E_z:=\Big\{W(z)<\inf_{0\le s\le x}W(s),\
W(z)<\inf_{y\le t\le1}W(t)\Big\}.
$$
By the independence of Brownian increments, the two events
defining $E_z$ are independent. Moreover, each has strictly positive
probability, since the increments $W(z)-W(x)$ and $W(y)-W(z)$
are nondegenerate Gaussian random variables, independent of the
increments on $[0,x]$ and $[y,1]$, respectively. Thus, $\PP(E_z)>0$.

On $E_z$, choosing $t=z$ in the inner infimum, we obtain
$$
\mathbb D^\uparrow(x)
\le\sup_{0\le s<x}
\frac{\sigma\{W(z)-W(s)\}}{z-s}
\le\sigma\Big\{W(z)-\inf_{0\le s\le x}W(s)\Big\}<0.
$$
Similarly, choosing $s=z$ in the outer supremum, we obtain
$$
\mathbb D^\uparrow(y)
\ge\inf_{y\le t\le1}
\frac{\sigma\{W(t)-W(z)\}}{t-z}
\ge\sigma\Big\{\inf_{y\le t\le1}W(t)-W(z)\Big\}>0.
$$
Hence,
$$
\PP\big(\mathbb D^\uparrow(x)<\mathbb D^\uparrow(y)\big)
\ge\PP(E)>0,
$$
which together with the almost sure ordering yields
$$
\E(\mathbb D^\uparrow(x)) < \E(\mathbb D^\uparrow(y)).
$$

Finally, recall that $\mathbb D^\uparrow(x)$ is the left
derivative at $x$ of the greatest convex minorant of $\sigma W$
on $[0,1]$. Since $\{W(1-t)-W(1):0\le t\le1\}$ is also a
standard Brownian motion, and the greatest convex minorant is
almost surely differentiable at any fixed interior point,
reflection about $1/2$ yields
$$
\mathbb D^\uparrow(x)\overset{d}{=}
-\mathbb D^\uparrow(1-x).
$$
In particular, $\E(\mathbb D^\uparrow(1/2)) = 0$. The asserted signs
of the mean now follow from strict monotonicity.\\
\\
By part (i), $\mathbb D^{\uparrow}$ has sub-Gaussian tail, whereas Proposition~\ref{lem:limit_laws} states that $L$ has exponential tails. Thus, the pointwise limit laws of the two estimators must be different. Now, by Lemma~\ref{lem:symmetry}, the law of $L$ is symmetric around $0$ whenever the signal is constant, for any $x_0\in (0,1)$. Since $L$ has finite moments, this implies that it has mean zero and hence, asymptotic bias of TVD is zero as well. But, part (ii) of Proposition~\ref{prop:iso_different} shows that $\mathbb D^{\uparrow}$ is biased at points $x_0\neq 1/2$. Thus, isotonic regression is asymptotically biased at points other than $x_0=1/2$. This concludes the proof.
\end{proof}

\smallskip

\noindent{\bf Acknowledgement.} SG’s research is supported by the ANRF grant \sloppy ANRF/ARGM/2025/001947/MTR and a grant from the Department of Atomic Energy, Government of India, under Project Identification No. RTI4014. We are grateful to Bodhisattva Sen for 
introducing the problem to us as well as many helpful discussions. SC thanks the School of Mathematics, Tata Institute of Fundamental Research (TIFR), Mumbai for their generous 
hospitality.\\
\\
{\bf AI use statement.}  AI tools were not used for any of the mathematical content, including statements of results, proofs 
or proof ideas. AI tools were used for text editing and literature review. An AI tool was used to check for the correctness of the proofs and the output resulted in no alteration to any of the mathematical statements or their proofs in the paper. AI tools were also used for numerical illustrations and figure generation, and the authors went through the codes to check for their correctness.

\bibliographystyle{unsrtnat}
\bibliography{tvd_newrefs}
\end{document}